%% file: BNSL_main_arXiv.tex
\documentclass[11pt,letterpaper]{article}
\usepackage[margin=1in]{geometry}
\usepackage{iftex}
\ifPDFTeX
    \usepackage[T1]{fontenc}
    \usepackage{lmodern}
\fi
\usepackage{amsmath,amssymb,amsthm}
\usepackage{algorithm,algpseudocode}
\usepackage{booktabs,enumitem,graphicx,pdflscape}
\usepackage{microtype}
\usepackage[authoryear,round]{natbib}
\usepackage[hidelinks]{hyperref}
\hypersetup{pdftitle={Column Generation for Bayesian Network Structure Learning: Heuristic and Exact Approaches via Difference-of-Submodular Optimization},pdfauthor={Yiran Yang, Rui Chen}}
\newtheorem{theorem}{Theorem}
\newtheorem{lemma}{Lemma}
\newtheorem{proposition}{Proposition}
\theoremstyle{definition}
\newtheorem{definition}{Definition}
\newtheorem{assumption}{Assumption}
\input{chars}

\title{\large\bfseries Column Generation for Bayesian Network Structure Learning:\\Heuristic and Exact Approaches via Difference-of-Submodular Optimization\thanks{A preliminary version of this work \citep{yang2025inexact} that focuses on inexact column generation has been published in the proceedings of the 39th Annual Conference on Neural Information Processing Systems (NeurIPS 2025).}}
\author{Yiran Yang\qquad Rui Chen\\[0.4em]\small School of Data Science, The Chinese University of Hong Kong, Shenzhen\\\small\texttt{yiranyang@link.cuhk.edu.cn}\qquad\texttt{rchen@cuhk.edu.cn}}
\date{}

\begin{document}
\maketitle

\begin{abstract}
    Integer programming provides a natural optimization framework for score-based Bayesian network structure learning (BNSL), but classical formulations involve exponentially many parent-set variables, which limits their scalability. Column generation addresses this difficulty by generating variables on demand, with the pricing subproblem becoming the central computational challenge. We improve the efficiency of pricing by showing that, for both Gaussian and multinomial $\ell_0$-penalized likelihood scores, the pricing objective admits an explicit difference-of-submodular (DS) representation. This common structure supports two complementary pricing approaches: a heuristic approach based on the Difference-of-Convex Algorithm (DCA) and an exact mixed-integer linear programming approach using cutting planes designed for submodular functions. Building on these approaches, we develop two heuristic BNSL algorithms, together with an exact branch-price-and-cut algorithm that exploits both heuristic and exact pricing. Computational experiments show that, compared with the state-of-the-art baseline, the DCA-based heuristics are particularly effective on Gaussian instances, but are less competitive on multinomial data. The exact framework typically finds high-quality solutions that improve the scores compared with heuristic methods, while optimality certification for large instances remains computationally challenging.
\end{abstract}

\section{Introduction}

Bayesian networks \citep{glymour1999computation} provide a graphical representation of probabilistic dependence relations among random variables and have been widely used in areas such as healthcare \citep{lucas2004bayesian}, decision analysis \citep{heckerman1995learning}, and risk and finance \citep{fenton2018risk}. Bayesian network structure learning (BNSL) seeks to learn a directed acyclic graph (DAG) from observational data to represent the dependence relationships among features. Existing approaches can be broadly classified into constraint-based methods \citep{spirtes2000causation,colombo2014order,zhang2008completeness} and score-based methods \citep{heckerman1995learning,koivisto2004exact,silander2012simple, cussens2020gobnilp,yu2019dag}. Constraint-based methods infer graph structure through conditional independence tests, whereas score-based methods formulate structure learning as the optimization of a statistical score over the space of DAGs. In this paper, we focus on score-based BNSL, which provides a global optimization view of structure learning but leads to an NP-hard combinatorial optimization problem \citep{chickering2004large}.

Integer programming (IP) provides a natural optimization framework for score-based BNSL. A variety of IP formulations have been developed under different statistical assumptions and variable representations. For continuous data, \citet{manzour2021integer,kucukyavuz2023consistent,xu2025integer} develop formulations using linear structural equation models (SEMs), using binary variables to select arcs and continuous variables to estimate SEM parameters. \citet{manzour2021integer,kucukyavuz2023consistent} assume equal noise variances across nodes, whereas \citet{xu2025integer} allow unknown node-specific noise variances, as we do in the Gaussian case. To handle both continuous and discrete data in a common framework, we adopt the parent-set formulation of \citet{jaakkola2010learning}, which accommodates general decomposable scores and expresses the objective as a sum of local scores associated with candidate parent sets. The formulation introduces binary variables indicating the parent set selected for each node and uses cluster constraints to enforce acyclicity. Its generality comes at the cost of size: it contains exponentially many parent-set variables and exponentially many cluster constraints, making direct solution impractical except for small instances.

The two sources of exponential growth can be handled separately. Parent-set cardinality restrictions reduce the number of candidate parent sets and are widely used in practice \citep{cussens2020gobnilp}, but may exclude the optimal DAG when large parent sets are required. The exponential number of cluster constraints can instead be handled by row generation, which adds violated constraints only when needed \citep{10.5555/3020548.3020567}. Similarly, the exponential number of parent-set variables naturally motivates column generation (CG) \citep{gilmore1961linear,desaulniers2006column}. CG maintains only a restricted collection of parent-set variables and dynamically generates new columns by solving pricing problems under the current dual solution. Column generation operates on a linear programming (LP) relaxation and does not directly enforce integrality; solving the integer restriction over the generated columns therefore provides a natural heuristic, while global optimality can be pursued by embedding row and column generation within branch-and-bound. Consequently, both heuristic and exact uses of column generation depend critically on pricing: heuristic pricing aims to identify negative-reduced-cost parent-set variables quickly, whereas exact pricing determines the minimum reduced cost, which can be used to derive valid lower bounds and, when nonnegative, certify that no improving parent set remains.

The pricing problem therefore becomes the central computational challenge in a scalable column-generation framework for BNSL. For Gaussian $\ell_0$-penalized likelihood scores, \citet{cussens2023branch} formulates pricing as a mixed-integer nonlinear program (MINLP). Although this provides an exact optimization model, repeatedly solving MINLP pricing problems can be computationally expensive and may suffer from numerical difficulties, particularly because of the logarithmic terms in the score. More generally, an effective column-generation framework would benefit from a pricing representation that supports both inexpensive search for improving columns and exact optimization when valid bounds or certification are required. Our key observation is that the BNSL pricing objective admits an explicit and computationally exploitable difference-of-submodular (DS) structure that provides such a common representation. This shared structure provides the basis for the heuristic and exact pricing methods developed in this paper.

Our contributions are as follows. First, we show that, for both Gaussian and multinomial $\ell_0$-penalized likelihood scores, the complete reduced-cost pricing objective admits an explicit DS representation. Second, we exploit this common structure to develop complementary heuristic and exact pricing methods: a Difference-of-Convex Algorithm (DCA)-based heuristic pricing method for rapidly identifying improving parent sets and an exact mixed-integer linear programming formulation for obtaining valid reduced-cost lower bound. Third, building on these pricing methods, we develop two heuristic CG-based BNSL algorithms, together with an exact branch-price-and-cut BNSL algorithm that combines fast heuristic pricing with exact pricing when valid bounds or certificates of optimality are required. Computational experiments show that the DCA-based heuristics are particularly effective on Gaussian instances, while being less competitive on multinomial data. The exact framework finds high-quality solutions that improve the scores, especially for the multinomial cases. While the good incumbent solutions are usually found quickly, closing the optimality gap remains the main computational bottleneck.

\section{Integer Programming Formulation and Column Generation for Score-Based BNSL}
\label{sec:column_generation}

In this section, we first introduce the classical integer programming formulation for score-based BNSL and then present the preliminaries for solving it within a column generation framework.

\subsection{Score-Based BNSL and Parent-Set Columns}
\label{sec:parent_set_columns}

In score-based Bayesian network structure learning (BNSL), a scoring function measures how well a directed acyclic graph (DAG) fits the observed data under a specified statistical model. Given observational data $D$, score-based BNSL seeks a maximum-scoring DAG:
\begin{equation}
    \label{prb:BNSL_opt}
    \max_{G}\ \score(G;D)
    \qquad
    \text{s.t. } G \text{ is acyclic},
\end{equation}
where $G=(V,E)$ and $V=\{1,\ldots,n\}$ is a fixed set of nodes representing random variables. We focus on the penalized likelihood scores considered throughout this paper, which take the form
$$
    \score(G;D)
    =
    \log L(G;D)-\Lambda \cdot k(G),
$$
where $L(G;D)$ is the maximized likelihood under graph $G$, $k(G)$ is the number of free parameters in the corresponding statistical model, and $\Lambda\geq 0$ controls model complexity. Appropriate choices of $\Lambda$ recover commonly used information criteria, including AIC and BIC, up to graph-independent constants \citep{akaike1974new,schwarz1978estimating}.

A central property of these scores is their decomposability. Let $\pa_i(G)\subseteq V\setminus\{i\}$ denote the parent set of node $i$ in $G$. Then
\begin{equation}
    \label{eq:score_decomposition}
    \score(G;D)
    =
    \sum_{i=1}^n
    \score_i\bigl(\pa_i(G)\bigr),
\end{equation}
where the local score $\score_i(J)$ depends only on node $i$, its candidate parent set $J$, and the data. We suppress the dependence on $D$ to simplify notation. The precise forms of the continuous Gaussian and discrete multinomial scores used in this paper are given in Appendix~\ref{appendix:define_score}.

For each node $i$, let
$$
    \bbP_i := 2^{V\setminus\{i\}}
$$
denote the family of all candidate parent sets. The decomposability in \eqref{eq:score_decomposition} permits a classical parent-set integer programming formulation \citep{jaakkola2010learning, 10.5555/3020548.3020567}. For every $i\in V$ and $J\in\bbP_i$, introduce a binary variable $x_{i\gets J}$ such that
$$
    x_{i\gets J}=1
    \quad\Longleftrightarrow\quad
    J \text{ is selected as the parent set of node } i.
$$
The variables $x_{i\gets J}$ are referred to as \emph{parent-set columns}. Subject to selecting exactly one parent set for each node, the linear expression
$$
    \sum_{i=1}^n
    \sum_{J\in\bbP_i}
    \score_i(J)x_{i\gets J}
$$
is the score of the directed graph induced by the selected parent sets. Acyclicity is imposed separately through cluster constraints.

\subsection{Master IP and Cluster Constraints}
\label{sec:master_ip}

For consistency with the column-generation development, we write the problem in minimization form and define
$$
    c_{i\gets J}:=-\score_i(J).
$$
Let
$$
    \bC:=\{C\subseteq V:|C|\geq 2\}
$$
denote the family of nontrivial node subsets. The classical cluster-based formulation \citep{jaakkola2010learning, 10.5555/3020548.3020567} is
\begin{subequations}
    \label{prb:masterIP}
    \begin{align}
        \min_x\quad
        & \sum_{i=1}^n
        \sum_{J\in\bbP_i}
        c_{i\gets J}x_{i\gets J}
        \label{prb:masterIP_obj}
        \\
        \text{s.t.}\quad
        & \sum_{J\in\bbP_i}x_{i\gets J}=1,
        && i\in V,
        \label{con:one}
        \\
        & -
        \sum_{i\in C}
        \sum_{\substack{J\in\bbP_i:\\J\cap C\neq\emptyset}}
        x_{i\gets J}
        \geq 1-|C|,
        && C\in\bC,
        \label{con:cluster}
        \\
        & x_{i\gets J}\in\{0,1\},
        && i\in V,\ J\in\bbP_i.
        \label{con:master_binary}
    \end{align}
\end{subequations}
We refer to \eqref{prb:masterIP} as the \emph{master IP}. Constraints~\eqref{con:one} require exactly one parent set for each node. Using these equalities, each cluster constraint \eqref{con:cluster} can equivalently be written as
$$
    \sum_{i\in C}
    \sum_{\substack{J\in\bbP_i:\\J\cap C=\emptyset}}
    x_{i\gets J}
    \geq 1.
$$
Thus, every cluster $C$ must contain at least one node whose selected parent set contains no node from $C$. This condition excludes directed cycles and, together with \eqref{con:one}, characterizes acyclic solutions \citep{jaakkola2010learning}.

The master IP contains $n2^{n-1}$ parent-set columns and exponentially many cluster constraints. The cluster constraints can be handled by row generation \citep{10.5555/3020548.3020567}: a restricted family $\hat{\bC}\subseteq\bC$ is maintained, and constraints violated by the current solution are added as needed. At an integral solution, violated cluster constraints can be detected through cycle detection in $O(|V|+|E|)$ time; at a fractional solution, they are identified through a separation IP whose size is polynomial in the size of the current restricted master linear program. Details are given in Appendix~\ref{appendix:row_generation}. Cluster separation is computationally inexpensive relative to the treatment of the exponentially many parent-set columns. We therefore regard row generation as part of the underlying master framework and focus on column generation. The setup introduced next follows the standard framework of \citet{cussens2023branch}.

\subsection{Restricted Master LP and Column Generation}
\label{sec:rmlp_pricing}

To deal with the exponentially many parent-set columns, column generation is applied to the LP relaxation of \eqref{prb:masterIP}. For each node $i$, let $\hat{\bbP}_i\subseteq\bbP_i$ be the current set of explicitly generated parent sets, and let $\hat{\bC}\subseteq\bC$ be the current set of cluster constraints. The resulting \emph{Restricted Master LP} (RMLP) is
\begin{subequations}
    \label{prb:RMLP}
    \begin{align}
        \min_x\quad
        & \sum_{i=1}^n
        \sum_{J\in\hat{\bbP}_i}
        c_{i\gets J}x_{i\gets J}
        \label{prb:RMLP_obj}
        \\
        \text{s.t.}\quad
        & \sum_{J\in\hat{\bbP}_i}x_{i\gets J}=1,
        && i\in V\qquad (\lambda_i),
        \label{con:RMLP_one}
        \\
        & -
        \sum_{i\in C}
        \sum_{\substack{J\in\hat{\bbP}_i:\\J\cap C\neq\emptyset}}
        x_{i\gets J}
        \geq 1-|C|,
        && C\in\hat{\bC}\qquad (\mu_C\geq 0),
        \label{con:RMLP_cluster}
        \\
        & x_{i\gets J}\geq 0,
        && i\in V,\ J\in\hat{\bbP}_i.
        \label{con:RMLP_nonnegative}
    \end{align}
\end{subequations}
The initial column sets are chosen so that the RMLP is feasible.

Let $\lambda_i\in\mathbb{R}$ denote the dual variable associated with \eqref{con:RMLP_one}, and let $\mu_C\geq 0$ denote the dual variable associated with \eqref{con:RMLP_cluster}. Given an optimal RMLP dual solution $(\lambda^*, \mu^*)$, the reduced cost of a candidate parent-set column $x_{i\gets J}$ is
\begin{equation}
    \label{eq:reduced_cost}
    \bar c_{i\gets J}
    =
    c_{i\gets J}
    -\lambda_i^*
    +
    \sum_{\substack{C\in\hat{\bC}:\\
    i\in C,\ J\cap C\neq\emptyset}}
    \mu_C^*.
\end{equation}
Column generation therefore requires solving one pricing problem for each node:
\begin{equation}
    \label{prb:pricing}
    \rc_i
    :=
    \min_{J\in\bbP_i}
    \bar c_{i\gets J},
    \qquad i\in V.
\end{equation}
Whenever $\rc_i<0$, a minimizing or otherwise negative-reduced-cost parent set can be added to $\hat{\bbP}_i$. Repeated exact pricing ultimately recovers an optimal solution of the full-column LP relaxation of the master IP \eqref{prb:masterIP} when
$$
    \rc_i\geq 0
    \qquad\text{for every }i\in V.
$$

Column generation solves an LP relaxation and does not directly enforce integrality. Integer feasible solutions can be obtained by solving the integer restriction over the generated columns, commonly called the \emph{Restricted Master IP} (RMIP), together with row separation. Such RMIP solutions provide incumbents but do not by themselves establish optimality for the full master IP. Global optimality is obtained by embedding row and column generation within a branch-price-and-cut framework.

To prepare for the exact branch-price-and-cut extension, we next describe how branching modifies the pricing problem.

\subsubsection*{Branch-Compatible Arc Variables}
\label{sec:branch_compatible_arcs}

Instead of branching directly on parent-set columns, we follow \citet{cussens2023branch} and branch on arc variables $y_{i\gets j}$, a strategy reported to produce a more balanced branch-and-bound tree because each arc decision simultaneously partitions many parent-set columns. These variables are linked to the current columns by
\begin{equation}\label{eq:link}
    y_{i\gets j}
    =
    \sum_{\substack{J\in\hat{\bbP}_i:\\ j\in J}}x_{i\gets J},
    \qquad i,j\in V,\ i\neq j.
\end{equation}
Let $\pi_{ij}^*$ denote the dual variable associated with the linking constraint~\eqref{eq:link}, then the reduced cost of a candidate parent-set column becomes
$$
    \bar c_{i\gets J}
    =
    c_{i\gets J}
    -\lambda_i^*
    +
    \sum_{\substack{C\in\hat{\bC}:\\ i\in C,\ J\cap C\neq\emptyset}}
    \mu_C^*
    +
    \sum_{j\in J}\pi_{ij}^*.
$$
The pricing problem minimizes this expression over all parent sets consistent with the arc-fixing decisions at the current branch-and-bound node.

For clarity, we use two versions of the pricing formulation in the remainder of the paper. In Section~\ref{sec:dca_heuristics}, where we study column generation without branching, we omit the arc variables $y_{i\gets j}$, the linking constraints \eqref{eq:link} and their associated dual variables; in Section~\ref{sec:exact_bnsl}, where we develop the exact branch-price-and-cut algorithm, we resume these variables and constraints. The structural results developed subsequently apply to both formulations because the additional arc-dual term is modular in the parent set.

\section{Difference-of-Submodular Structure in the Pricing Subproblems}
\label{sec:ds_pricing}

At each iteration of column generation, the pricing problems search for parent-set columns with negative reduced cost. Their repeated solution is therefore central to the computational performance of the overall method. For Gaussian $\ell_0$-penalized likelihood scores, \citet{cussens2023branch} formulates each pricing problem as a nonconvex mixed-integer nonlinear program (MINLP) involving binary parent-selection variables and continuous regression variables, and reports that repeated pricing can dominate the total solution time. This motivates the search for additional structure in the reduced-cost objective. In this section, we show that the pricing objectives associated with both Gaussian and multinomial scores admit explicit difference-of-submodular (DS) representations. These representations provide the foundation for the DCA-based heuristic pricing methods in Section~\ref{sec:dca_heuristics} and the exact pricing via cutting planes in Section~\ref{sec:exact_pricing}.

\subsection{Pricing as a Set-Function Minimization Problem}
\label{sec:pricing_set_function}

For a fixed optimal dual solution of the current RMLP, the pricing problem for node $i$ is naturally expressed as the minimization of a set function over its candidate parent set. To cover both column generation with and without branching, let $\bbP_i^{\bN}\subseteq\bbP_i$ denote the family of parent sets compatible with the arc-fixing decisions at branch-and-bound node $\bN$. When no branching restrictions are imposed, we set $\bbP_i^{\bN}=\bbP_i$. The pricing problem is
\begin{equation}
    \label{prb:pricing_set_function}
    \rc_i^{\bN}
    :=
    \min_{J\in\bbP_i^{\bN}}
    z_i(J;\lambda^*,\mu^*,\pi^*),
\end{equation}
where the reduced-cost set function is
\begin{equation}
    \label{eq:pricing_set_function}
    z_i(J;\lambda^*,\mu^*,\pi^*)
    =
    c_{i\gets J}
    -\lambda_i^*
    +q_i(J)
    +m_i(J).
\end{equation}
Here,
\begin{equation}
    \label{eq:cluster_dual_function}
    q_i(J)
    :=
    \sum_{\substack{C\in\hat{\bC}:\\i\in C}}
    \mu_C^*
    \mathbf{1}\!\left(
    J\cap\bigl(C\setminus\{i\}\bigr)\neq\emptyset
    \right)
\end{equation}
collects the contribution of the cluster-constraint dual variables, where $\mathbf{1}\{\cdot\}$ denotes the indicator function. Function
\begin{equation}
    \label{eq:arc_dual_function}
    m_i(J)
    :=
    \sum_{j\in J}\pi_{ij}^*
\end{equation}
represents the contribution of the arc-linking dual variables. When arc-linking variables are omitted, we set $\pi_{ij}^*=0$ for all $i\neq j$.

The function $q_i(\cdot)$ is submodular, as established formally in Lemma~\ref{lem:cluster_dual_submodular}. The function $m_i(\cdot)$ is modular, while $-\lambda_i^*$ is constant with respect to $J$. Therefore, the only nontrivial component in establishing a DS representation of the reduced-cost objective is the score-dependent local cost $c_{i\gets J}$.

Although \eqref{prb:pricing_set_function} is intrinsically a set-function optimization problem, the existing MINLP approach represents $J$ through binary incidence variables and embeds the Gaussian local cost through nonlinear regression constraints \citep{cussens2023branch}. This permits the use of a general-purpose nonconvex solver, but it does not directly exploit the combinatorial structure of the local cost and can be expensive when the pricing problem must be solved repeatedly.

Every set function on a finite ground set can, in principle, be represented as the difference of two submodular functions \citep{iyer2012algorithms}. This generic existence result, however, is not by itself algorithmically useful: the value of the representation depends on whether its submodular components can be evaluated and exploited efficiently. Therefore, beyond the general existence of a DS representation, our contribution is deriving explicit, score-specific decompositions of $c_{i\gets J}$ whose submodular components can be evaluated and manipulated efficiently. With submodular $q_i(\cdot)$ and modular $m_i(\cdot)$, these decompositions immediately yield DS representations of the complete reduced-cost function \eqref{eq:pricing_set_function}. The resulting structure is subsequently exploited heuristically through a difference-of-convex algorithm and exactly through submodular epigraph and hypograph inequalities.

\subsection{Submodularity in the Pricing Problem}
\label{sec:submodular_facts}

In this subsection, we first recall the submodular notions used in our analysis and then establish our main structural contribution: a difference-of-submodular representation of the pricing problem.

Let $\mathcal U$ be a finite ground set and $f:2^{\mathcal U}\rightarrow\mathbb R$ be a set function.

\begin{definition}[Submodular function]
    The function $f$ is submodular if it satisfies the diminishing-returns property
    $$
        f(A\cup\{v\})-f(A)
        \geq
        f(B\cup\{v\})-f(B)
    $$
    for every $A\subseteq B\subseteq\mathcal U$ and $v\in\mathcal U\setminus B$. It is supermodular if $-f$ is submodular, and modular if it is both submodular and supermodular.
\end{definition}

A set function $z:2^{\mathcal U}\rightarrow\mathbb R$ is difference-of-submodular (DS) if it admits a representation
$$
    z(J)=g(J)-h(J),
$$
where $g$ and $h$ are submodular.

In the remainder of this subsection, we establish the submodularity properties of the cluster-dual component and the Gaussian and multinomial local scores, which together yield explicit DS representations of the corresponding pricing objectives. The algorithmic implications of these structural results are discussed in Section~\ref{sec:pricing_oracle_implications}.

\subsubsection*{Submodularity of cluster-dual component $q_i(\cdot)$}

\begin{lemma}[Submodularity of the cluster-dual component]
    \label{lem:cluster_dual_submodular}
    The function $q_i(\cdot)$ defined in \eqref{eq:cluster_dual_function} is monotone submodular on $2^{V\setminus\{i\}}$.
\end{lemma}

\begin{proof}
    Let $J_1\subseteq J_2\subseteq V\setminus\{i\}$ and $j\in V\setminus(J_2\cup\{i\})$. For $\ell\in\{1,2\}$, the marginal contribution of adding $j$ to $J_\ell$ is
    $$
        q_i(J_\ell\cup\{j\})-q_i(J_\ell)
        =
        \sum_{\substack{C\in\hat{\bC}:\\
        i,j\in C,\;
        J_\ell\cap(C\setminus\{i\})=\emptyset}}
        \mu_C^*.
    $$
    Because $J_1\subseteq J_2$, every cluster that is uncovered by $J_2$ is also uncovered by $J_1$. Therefore,
    $$
        \begin{aligned}
            &\left\{
            C\in\hat{\bC}:
            i,j\in C,\;
            J_2\cap(C\setminus\{i\})=\emptyset
            \right\} \\
            &\qquad\subseteq
            \left\{
            C\in\hat{\bC}:
            i,j\in C,\;
            J_1\cap(C\setminus\{i\})=\emptyset
            \right\}.
        \end{aligned}
    $$
    Since $\mu_C^*\geq0$ for every $C\in\hat{\bC}$, it follows that
    $$
        q_i(J_1\cup\{j\})-q_i(J_1)
        \geq
        q_i(J_2\cup\{j\})-q_i(J_2).
    $$
    Thus, $q_i(\cdot)$ satisfies the diminishing-returns property and is submodular. Moreover, each marginal contribution is nonnegative, so $q_i(\cdot)$ is monotone.

\end{proof}

Together with the modularity of $m_i(\cdot)$ and the fact that $-\lambda_i^*$ is constant in $J$, Lemma~\ref{lem:cluster_dual_submodular} shows that the dual-dependent components of the reduced cost already possess the required submodular structure. It remains to establish score-specific DS representations of the local cost $c_{i\gets J}$.

\subsubsection*{DS Representation of Gaussian Scores}
\label{sec:ds_gaussian}

\begin{assumption}
    \label{assump:covariance}
    Let $\mathbf{x}^{(1)},\ldots,\mathbf{x}^{(N)}\in\mathbb{R}^n$ denote the centered observations, so that
    $$
        \sum_{\ell=1}^{N}\mathbf{x}^{(\ell)}=\mathbf{0}.
    $$
    The empirical covariance matrix
    $$
        \hat{\Sigma}
        :=
        \frac{1}{N}
        \sum_{\ell=1}^{N}
        \mathbf{x}^{(\ell)}
        \bigl(\mathbf{x}^{(\ell)}\bigr)^\top,
    $$
    which is the Gaussian maximum likelihood estimate of the covariance matrix, is positive definite.
\end{assumption}

For index sets $S,T\subseteq V$, let $\hat{\Sigma}_{S,T}$ denote the submatrix of $\hat{\Sigma}$ whose rows are indexed by $S$ and whose columns are indexed by $T$. In particular, $\hat{\Sigma}_{J,J}$ is the empirical covariance matrix of $\mathbf{X}_J$, $\hat{\Sigma}_{i,J}:=\hat{\Sigma}_{\{i\},J}$ is the empirical cross-covariance between $X_i$ and $\mathbf{X}_J$, $\hat{\Sigma}_{J\cup\{i\},\,J\cup\{i\}}$ is the empirical covariance matrix of $(X_i,\mathbf{X}_J)$, and $\hat{\Sigma}_{i,i}:=\hat{\Sigma}_{\{i\},\{i\}}$ is the empirical variance of $X_i$. We adopt the convention
$$
    \det\!\left(\hat{\Sigma}_{\emptyset,\emptyset}\right)=1.
$$

\begin{theorem}[DS representation for Gaussian pricing]
    \label{thm:gaussian_ds}
    Under Assumption~\ref{assump:covariance}, the reduced-cost function associated with the $\ell_0$-penalized Gaussian likelihood score admits the representation
    \begin{equation}
        \label{eq:gaussian_ds}
        z_i(J;\lambda^*,\mu^*,\pi^*)
        =
        g_i(J)-f_i(J),
        \qquad J\subseteq V\setminus\{i\},
    \end{equation}
    where
    \begin{align}
        g_i(J)
        &:=
        \frac{N}{2}
        \log\det\!\left(
        \hat{\Sigma}_{J\cup\{i\},\,J\cup\{i\}}
        \right)
        +\Lambda |J|
        +q_i(J)
        +m_i(J)
        -\lambda_i^*
        +\frac{N}{2}\bigl[\log(2\pi)+1\bigr],
        \label{eq:gaussian_G}
        \\
        f_i(J)
        &:=
        \frac{N}{2}
        \log\det\!\left(\hat{\Sigma}_{J,J}\right).
        \label{eq:gaussian_F}
    \end{align}
    Both $g_i(\cdot)$ and $f_i(\cdot)$ are submodular set functions on $2^{V\setminus\{i\}}$.
\end{theorem}

\begin{proof}
    For centered Gaussian data, the maximized local log-likelihood of node $i$ with parent set $J$ is \citep{van20130}
    $$
        -\frac{N}{2}
        \left[
        \log(2\pi)+1
        +\log\bigl(\hat{\sigma}_{i\gets J}^2\bigr)
        \right],
    $$
    where $\hat{\sigma}_{i\gets J}^2$ is the maximum-likelihood residual variance obtained by regressing $X_i$ on $\mathbf X_J$. Under the parent-set-dependent penalty $\Lambda|J|$, the local score is therefore
    $$
        \score_i(J)
        =
        -\frac{N}{2}
        \left[
        \log(2\pi)+1
        +\log\bigl(\hat{\sigma}_{i\gets J}^2\bigr)
        \right]
        -\Lambda|J|.
    $$

    By Assumption~\ref{assump:covariance}, every relevant principal submatrix is nonsingular, and
    $$
        \begin{aligned}
            \hat{\sigma}_{i\gets J}^2
            &=
            \min_{\alpha\in\mathbb R^{|J|}}
            \mathbb E_{\hat{\mathbb P}}
            \left[
            \left(X_i-\alpha^\top\mathbf X_J\right)^2
            \right] \\
            &=
            \hat{\Sigma}_{i,i}
            -
            \hat{\Sigma}_{i,J}
            \hat{\Sigma}_{J,J}^{-1}
            \hat{\Sigma}_{J,i}.
        \end{aligned}
    $$
    The Schur-complement identity gives
    $$
        \hat{\sigma}_{i\gets J}^2
        =
        \frac{
        \det\!\left(
        \hat{\Sigma}_{J\cup\{i\},\,J\cup\{i\}}
        \right)
        }{
        \det\!\left(\hat{\Sigma}_{J,J}\right)
        },
    $$
    and hence
    $$
        \log\bigl(\hat{\sigma}_{i\gets J}^2\bigr)
        =
        \log\det\!\left(
        \hat{\Sigma}_{J\cup\{i\},\,J\cup\{i\}}
        \right)
        -
        \log\det\!\left(\hat{\Sigma}_{J,J}\right).
    $$
    Since $c_{i\gets J}=-\score_i(J)$, substitution into the reduced-cost expression~\eqref{eq:pricing_set_function} yields
    $$
        \begin{aligned}
            z_i(J;\lambda^*,\mu^*,\pi^*)
            ={}&
            \frac{N}{2}
            \log\det\!\left(
            \hat{\Sigma}_{J\cup\{i\},\,J\cup\{i\}}
            \right)
            +\Lambda|J|
            +q_i(J)
            +m_i(J)
            -\lambda_i^* \\
            &-
            \frac{N}{2}
            \log\det\!\left(\hat{\Sigma}_{J,J}\right)
            +\frac{N}{2}\bigl[\log(2\pi)+1\bigr],
        \end{aligned}
    $$
    which is precisely \eqref{eq:gaussian_ds}.

    For a positive-definite matrix, the principal log-determinant function
    $$
        J\longmapsto
        \log\det\!\left(\hat{\Sigma}_{J,J}\right)
    $$
    is submodular by the Hadamard--Fischer inequality \citep{kelmans1983multiplicative}. Its restriction
    $$
        J\longmapsto
        \log\det\!\left(
        \hat{\Sigma}_{J\cup\{i\},\,J\cup\{i\}}
        \right)
    $$
    is therefore also submodular on $V\setminus\{i\}$. By Lemma~\ref{lem:cluster_dual_submodular}, $q_i(\cdot)$ is monotone submodular. Moreover, $J\mapsto\Lambda|J|$ and $m_i(J)$ are modular in $J$, and $-\lambda_i^*$ and $\frac{N}{2}[\log(2\pi)+1]$ are constants. It follows that $g_i(\cdot)$ and $f_i(\cdot)$ are both submodular.

\end{proof}

\subsubsection*{DS Representation of Multinomial Scores}
\label{sec:ds_multinomial}

For $i\in V, J\subseteq V\setminus\{i\}$, let $\mathcal{S}_i$ and $\mathcal{S}_J$ represent the sets of possible values that $X_i$ and $\mathbf{X}_J$ can take, respectively. The arity (i.e., the number of possible values it can take) of variable $X_j$ is denoted by $a_j$ for $j=1, \ldots,n$. For $x_i \in \mathcal S_i, \bx_J \in \mathcal S_J$, the count function $\#(x_i,\mathbf{x}_J) = \texttt{Count}\left((X_i,\mathbf{X}_J)=(x_i,\mathbf{x}_J)\right)$ counts joint occurrences in the dataset $D$, and $\#(\mathbf{x}_J) = \texttt{Count}(\mathbf{X}_  J=\mathbf{x}_J)$ provides the corresponding marginal counts.

\begin{theorem}[DS representation for multinomial pricing]
    \label{thm:multinomial_ds}
    For multinomial data, the reduced-cost function admits the representation
    \begin{equation}
        \label{eq:multinomial_ds}
        z_i(J;\lambda^*,\mu^*,\pi^*)
        =
        g_i(J)-f_i(J),
        \qquad J\subseteq V\setminus\{i\},
    \end{equation}
    where
    \begin{align}
        g_i(J)
        &:=
        N \cdot H(J\cup\{i\})
        +q_i(J)
        +m_i(J)
        -\lambda_i^*,
        \label{eq:multinomial_G}
        \\
        f_i(J)
        &:=
        N \cdot H(J)
        -\Lambda \cdot(a_i-1)\prod_{j\in J}a_j.
        \label{eq:multinomial_F}
    \end{align}
    Both $g_i(\cdot)$ and $f_i(\cdot)$ are submodular set functions on $2^{V\setminus\{i\}}$. Here,
    $$
        H(S)
        :=
        -\sum_{\mathbf x_S\in\mathcal S_S}
        \hat{\mathbb P}(\mathbf X_S=\mathbf x_S)
        \log
        \hat{\mathbb P}(\mathbf X_S=\mathbf x_S)
    $$
    is the empirical joint entropy. We adopt the conventions $H(\emptyset)=0$, $0\log 0=0$, and $\prod_{j\in\emptyset}a_j=1$.
\end{theorem}

\begin{proof}

    For a parent set $J$, the maximum-likelihood estimate of the local conditional probability is \citep{de2006scoring}
    $$
        \hat{\theta}_{i\mid J}(x_i\mid\mathbf{x}_J)
        =
        \frac{\#(x_i,\mathbf{x}_J)}{\#(\mathbf{x}_J)}.
    $$
    Penalizing on the number of free parameters to estimate in the multinomial distribution, the log-likelihood score is
    $$
        \score_i(J) = \sum_{x_i\in \mathcal{S}_i} \sum_{\mathbf{x}_J \in \mathcal{S}_J} \#(x_i,\mathbf{x}_J) \log\left(\frac{\#(x_i,\mathbf{x}_J)}{\#(\mathbf{x}_J)}\right) - \Lambda \cdot (a_i-1)\prod_{j\in J}a_j.
    $$

    Define the empirical probabilities
    $$
        \hat p_{iJ}(x_i,\mathbf{x}_J)
        :=
        \frac{\#(x_i,\mathbf{x}_J)}{N},
        \qquad
        \hat p_J(\mathbf{x}_J)
        :=
        \frac{\#(\mathbf{x}_J)}{N}.
    $$
    Thus
    \begin{align*}
        & \sum_{x_i\in \mathcal{S}_i} \sum_{\mathbf{x}_J \in \mathcal{S}_J} \#(x_i,\mathbf{x}_J) \log\left(\frac{\#(x_i,\mathbf{x}_J)}{\#(\mathbf{x}_J)}\right) \\
        =&
        N
        \sum_{x_i\in\mathcal S_i}
        \sum_{\mathbf{x}_J\in\mathcal S_J}
        \hat p_{iJ}(x_i,\mathbf{x}_J)
        \log
        \left(
        \frac{\hat p_{iJ}(x_i,\mathbf{x}_J)}
        {\hat p_J(\mathbf{x}_J)}
        \right)\\
        =&
        N
        \sum_{x_i\in\mathcal S_i}
        \sum_{\mathbf{x}_J\in\mathcal S_J}
        \hat p_{iJ}(x_i,\mathbf{x}_J)
        \log \hat p_{iJ}(x_i,\mathbf{x}_J)\\
        &\quad
        -
        N
        \sum_{\mathbf{x}_J\in\mathcal S_J}
        \hat p_J(\mathbf{x}_J)
        \log \hat p_J(\mathbf{x}_J)\\
        =&
        N\bigl[-H(J\cup\{i\})+H(J)\bigr].
    \end{align*}

    Substituting this expression into \eqref{eq:pricing_set_function} gives
    $$
        \begin{aligned}
            z_i(J;\lambda^*,\mu^*,\pi^*)
            ={}&
            N \cdot H(J\cup\{i\})
            +q_i(J)
            +m_i(J)
            -\lambda_i^* \\
            &-
            \left[
            N \cdot H(J)
            -
            \Lambda \cdot(a_i-1)\prod_{j\in J}a_j
            \right],
        \end{aligned}
    $$
    which establishes \eqref{eq:multinomial_ds}.

    Empirical joint entropy is a submodular set function \citep{fujishige1978polymatroidal}. Therefore, both $J\mapsto H(J)$ and $J\mapsto H(J\cup\{i\})$ are submodular on $V\setminus\{i\}$. As established in Section~\ref{sec:pricing_set_function}, $q_i(\cdot)$ is submodular and $m_i(\cdot)$ is modular.

    It remains to consider the penalty term
    $$
        l(J):=\Lambda \cdot (a_i-1)\prod_{j\in J}a_j.
    $$
    For $J_1\subseteq J_2\subseteq V\setminus\{i\}$ and $j_0\notin J_2$,
    $$
        \begin{aligned}
            l(J_1\cup\{j_0\})-l(J_1)
            &=
            \Lambda \cdot (a_i-1)(a_{j_0}-1)\prod_{j\in J_1}a_j \\
            &\leq
            \Lambda \cdot (a_i-1)(a_{j_0}-1)\prod_{j\in J_2}a_j \\
            &=
            l(J_2\cup\{j_0\})-l(J_2),
        \end{aligned}
    $$
    because $a_j\geq1$ for $\forall j\in V$. Thus, $l(\cdot)$ is supermodular for $\Lambda\geq0$. It follows that $f_i(\cdot)$ is submodular. The submodularity of $g_i(\cdot)$ follows from closure under nonnegative sums and addition of modular functions.
\end{proof}

\subsection{Implications for Pricing Approaches}
\label{sec:pricing_oracle_implications}

Fix $i\in V$. The preceding results show that, for both score classes considered in this paper, the complete reduced-cost function admits an explicit DS representation
$$
    z_i(J)=g_i(J)-f_i(J),
$$
where $g_i(J)$ and $f_i(J)$ are submodular and efficiently evaluable. We then outline how this DS structure supports the development of heuristic and exact pricing approaches, especially through the Lov\'{a}sz extension of submodular functions; the algorithmic details are presented in Sections~\ref{sec:dca_pricing} and~\ref{sec:exact_pricing}.

Minimizing a set function is equivalent to minimizing its Lov\'asz extension, which provides a connection between submodular set functions and convex functions \citep{lovasz1983submodular,fujishige2005submodular}. For a set function $f:2^{V\setminus\{i\}}\rightarrow\mathbb R$ and $\bx\in[0,1]^{n-1}$, let $\sigma$ be an ordering of coordinate indices $V\setminus \{i\}$ such that $x_{\sigma(1)}\geq\cdots\geq x_{\sigma(n-1)}$, and define $S_k^\sigma:=\{\sigma(1),\ldots,\sigma(k)\}$ with $S_0^\sigma:=\emptyset$. Its Lov\'asz extension at $\bx$ is given by
$$
    f^L(\bx)
    =
    f(\emptyset)
    +
    \sum_{k=1}^{n-1}
    x_{\sigma(k)}
    \bigl[f(S_k^\sigma)-f(S_{k-1}^\sigma)\bigr].
$$
For $J\subseteq V\setminus \{i\}$, let $\mathbf 1_J \in \{0,1\}^{n-1}$ denote its incidence vector, whose $j$-th coordinate $(\mathbf 1_J)_j=1$ if and only if $j\in J$. Then the Lov\'asz extension $f^L$ satisfies $f^L(\mathbf 1_J)=f(J)$ for every $J\subseteq V\setminus\{i\}$. In addition, $f(\cdot)$ is submodular if and only if $f^L(\cdot)$ is convex \citep{lovasz1983submodular}, in which case a subgradient of $f^L(\cdot)$ at $\bx$ is given by
\begin{equation}
    \label{eq:lovasz_greedy_vector}
    w^\sigma_{\sigma(k)}
    :=
    f(S_k^\sigma)-f(S_{k-1}^\sigma),
    \qquad k=1,\ldots,n-1.
\end{equation}

The Lov\'asz extension to the DS function $z_i(\cdot)=g_i(\cdot)-f_i(\cdot)$ is
$$
    z_i^L(\bx)=g_i^L(\bx)-f_i^L(\bx),
$$
thus
$$
    \min_{J\subseteq V\setminus\{i\}} z_i(J)
    =
    \min_{\bx\in[0,1]^{n-1}}
    \bigl\{g_i^L(\bx)-f_i^L(\bx)\bigr\}.
$$
The branching restrictions will be enforced through the corresponding restrictions on the parent-set incidence vector. Hence, pricing admits an exact difference-of-convex reformulation with readily computable subgradients. Section~\ref{sec:dca_pricing} exploits this representation through DCA to obtain a heuristic pricing approach.

The same submodular structure also admits a polyhedral treatment for exact pricing. In particular, the epigraph of the convex Lov\'asz extension $g_i^L(\cdot)$ can be described through supporting inequalities generated from subgradients, while valid inequalities for submodular functions provide an outer approximation of the hypograph of $f_i(J)$ over binary incidence vectors. These inequalities are then used in Section~\ref{sec:exact_pricing} to construct a mixed-integer linear programming (MILP) formulation for pricing. The explicit DS decomposition thus provides a common structural foundation for both heuristic and exact pricing.

\section{DCA-Based Heuristic Algorithms for BNSL}
\label{sec:dca_heuristics}

In this section, we first present the DCA pricing algorithm induced by the DC formulation in Section~\ref{sec:submodular_facts}, and then develop two heuristic solution schemes, RM-DCA and Diving-DCA, that embed this pricing procedure within column generation.

\subsection{DCA-Based Heuristic Pricing}
\label{sec:dca_pricing}

Theorems~\ref{thm:gaussian_ds} and~\ref{thm:multinomial_ds} show that the pricing objective admits a DS representation. By Section~\ref{sec:pricing_oracle_implications}, minimizing the corresponding set function is equivalent to
$$
    \min_{\bx\in [0,1]^{n-1}} z_i^L(\bx)
    =
    g_i^L(\bx)-f_i^L(\bx),
$$
where $g_i^L(\cdot)$ and $f_i^L(\cdot)$ are the convex Lov\'asz extensions of the submodular components $g_i(\cdot)$ and $f_i(\cdot)$, respectively. We suppress the node index and the dependence on the current RMLP dual solution when there is no ambiguity.

We apply the difference-of-convex algorithm (DCA) \citep{el2023difference}, summarized in Algorithm~\ref{alg:dca}. Starting from the incidence vector $\bx^0=\mathbf{1}_{J^0}\in\{0,1\}^{n-1}$ of an initial parent set $J^0$, DCA replaces the second convex component $f^L(\cdot)$ by its affine approximation at $\bx^0$ and minimizes the resulting convex subproblem.

\begin{algorithm}[htbp]
    \caption{DCA-pricing}
    \label{alg:dca}
    \begin{algorithmic}[1]
        \State \textbf{Input:}
        $g^L(\cdot)$, $f^L(\cdot)$, integral initial point $\bx^0$,
        tolerance $\epsilon_1$, iteration limit $T_{\max}$
        \State $t\gets 0$
        \Repeat
            \State Select $\by^t\in\partial f^L(\bx^t)$
            \label{line:subg}
            \State Compute
        $$
            \bx^{t+1}
            \in
            \arg\min_{\bx\in[0,1]^{n-1}}
            \left\{
            g^L(\bx)-\langle\by^t,\bx\rangle
            \right\}
        $$
            \label{line:opt}
            \State $t\gets t+1$
        \Until{$z^L(\bx^{t-1})-z^L(\bx^t)\leq\epsilon_1$
        or $t=T_{\max}$}
        \State \textbf{Output:}
        $J^*$ such that $\bx^t=\mathbf 1_{J^*}$ and its reduced cost $\rc_i:=\bar c_{i\gets J^*}$
    \end{algorithmic}
\end{algorithm}

For node $i$, the algorithm operates on coordinates indexed by $V\setminus\{i\}$. The submodular components $g_i(\cdot)$ and $f_i(\cdot)$ are constructed using the current RMLP dual solution, the regularization parameter, and score-specific quantities: the empirical covariance matrix in the Gaussian case and empirical entropies in the multinomial case. DCA is then applied to the difference of their Lov\'asz extensions, $g_i^L(\cdot)-f_i^L(\cdot)$. Explicit subgradient formulas are provided in Appendix~\ref{appendix:lovasz_extension}.

At iteration $t$, a subgradient $\by^t\in\partial f^L(\bx^t)$ is computed using the construction in~\eqref{eq:lovasz_greedy_vector}. We present their efficient evaluation approaches in Appendix~\ref{appendix:accelerate_dca}. The objective in Line~\ref{line:opt} is convex and piecewise linear. We solve its epigraph formulation using Kelley's cutting-plane method \citep{kelley1960cutting}, generating supporting inequalities from subgradients of $g^L$. The inner procedure terminates when its upper--lower bound gap falls below a prescribed tolerance $\epsilon_1$.

When the DCA subproblem is solved exactly, its objective values are nonincreasing. Indeed, convexity of $f^L$ gives
$$
    f^L(\bx^{t+1})
    \geq
    f^L(\bx^t)
    +
    \langle\by^t,\bx^{t+1}-\bx^t\rangle,
$$
while optimality of $\bx^{t+1}$ for the convex subproblem gives
$$
    g^L(\bx^{t+1})
    -
    \langle\by^t,\bx^{t+1}\rangle
    \leq
    g^L(\bx^t)
    -
    \langle\by^t,\bx^t\rangle.
$$
Combining these inequalities yields
\begin{equation}
    \label{eq:dca_monotone}
    z^L(\bx^{t+1})
    \leq
    z^L(\bx^t).
\end{equation}

Moreover, $z$ and $z^L$ coincide on incidence vectors, so $z^L(\mathbf 1_J)=z(J)$ for every parent set $J$. For a fixed subgradient $\by^t$, the subproblem objective $g^L(\bx)-\langle\by^t,\bx\rangle$ in Line~\ref{line:opt} is the Lov\'asz extension of the submodular function
$$
    J\mapsto g(J)-\sum_{j\in J}y_j^t.
$$
The subproblem therefore admits an integral optimal solution. In particular, every extreme point on $[0,1]^{n-1}$ is an incidence vector, so any extreme-point minimizer directly corresponds to a parent set. We then evaluate its reduced cost $z(J)$ directly. The solution obtained by DCA is heuristic; accordingly, the resulting parent-set column is added to the RMLP only if its reduced cost is negative.

\subsection{Restricted-Master Heuristic with DCA Pricing}
\label{sec:rmip_dca}

\begin{algorithm}[htbp]
    \caption{DCA-Based Restricted-Master Heuristic for BNSL (RM-DCA)}
    \label{alg:rcg}
    \begin{algorithmic}[1]
        \State \textbf{Input}: data matrix $D\in\mathbb R^{N\times n}$,
        regularization parameter $\Lambda$,
        reduced-cost tolerance $\epsilon_2$, DCA parameters $\epsilon_1, T_{\max}$
        \State Initialize cluster set $\hat{\bC}\gets\emptyset$ and candidate parent sets $\hat{\bbP}_i\gets\{\emptyset\}$ for $i=1,\ldots,n$ \label{line:initialize}
        \Repeat
            \State $\mathcal A\gets V$
            \Comment{initialize active pricing nodes}
            \label{line:cg}

            \Repeat
                \Comment{column generation (CG) phase}
                \State Solve the RMLP to obtain optimal dual values $(\lambda^*,\mu^*)$

                \For{$i\in\mathcal A$}
                    \State Choose an initial parent set $J_i^0$ and set
        $\bx_i^0\gets\mathbf{1}_{J_i^0}$
                    \label{line:x0}

                    \State
        $(J_i^*,\rc_i)\gets
        \textsc{DCA-Pricing}(g_i^L,f_i^L,\bx_i^0,\epsilon_1,T_{\max})$\Comment{$g_i^L,f_i^L$ induced by $D,\Lambda,\lambda^*,\mu^*$}

                    \If{$J_i^*\notin\hat{\bbP}_i$ \textbf{and} $\rc_i<-\epsilon_2$}
                        \State $\hat{\bbP}_i\gets
        \hat{\bbP}_i\cup\{J_i^*\}$
                    \Else
                        \State $\mathcal A\gets\mathcal A\setminus\{i\}$
                    \EndIf
                \EndFor
            \Until{$\rc_i\geq-\epsilon_2$ for all $i=1,\ldots,n$}
            \label{line:cg_end}

            \Repeat
                \label{line:rg}
                \Comment{row generation (RG) phase for RMLP}
                \State Solve the RMLP with updated $\hat{\bbP}$ and $\hat{\bC}$
                \State Identify a most violated cluster constraint $C^*$ (if any)
                \If{the cluster constraint for $C^*$ is violated}
                    \State $\hat{\bC}\gets\hat{\bC}\cup\{C^*\}$
                \EndIf
            \Until{no new violated cluster constraint is found}
            \label{line:rg_end}

            \State $G \gets$ Solve the RMIP over the current parent-set pools
        $\hat{\bbP}_i$, $i\in V$, with lazy cycle separation \label{line:IP}
        \Until{the same DAG is obtained in two consecutive iterations}

        \State \textbf{Output}: DAG $G$
    \end{algorithmic}
\end{algorithm}

We next construct a heuristic BNSL algorithm, termed the \emph{DCA-based restricted-master heuristic} (RM-DCA); see Algorithm~\ref{alg:rcg}. RM-DCA embeds DCA-based pricing in a row-and-column generation framework and obtains an integer solution by solving the resulting Restricted Master IP (RMIP). The procedure is intentionally heuristic: DCA does not solve the pricing problem to global optimality, and the selective pricing schedule favors shorter runtimes over complete reoptimization of every pricing problem after each change in the RMLP dual solution.

The initialization in Line~\ref{line:initialize} guarantees a feasible starting RMLP: selecting the empty parent set for every node produces the empty DAG. Each outer iteration then consists of three phases.

\begin{enumerate}
    \item \textbf{Selective column generation}
    (lines~\ref{line:cg}--\ref{line:cg_end}). At the beginning of the phase, every node is active. After solving the RMLP, DCA pricing is called only for the currently active nodes with reduced cost $\rc_i<-\epsilon_2$ for a prescribed threshold $\epsilon_2>0$. A node remains active in the next CG iteration only if its current pricing call produces at least one previously unseen parent set with verified reduced cost below $-\epsilon_2$. Thus, nodes whose preceding DCA call did not produce an improving column are not repriced after the resulting dual changes. This selective schedule empirically reduces the number of pricing calls, but it is a heuristic screening rule and does not certify optimality of the RMLP.

    \item \textbf{Row generation for the RMLP}
    (lines~\ref{line:rg}--\ref{line:rg_end}). For the current parent-set pools, the RMLP is repeatedly solved and a violated cluster constraint is separated and added to $\hat{\bC}$. This phase terminates when the separation procedure (see Appendix~\ref{appendix:row_generation}) finds no violated cluster constraint. Any resulting change in the dual solution is addressed by the pricing phase of the next outer iteration.

    \item \textbf{Restricted-master integer optimization}
    (line~\ref{line:IP}). The RMIP is solved over the generated parent-set columns. Whenever an integer incumbent contains a directed cycle, the cluster inequality associated with the vertices of that cycle is added as a lazy constraint. Consequently, the final RMIP solution is acyclic. All cluster constraints generated by the callback are retained in $\hat{\bC}$ for subsequent RMLP solves.
\end{enumerate}

The three phases are repeated until the restricted-master DAG is unchanged in two consecutive outer iterations, or until a prescribed computational limit is reached.

The routine \textsc{DCA-Pricing} returns candidate parent sets obtained from both the final and intermediate DCA iterates. Each candidate is evaluated using the reduced-cost expression under the current dual solution, and only previously unseen candidates with negative verified reduced cost are added to the restricted master.

Finally, each RMIP is warm-started with the DAG obtained in the preceding outer iteration. Because the parent-set pools only expand and the previous solution is acyclic, that DAG remains representable and feasible in every subsequent RMIP.

\subsection{Diving Heuristic with DCA Pricing}
\label{sec:diving_dca}

We next develop a second heuristic algorithm for BNSL, referred to as \emph{DCA-based diving heuristic} (diving-DCA). This method combines the diving strategy for column-generation-based integer programming \citep{joncour2010column} with the proposed DCA pricing approach. Compared with the restricted-master heuristic, which repeatedly refines the candidate column pool until the restricted master stabilizes, the diving heuristic controls the computational effort by progressively fixing parent-set decisions and therefore performing only a limited number of diving iterations.

At each diving iteration, instead of solving the RMIP, we solve the RMLP with row and column generation. Let $\hat{x}_{i\gets J}$ denote the current fractional value of a parent-set column. Among all unfixed nodes, the algorithm selects the largest fractional variable and fixes
$$
    \hat{x}_{i\gets J}=1,
$$
thereby assigning $J$ as the final parent set of node $i$. All other parent-set variables associated with node $i$ are fixed to $0$. The algorithm then returns to the RMLP and continues the row-and-column generation procedure with this additional fixing. Once a node has been fixed, no further pricing problem is solved for that node, since its parent set has already been determined.

Similar to RM-DCA, each diving iteration contains two phases: selective column generation and row generation. During the column-generation phase, the DCA pricing approach is applied only to unfixed nodes and generates additional parent-set columns with verified negative reduced cost. During the row-generation phase, violated cluster constraints are separated and added to maintain acyclicity of the current RMLP relaxation. Since each diving iteration fixes the parent set of one additional node, the number of iterations on these two phases is bounded by the number of nodes.

To prevent cycles during the sequential fixing process, we maintain a partial hierarchy among the nodes. When the parent set $J$ is fixed for node $i$, every node $j\in J$ is required to precede $i$ in this partial ordering. Future parent-set selections are restricted to respect these hierarchy constraints: a node cannot be selected as a parent of another node if doing so would violate the currently established partial ordering. This ensures that the final graph produced by the diving heuristic is acyclic.

\section{Exact BNSL via Branch-Price-and-Cut}
\label{sec:exact_bnsl}

Exact pricing is the key ingredient that distinguishes the exact branch-price-and-cut algorithm from the heuristic procedures developed in Section~\ref{sec:dca_heuristics}. A node of the branch-and-bound tree can be certified only when no violated cluster constraint remains and no parent-set column with negative reduced cost exists. Hence, the pricing problems must eventually be solved to global optimality.

This section develops an exact pricing method based on the DS structure established in Sections~\ref{sec:submodular_facts}. For each score class, we decompose the score-dependent part of the reduced cost into the difference of two submodular functions. Analogous to \citet{cussens2023branch}, we use an auxiliary-variable representation for the cluster-dual contribution. The remaining nonlinear submodular terms are represented using dynamically generated cutting planes.

\subsection{DS-Based MILP Formulation for Exact Pricing}
\label{sec:ds_pricing_milp}

Fix a node $i$ of the Bayesian network, a branch-and-bound node $\bN$, and an optimal dual solution $(\lambda^*,\mu^*,\pi^*)$ of the current RMLP. Let
$$
    \mathcal U_i:=V\setminus\{i\}
$$
be the candidate-parent ground set. For $\bx\in\{0,1\}^{|\mathcal U_i|}$, define the corresponding parent set
$$
    J(\bx):=\{j\in\mathcal U_i:x_j=1\}.
$$
Branching decisions at $\bN$ are imposed by fixing the corresponding coordinates of $\bx$ to zero or one.

As established in Section~\ref{sec:pricing_set_function}, the cluster-dual contribution is
$$
    q_i(J)
    =
    \sum_{\substack{C\in\hat{\bC}:\\ i\in C}}
    \mu_C^*
    \mathbf{1}\!\left\{
    J\cap(C\setminus\{i\})\neq\emptyset
    \right\}.
$$
For each cluster $C\in\hat{\bC}$ with $i\in C$, introduce a continuous variable $t_C\geq 0$ and impose
$$
    t_C \geq x_j,
    \qquad
    j\in C\setminus\{i\}.
$$
Since $\mu_C^*\geq 0$ and the pricing problem is a minimization, $t_C$ is driven to its smallest feasible value. Therefore, the cluster-dual contribution can be represented in the objective as
$$
    q_i(J(\bx))
    =
    \sum_{\substack{C\in\hat{\bC}:\\ i\in C}}
    \mu_C^* t_C .
$$

It remains to model the score-dependent DS term. To separate this term from the dual contributions, let $\bar g_i$ and $\bar f_i$ denote the score-dependent submodular components satisfying
$$
    c_{i\gets J}=\bar g_i(J)-\bar f_i(J).
$$
For the Gaussian score, these correspond to the two log-determinant components and the modular penalty term in Theorem~\ref{thm:gaussian_ds}; for the multinomial score, they correspond to the two entropy components and the supermodular penalty term in Theorem~\ref{thm:multinomial_ds}.

Introduce continuous variables $\tau$ and $\eta$ to represent, respectively, an upper bound on $\bar g_i(J(\bx))$ and a lower bound on $\bar f_i(J(\bx))$. The pricing problem can  be written conceptually as

\begin{subequations}
    \label{prb:conceptual_exact_pricing}
    \begin{align}
        \min_{\bx,t,\tau,\eta}\quad
        & \tau-\eta
        +\sum_{\substack{C\in\hat{\bC}:\\ i\in C}}
        \mu_C^*t_C
        +\sum_{j\in V \setminus \{i\}}\pi_{ij}^*x_j
        -\lambda_i^*
        \notag\\
        \text{s.t.}\quad
        & \tau \geq \bar g_i(J(\bx)),
        \label{con:g_conceptual}\\
        & \eta \leq \bar f_i(J(\bx)),
        \label{con:f_conceptual}\\
        & t_C \geq x_j,
        && C\in\hat{\bC}:i\in C,\ j\in C\setminus\{i\},
        \label{con:t_lower}\\
        & 0\leq t_C\leq 1,
        && C\in\hat{\bC}:i\in C,
        \label{con:t_bounds}\\
        & \bx\in\{0,1\}^{n-1},
        \label{con:x_binary}\\
        & \bx \text{ satisfies the arc-fixing restrictions at } \bN .
        \label{con:branch_restrictions}
    \end{align}
\end{subequations}

Minimizing the objective in \eqref{prb:conceptual_exact_pricing} yields the reduced cost of the parent-set column represented by $\bx$. The constraints \eqref{con:g_conceptual}--\eqref{con:f_conceptual} represent the epigraph of $\bar g_i(\cdot)$ and the hypograph of $\bar f_i(\cdot)$. In the next subsection, we replace them by two families of linear cutting planes: Lov\'asz-extension epigraph cuts for $\bar g_i(\cdot)$ and submodular hypograph cuts for $\bar f_i(\cdot)$. This yields a finite MILP formulation for exact pricing.

\subsection{Cutting Planes for Exact Pricing}
\label{sec:exact_pricing}

\subsubsection{Epigraph Cuts via the Lov\'asz Extension}

We first describe how to model the epigraph of the submodular term appearing in the pricing formulation. To keep the notation independent of a particular pricing problem, consider a generic submodular function $g:2^{\mathcal U}\to\mathbb R$ on a finite ground set $\mathcal U=\{1,\ldots,d\}$. In the pricing problem for node $i$, this ground set is $\mathcal U=V\setminus\{i\}$, and the vector $\bx$ is the incidence vector of the candidate parent set.

As reviewed in Section~\ref{sec:submodular_facts}, the Lov\'asz extension $g^L:[0,1]^d\to\mathbb R$ is convex and piecewise linear. Hence its epigraph can be represented as the intersection of a finite number of supporting hyperplanes. Specifically, for a permutation $\sigma$ of $\mathcal U$, define
$$
    S_0^\sigma:=\emptyset,
    \qquad
    S_k^\sigma:=\{\sigma(1),\ldots,\sigma(k)\},
    \quad k=1,\ldots,d,
$$
and the corresponding vector $\bs^\sigma\in\mathbb R^d$ by
$$
    s^\sigma_{\sigma(k)}
    :=
    g(S_k^\sigma)-g(S_{k-1}^\sigma),
    \qquad k=1,\ldots,d.
$$
Then the affine function
$$
    g(\emptyset)+(\bs^\sigma)^\top \bx
$$
is a valid underestimate for $g^L(\bx)$.

\begin{proposition}[Lov\'asz epigraph cuts \citep{lovasz1983submodular}]
    \label{prop:lovasz_epigraph_cuts}
    Let $g:2^{\mathcal U}\to\mathbb R$ be submodular, and let $g^L(\cdot)$ be its Lov\'asz extension. The epigraph
    $$
        \mathcal E_{g^L}
        :=
        \left\{
        (\bx,\tau)\in[0,1]^d\times\mathbb R:
        \tau\ge g^L(\bx)
        \right\}
    $$
    is exactly described by the finite family of inequalities
    \begin{equation}
        \label{eq:lovasz_epigraph_cut}
        \tau
        \ge
        g(\emptyset)+(\bs^\sigma)^\top\bx,
        \qquad
        \sigma\in\mathfrak S(\mathcal U),
    \end{equation}
    where $\mathfrak S(\mathcal U)$ denotes the set of all permutations of $\mathcal U$.
\end{proposition}

For any fixed permutation $\sigma$, vector $\bs^\sigma$ defines a subgradient of the convex Lov\'asz extension on the region where the components of $\bx$ are ordered according to $\sigma$. Conversely, for every $\bx\in[0,1]^d$, choosing a permutation $\sigma$ that orders the components of $\bx$ in nonincreasing order gives
$$
    g^L(\bx)
    =
    g(\emptyset)+(\bs^\sigma)^\top\bx.
$$
Thus, the maximum over all such affine functions equals $g^L(\bx)$, and the intersection of the corresponding halfspaces is precisely $\mathcal E_{g^L}$.

In the exact pricing MILP, the nonlinear constraint
$$
    \tau \ge g^L(\bx)
$$
can therefore be enforced by adding inequalities of the form \eqref{eq:lovasz_epigraph_cut}. Since the number of permutations is exponential, we do not include all cuts a priori. Instead, at a candidate solution $\bar{\bx}$, we sort the components of $\bar{\bx}$, compute the corresponding greedy vector $\bs^\sigma$, and add the cut
$$
    \tau
    \ge
    g(\emptyset)+(\bs^\sigma)^\top\bx
$$
whenever it is violated through solver callbacks. Because $g^L(\mathbf 1_J)=g(J)$ for every parent set $J$, these cuts model the epigraph of the submodular term exactly at all binary solutions.

\subsubsection{Hypograph Cuts for the Submodular Term \texorpdfstring{$f$}{f}}
\label{sec:hypograph_cuts}

The second nonlinear component in the pricing objective is the term $-f(J)$. In the MILP formulation, this term is represented through an auxiliary variable $\eta$ satisfying
$$
    \eta \le f(J(\bx)).
$$
We therefore model this hypograph constraint by valid linear upper bounds on $f(J(\bx))$.

We again describe the construction for a generic submodular function $f:2^{\mathcal U}\to\mathbb R$ on a finite ground set $\mathcal U=\{1,\ldots,d\}$. For $j\in\mathcal U$ and $S\subseteq\mathcal U\setminus\{j\}$, define the marginal gain
\begin{equation}
    \label{eq:define_rho}
    \rho_j(S):=f(S\cup\{j\})-f(S).
\end{equation}
For a binary vector $\bx\in\{0,1\}^d$, let
$$
    S(\bx):=\{j\in\mathcal U:x_j=1\}.
$$
The hypograph of $f$ over binary incidence vectors is
$$
    \bH_f
    :=
    \left\{
    (\bx,\eta)\in\{0,1\}^d\times\mathbb R:
    \eta\le f(S(\bx))
    \right\}.
$$

\begin{proposition}[Submodular hypograph inequalities \citep{nemhauser1981maximizing}]
    \label{prop:hypograph_cuts}
    Let $f:2^{\mathcal U}\to\mathbb R$ be submodular. Then either of the following two families, taken separately and imposed for all $S\subseteq\mathcal U$, together with the binary restrictions $\bx\in\{0,1\}^d$, describes $\bH_f$ exactly:
    \begin{subequations}
        \label{eq:hypograph_families}
        \begin{align}
            \eta
            &\le
            f(S)
            -
            \sum_{j\in S}
            \rho_j(\mathcal U\setminus\{j\})(1-x_j)
            +
            \sum_{j\in\mathcal U\setminus S}
            \rho_j(S)x_j,
            && S\subseteq\mathcal U,
            \label{eq:hypo_cut_1}
            \\
            \eta
            &\le
            f(S)
            -
            \sum_{j\in S}
            \rho_j(S\setminus\{j\})(1-x_j)
            +
            \sum_{j\in\mathcal U\setminus S}
            \rho_j(\emptyset)x_j,
            && S\subseteq\mathcal U.
            \label{eq:hypo_cut_2}
        \end{align}
    \end{subequations}
    Specifically, each inequality is valid for $(\bx,\eta)\in \bH_f$, and either inequality indexed by $S$ is tight at $(\bx,\eta) = (\mathbf 1_S,f(S))$.
\end{proposition}

The inequalities in \eqref{eq:hypograph_families} are classical submodular upper bounds \citep{nemhauser1981maximizing,ahmed2011maximizing}. For a fixed reference set $S$, the right-hand side is a linear function of $\bx$ that upper-bounds $f(S(\bx))$ for every binary $\bx$. Moreover, when $\bx=\mathbf 1_S$, the right-hand sides of both inequalities equal $f(S)$. Therefore, once the cut indexed by the current set $S(\bx)$ is present, the constraint enforces the exact value of the hypograph variable at that binary point.

As with the Lov\'asz epigraph cuts, the complete hypograph description contains exponentially many inequalities, so we generate them dynamically. Given a candidate binary solution $\bar{\bx}$, we set $\bar S=S(\bar{\bx})$ and add one or both cuts in \eqref{eq:hypograph_families} with $S=\bar S$ whenever they are violated. With the full family of cuts, the MILP represents the pricing objective exactly; with a restricted family, it gives an outer approximation that is progressively tightened during the cutting-plane procedure.

\subsection{LP Certification and Valid Node Bounds}
\label{sec:lp_certification}

Exact pricing, together with row generation, provides the certification mechanism for the LP relaxation at a branch-and-bound node. If the current RMLP solution has no violated cluster constraint and the exact pricing problem has nonnegative optimal value for every node $i\in V$, then the full node LP relaxation is solved to optimality.

In our branch-price-and-cut implementation, we do not necessarily iterate exact pricing to closure at every node. Instead, for efficiency, we solve each exact pricing problem once at the current RMLP dual solution. This single pricing pass may still reveal negative-reduced-cost columns, and therefore may not certify LP optimality at the node. Nevertheless, it yields a valid lower bound on the full node LP value.

Let $\bar z_{\mathrm{LP}}(\bN)$ denote the current RMLP objective value at branch-and-bound node $\bN$, before adding any columns generated by this exact pricing pass. For each $i\in V$, let
$$
    \rc_i(\bN)
    :=
    \min_{J\in\bbP_i^{\bN}}
    \bar c_{i\gets J}
$$
be the optimal reduced cost of the exact pricing problem for node $i$ under the current RMLP dual solution.

\begin{lemma}[Valid node lower bound]
    \label{lemma:node_LB}
    The value
    $$
        v(\bN)
        :=
        \bar z_{\mathrm{LP}}(\bN)
        +
        \sum_{i\in V}\rc_i(\bN)
    $$
    is a valid lower bound on the full master LP value at node $\bN$. That is, if $z_{\mathrm{LP}}(\bN)$ denotes the optimal value of the full node LP relaxation, then
    $$
        v(\bN)\le z_{\mathrm{LP}}(\bN).
    $$
\end{lemma}

The proof is given in Appendix~\ref{appendix:proof_lb}.

\subsection{Overall Branch-Price-and-Cut Algorithm}
\label{sec:bpc_algorithm}

\begin{algorithm}[htbp]
    \caption{Branch-Price-and-Cut for Bayesian Network Structure Learning}
    \label{alg:branch_and_price}
    \begin{algorithmic}[1]
        \State \textbf{Input}: data $D$, regularization parameter $\Lambda$,
        optimality tolerance $\epsilon$
        \State Initialize $\bL\gets\emptyset$, $UB\gets\infty$, $LB\gets-\infty$,
        and incumbent solution $\bx^*\gets\emptyset$ \label{line:initialize_bpc}
        \State Create the root node $\bN_{\mathrm{root}}$ with
        $$
            \Omega_{\mathrm{obl}}(\bN_{\mathrm{root}})=\emptyset,
            \qquad
            \Omega_{\mathrm{forb}}(\bN_{\mathrm{root}})
            =
            \{(i,i):i\in V\}.
        $$
        \State
        $(v(\bN_{\mathrm{root}}),\bx^*,UB,\mathrm{status})
        \gets
        \textsc{ProcessNode}(\bN_{\mathrm{root}})$
        \label{line:solve_root_alg1}
        \If{$\mathrm{status}=\mathrm{active}$}
            \State $\bL\gets\bL\cup\{\bN_{\mathrm{root}}\}$
        \EndIf \label{line:root_node_end}

        \While{$\bL\neq\emptyset$}
        \label{line:while_loop_start_bpc}
            \State $LB\gets\min_{\bN\in\bL} v(\bN)$
            \label{line:update_LB}
            \If{$UB-LB\leq\epsilon$}
                \State \textbf{break}
            \EndIf

            \State Select $\bN\in\bL$ with minimal $v(\bN)$
            \Comment{best-bound selection}

            \State $\bL\gets\bL\setminus\{\bN\}$ \label{line:best_bound_search}

            \State Choose a branching arc $y_{i\gets j}$
            \label{line:branching}

            \State Create child $\bN_0$ with
        $$
            \Omega_{\mathrm{forb}}(\bN_0)
            =
            \Omega_{\mathrm{forb}}(\bN)\cup\{(i,j)\},
            \qquad
            \Omega_{\mathrm{obl}}(\bN_0)
            =
            \Omega_{\mathrm{obl}}(\bN).
        $$
            \State Create child $\bN_1$ with
        $$
            \Omega_{\mathrm{obl}}(\bN_1)
            =
            \Omega_{\mathrm{obl}}(\bN)\cup\{(i,j)\},
            \qquad
            \Omega_{\mathrm{forb}}(\bN_1)
            =
            \Omega_{\mathrm{forb}}(\bN).
        $$ \label{line:branch_end}

            \For{$s\in\{0,1\}$} \label{line:solve_child_node_start}
                \State
        $(v(\bN_s),\bx^*,UB,\mathrm{status})
        \gets
        \textsc{ProcessNode}(\bN_s)$
                \If{$\mathrm{status}=\mathrm{active}$ and
        $v(\bN_s)<UB-\epsilon$}
                    \State $\bL\gets\bL\cup\{\bN_s\}$
                \EndIf
            \EndFor \label{line:solve_child_node_end}
        \EndWhile
        \label{line:while_loop_end_bpc}

        \State \Return incumbent solution $\bx^*$ and objective value $UB$ \label{line:bpc_end}

    \end{algorithmic}
\end{algorithm}

Algorithm~\ref{alg:branch_and_price} summarizes the branch-price-and-cut framework used to solve the full BNSL IP \eqref{prb:masterIP}. The algorithm follows a standard branch-and-bound structure, with each node processed by row generation and column generation. A branch-and-bound node $\bN$ is specified by two sets of arc decisions: $\Omega_{\mathrm{obl}}(\bN)$ contains arcs that must be present, and $\Omega_{\mathrm{forb}}(\bN)$ contains arcs that are forbidden. These decisions restrict the pricing domains through the branch-compatible parent-set families $\bbP_i^{\bN}$.

The algorithm proceeds as follows. Lines~\ref{line:initialize_bpc}-\ref{line:root_node_end} initialize the global bounds and incumbent, construct the root node with empty obligatory arcs set $\Omega_{\mathrm{obl}}(\bN)$ and all self-loops forbidden, and solve it using \textsc{ProcessNode$(\cdot)$}. The root node is added to the open-node list $\bL$ if it is not pruned. At each iteration, Lines~\ref{line:while_loop_start_bpc}-\ref{line:best_bound_search} update the global lower bound, check the optimality gap, and select the active node with the smallest lower bound according to the best-bound strategy. Lines~\ref{line:branching}-\ref{line:branch_end} perform arc branching by selecting an arc $y_{i\gets j}$ and creating two child nodes corresponding to forbidding and enforcing this arc, respectively. Lines~\ref{line:solve_child_node_start}-\ref{line:solve_child_node_end} solve the two child nodes using \textsc{ProcessNode}$(\cdot)$ and add those that remain active (i.e., not pruned) to $\bL$. The procedure repeats until $\bL$ is empty or the prescribed optimality tolerance is reached, at which point the algorithm returns the best incumbent solution (Lines~\ref{line:while_loop_end_bpc}-\ref{line:bpc_end}).

The procedure \textsc{ProcessNode}$(\cdot)$ is treated as a node-level oracle in the main text. Given a node $\bN$, it solves the restricted master relaxation with row generation and exact pricing, updates the incumbent solution together with $UB$ whenever a better DAG is found, and returns a valid node lower bound $v(\bN)$. If the node can be pruned by infeasibility, by bound, or by integrality, \textsc{ProcessNode}$(\bN)$ reports this status as \emph{pruned}; otherwise, the node remains active. An active node with an integral RMIP solution is not immediately eligible for branching. In this case, \textsc{ProcessNode}$(\bN)$ is called repeatedly to further solve the node until it is either pruned or yields a fractional solution that is eligible for branching.

The algorithm maintains an incumbent upper bound $UB$ and a global lower bound $LB$. Since each active node $\bN$ has a valid lower bound $v(\bN)$, the global lower bound is
$$
    LB=\min_{\bN\in\bL} v(\bN),
$$
where $\bL$ is the list of active branch-and-bound nodes. The algorithm terminates when the open list is empty or when the relative or absolute optimality gap satisfies the prescribed tolerance.

This high-level branch-price-and-cut framework does not depend on a particular pricing method. In our implementation, $\textsc{ProcessNode}(\cdot)$ uses the exact pricing approach developed in Section~\ref{sec:exact_pricing} to certify optimality of the node LP relaxation or to compute a valid node lower bound via Lemma~\ref{lemma:node_LB}. The details of node processing is provided in Appendix~\ref{appendix:node_processing}, and some acceleration techniques are described in Appendix~\ref{appendix:node_processing}.

\section{Numerical Results}

In this section, we evaluate the efficiency of our proposed methods on solving BNSL IP: (i) inexact CG-based heuristic with DCA pricing (RM-DCA, Diving-DCA), and (ii) the exact branch-price-and-cut framework (BPC) described in Algorithm \ref{alg:branch_and_price}.

\subsection{Experimental Setup}
We evaluate the proposed methods on synthetic network data generated following existing simulation designs. We compare their performance against four baselines: GOBNILP \citep{cussens2020gobnilp}, stable-PC \citep{colombo2014order}, HC \citep{heckerman1995learning}, and MMHC \citep{tsamardinos2006max}. We focus particularly on GOBNILP, a score-based method that uses the same parent-set IP formulation within a closely related branch-and-cut framework \citep{cussens2020gobnilp}. Its standard implementation controls the exponential number of parent-set variables by restricting the parent-set size and pruning the candidate parent sets. In contrast, our approach retains the full parent-set space and exploits the difference-of-submodular structure of the pricing problem to generate promising columns efficiently on demand. The other baselines represent complementary approaches: HC performs score-based greedy local search, stable-PC learns graph structure through conditional independence tests, and MMHC combines constraint-based skeleton learning with score-based search.

For all score-based approaches, we use the BIC score as the scoring function. All methods are tested on both continuous and discrete datasets. Our column generation algorithm is implemented in Python, and we use the Python interface to GOBNILP. For GOBNILP, we set the maximum parent-set size to $4$, whose performance is slightly better than the default size $3$ in our preliminary experiments. The remaining baseline methods (stable-PC, HC, MMHC) are run via the \texttt{bnlearn} package in R. All IP-related experiments are conducted on a Linux machine with two Intel Xeon Platinum 8575C processors, with the number of threads fixed to 1. All IPs are solved using Gurobi 11.0.3. A time limit of 3 hours is imposed on each instance.

The following sections introduce the data and metrics we use in our experiments.

\subsubsection*{Synthetic Data}
\label{sec:synthetic_data}

We evaluate all methods on synthetic continuous Gaussian and discrete multinomial data generated from randomly sampled DAGs. We characterize an instance by $(n,N,d)$, where $n$ is the number of nodes, $N$ is the sample size, and $d$ is the average in-degree of the ground-truth DAG. We consider
$$
    n\in\{10,15,20,25\},\qquad
    N\in\{5000,20000\},\qquad
    d\in\{0.5,1,1.5,2\}.
$$
For each reported configuration, we generate 10 independent DAG instances with the same values of $(n,N,d)$ and report the average performance metrics. The detailed procedures for generating the DAG structures and simulating the continuous and multinomial data are provided in Appendix~\ref{appendix:synthetic_data_generation}.

\subsubsection*{Performance Metrics}
We compare the score-based methods (RM-DCA, BPC and GOBNILP) using two criteria: (i) the BIC score gap between the predicted graph and the true graph, and (ii) the runtime of the Python implementations of the methods. The BIC score gap is defined as
$$
    \text{gap} = \frac{\text{BIC}_{\text{method}} - \text{BIC}_{\text{true}}}
    {\text{BIC}_{\text{true}}}.
$$
Since the score values are negative and we want to maximize this score, a better solution, from an optimization point of view, yields a smaller gap. It is possible to yield a negative score gap, when the method finds a graph that has score better than the true graph. For BPC, we also record its optimality gap after solving the root node and final optimality gap.

For all methods, we assess graph recovery using three accuracy metrics: (1) precision, i.e., the proportion of predicted edges that are present in the true graph; (2) recall, i.e., the proportion of true edges that are correctly recovered in the predicted graph; and (3) structural Hamming distance (SHD), i.e., the minimum number of edge additions, deletions, or reversals required to transform one graph into the other. Prior to computing these metrics, we convert both the predicted and true graphs into their corresponding essential graphs \citep{andersson1997characterization}, which represent their Markov equivalence classes.

\subsection{Performance comparison on score optimization}

\begin{table}[tbp]
    \centering
    \caption{Average score gap and time for RM-DCA, Diving-DCA and GOBNILP (data type = C).}
    \label{tab:score_time_heuristics_c}
    \small
    \setlength{\tabcolsep}{5pt}
    \resizebox{\linewidth}{!}{%
        \begin{tabular}{rrr|rrr|rrr}
            \toprule
            \multicolumn{3}{c}{\textbf{graph}} & \multicolumn{3}{c}{\textbf{score gap}} & \multicolumn{3}{c}{\textbf{time}} \\
            $n$ & $N$ & $d$ & RM-DCA & Diving-DCA & GOBNILP & RM-DCA & Diving-DCA & GOBNILP \\
            \midrule
            10 & 5000 & 0.5 & \textbf{0.00\%} & \textbf{0.00\%} & \textbf{0.00\%} & 0.51 & \textbf{0.34} & 4.76 \\
            10 & 5000 & 1 & 0.02\% & 0.06\% & \textbf{0.00\%} & 3.22 & \textbf{1.13} & 6.63 \\
            10 & 5000 & 1.5 & 0.05\% & 0.64\% & \textbf{0.01\%} & 8.83 & \textbf{1.91} & 12.86 \\
            10 & 5000 & 2 & \textbf{0.04\%} & 0.39\% & 0.29\% & 16.53 & \textbf{2.58} & 29.95 \\
            10 & 20000 & 0.5 & \textbf{0.00\%} & \textbf{0.00\%} & \textbf{0.00\%} & \textbf{0.53} & 14.45 & 2.65 \\
            10 & 20000 & 1 & 0.05\% & 0.06\% & \textbf{0.00\%} & 3.78 & \textbf{1.02} & 8.68 \\
            10 & 20000 & 1.5 & \textbf{0.00\%} & 0.03\% & 0.04\% & 8.82 & \textbf{1.84} & 26.53 \\
            10 & 20000 & 2 & \textbf{0.06\%} & 0.70\% & 0.44\% & 14.34 & \textbf{2.49} & 28.97 \\
            15 & 5000 & 0.5 & \textbf{0.00\%} & \textbf{0.00\%} & \textbf{0.00\%} & 2.06 & \textbf{1.36} & 4.25 \\
            15 & 5000 & 1 & \textbf{0.03\%} & 0.08\% & 0.09\% & 17.97 & \textbf{7.04} & 149.74 \\
            15 & 5000 & 1.5 & \textbf{0.11\%} & 0.25\% & 0.12\% & 65.05 & \textbf{20.92} & 2548.20 \\
            15 & 5000 & 2 & \textbf{0.05\%} & 0.42\% & 0.51\% & 184.79 & \textbf{44.12} & 4597.95 \\
            15 & 20000 & 0.5 & 0.02\% & \textbf{0.00\%} & \textbf{0.00\%} & \textbf{2.31} & 47.30 & 2.93 \\
            15 & 20000 & 1 & \textbf{0.00\%} & 0.22\% & 0.01\% & \textbf{15.94} & 124.84 & 354.88 \\
            15 & 20000 & 1.5 & \textbf{0.04\%} & 0.44\% & 0.11\% & \textbf{65.96} & 151.58 & 2416.28 \\
            15 & 20000 & 2 & \textbf{0.08\%} & 0.26\% & 0.48\% & 248.72 & \textbf{100.50} & 5357.27 \\
            20 & 5000 & 0.5 & \textbf{0.00\%} & 0.02\% & \textbf{0.00\%} & \textbf{6.96} & 31.74 & 9.20 \\
            20 & 5000 & 1 & \textbf{0.01\%} & 0.22\% & 0.09\% & \textbf{80.79} & 113.80 & 3929.81 \\
            20 & 5000 & 1.5 & \textbf{0.05\%} & 0.74\% & 0.38\% & 321.78 & \textbf{120.89} & 10457.25 \\
            20 & 5000 & 2 & \textbf{0.11\%} & 0.21\% & 1.22\% & 920.01 & \textbf{145.45} & 10800.00 \\
            20 & 20000 & 0.5 & \textbf{0.00\%} & \textbf{0.00\%} & \textbf{0.00\%} & \textbf{6.27} & 196.51 & 10.28 \\
            20 & 20000 & 1 & \textbf{0.01\%} & 0.15\% & 0.18\% & \textbf{76.96} & 500.22 & 4849.47 \\
            20 & 20000 & 1.5 & \textbf{0.04\%} & 0.46\% & 0.29\% & \textbf{362.73} & 656.43 & 10482.05 \\
            20 & 20000 & 2 & \textbf{0.09\%} & 0.75\% & 1.55\% & 1207.39 & \textbf{341.71} & 10800.00 \\
            25 & 5000 & 0.5 & \textbf{0.00\%} & \textbf{0.00\%} & \textbf{0.00\%} & 12.61 & \textbf{11.33} & 13.15 \\
            25 & 5000 & 1 & \textbf{0.05\%} & 0.29\% & 0.07\% & 225.66 & \textbf{119.56} & 9326.31 \\
            25 & 5000 & 1.5 & 1.82\% & \textbf{0.40\%} & 0.44\% & 1947.70 & \textbf{238.65} & 10800.00 \\
            25 & 5000 & 2 & 3.88\% & \textbf{0.69\%} & 1.68\% & 4557.91 & \textbf{779.37} & 10800.00 \\
            25 & 20000 & 0.5 & \textbf{0.00\%} & 0.02\% & \textbf{0.00\%} & \textbf{12.51} & 504.77 & 12.87 \\
            25 & 20000 & 1 & 0.03\% & 0.28\% & \textbf{0.02\%} & \textbf{236.22} & 1767.91 & 9887.72 \\
            25 & 20000 & 1.5 & \textbf{0.02\%} & 0.34\% & 0.42\% & \textbf{1099.12} & 2913.15 & 10800.00 \\
            25 & 20000 & 2 & \textbf{0.05\%} & 0.43\% & 1.51\% & 3875.23 & \textbf{1501.72} & 10800.00 \\
            \bottomrule
        \end{tabular}%
    }\par\smallskip
    \parbox{\linewidth}{\footnotesize *Each value is the average or count over 10 independent instances. Time limit: 3\,h.}
\end{table}

The heuristic results show different behavior for the two score classes. For continuous Gaussian data, as shown in Table~\ref{tab:score_time_heuristics_c}, RM-DCA usually obtains the smallest score gap, especially on medium and large instances. Diving-DCA is often faster, particularly on denser instances, but its solution quality is slightly weaker. GOBNILP becomes more expensive as the graph size and density increase and reaches the time limit on several dense instances.

For discrete multinomial data, as shown in Table~\ref{tab:score_time_heuristics_d}, GOBNILP performs significantly better. It gives the best score gaps in most settings and is often the fastest method when $n$ is large. The two DCA-based methods remain applicable, and Diving-DCA is usually faster than RM-DCA, but their score gaps are larger. This suggests that the DCA pricing heuristic is more effective for the Gaussian score than for the multinomial score. One possible reason is the highly supermodular penalty term in the multinomial score: in each DCA iteration, this term is handled through a local linear approximation, which may lead to less reliable search directions and weaker pricing columns. This also suggests that the discrete case may benefit more from methods that exploit the DS structure exactly, such as the MILP-based exact pricing approach, where the supermodular penalty is retained in the submodular hypograph formulation rather than only approximated locally.

\begin{table}[tbp]
    \centering
    \caption{Average score gap and time for RM-DCA, Diving-DCA and GOBNILP (data type = D).}
    \label{tab:score_time_heuristics_d}
    \small
    \setlength{\tabcolsep}{5pt}
    \resizebox{\linewidth}{!}{%
        \begin{tabular}{rrr|rrr|rrr}
            \toprule
            \multicolumn{3}{c}{\textbf{graph}} & \multicolumn{3}{c}{\textbf{score gap}} & \multicolumn{3}{c}{\textbf{time}} \\
            $n$ & $N$ & $d$ & RM-DCA & Diving-DCA & GOBNILP & RM-DCA & Diving-DCA & GOBNILP \\
            \midrule
            10 & 5000 & 0.5 & 0.08\% & 0.02\% & \textbf{0.00\%} & 5.23 & \textbf{1.03} & 5.23 \\
            10 & 5000 & 1 & 0.27\% & 0.27\% & \textbf{0.00\%} & 7.73 & \textbf{1.36} & 3.18 \\
            10 & 5000 & 1.5 & 0.55\% & 0.64\% & \textbf{-0.29\%} & 8.80 & \textbf{1.56} & 4.17 \\
            10 & 5000 & 2 & -5.82\% & -5.57\% & \textbf{-6.73\%} & 9.68 & \textbf{1.70} & 3.73 \\
            10 & 20000 & 0.5 & \textbf{0.00\%} & 0.05\% & \textbf{0.00\%} & 22.21 & \textbf{2.14} & 3.26 \\
            10 & 20000 & 1 & 0.18\% & 0.23\% & \textbf{0.00\%} & 33.95 & \textbf{2.68} & 4.55 \\
            10 & 20000 & 1.5 & 0.37\% & 0.64\% & \textbf{0.04\%} & 43.08 & \textbf{3.22} & 5.52 \\
            10 & 20000 & 2 & -0.13\% & -0.23\% & \textbf{-1.16\%} & 48.16 & \textbf{3.81} & 7.52 \\
            15 & 5000 & 0.5 & 0.16\% & 0.20\% & \textbf{0.00\%} & 19.23 & 8.50 & \textbf{2.88} \\
            15 & 5000 & 1 & 1.11\% & 0.80\% & \textbf{-0.31\%} & 29.09 & 10.03 & \textbf{2.96} \\
            15 & 5000 & 1.5 & 1.87\% & 2.15\% & \textbf{-0.30\%} & 42.21 & 11.29 & \textbf{3.12} \\
            15 & 5000 & 2 & -2.06\% & -1.91\% & \textbf{-4.50\%} & 43.34 & 11.39 & \textbf{3.29} \\
            15 & 20000 & 0.5 & 0.16\% & 0.02\% & \textbf{0.00\%} & 90.87 & 25.57 & \textbf{3.63} \\
            15 & 20000 & 1 & 0.64\% & 0.91\% & \textbf{0.06\%} & 161.42 & 35.52 & \textbf{5.26} \\
            15 & 20000 & 1.5 & 2.33\% & 2.28\% & \textbf{0.09\%} & 198.45 & 41.62 & \textbf{6.80} \\
            15 & 20000 & 2 & 1.89\% & 2.00\% & \textbf{-0.50\%} & 235.02 & 44.11 & \textbf{8.39} \\
            20 & 5000 & 0.5 & 0.76\% & 0.70\% & \textbf{0.00\%} & 53.42 & 28.89 & \textbf{5.92} \\
            20 & 5000 & 1 & 0.63\% & 0.70\% & \textbf{-0.81\%} & 69.94 & 32.70 & \textbf{6.15} \\
            20 & 5000 & 1.5 & -0.16\% & -0.10\% & \textbf{-2.50\%} & 79.61 & 34.48 & \textbf{6.23} \\
            20 & 5000 & 2 & -5.44\% & -5.66\% & \textbf{-8.40\%} & 81.97 & 35.83 & \textbf{6.76} \\
            20 & 20000 & 0.5 & 0.49\% & 0.26\% & \textbf{0.00\%} & 226.97 & 105.10 & \textbf{8.06} \\
            20 & 20000 & 1 & 1.50\% & 1.60\% & \textbf{-0.03\%} & 407.03 & 137.88 & \textbf{9.08} \\
            20 & 20000 & 1.5 & 2.06\% & 2.20\% & \textbf{-0.26\%} & 530.67 & 153.06 & \textbf{15.04} \\
            20 & 20000 & 2 & 1.49\% & 1.46\% & \textbf{-1.76\%} & 555.54 & 167.00 & \textbf{19.71} \\
            25 & 5000 & 0.5 & 1.24\% & 0.85\% & \textbf{0.00\%} & 85.80 & 66.70 & \textbf{14.97} \\
            25 & 5000 & 1 & 1.84\% & 2.26\% & \textbf{-0.18\%} & 159.25 & 75.14 & \textbf{15.15} \\
            25 & 5000 & 1.5 & 0.00\% & 0.04\% & \textbf{-3.67\%} & 147.84 & 79.24 & \textbf{15.71} \\
            25 & 5000 & 2 & -5.03\% & -4.64\% & \textbf{-8.87\%} & 154.26 & 78.66 & \textbf{15.56} \\
            25 & 20000 & 0.5 & 0.70\% & 0.42\% & \textbf{0.00\%} & 475.82 & 279.86 & \textbf{20.28} \\
            25 & 20000 & 1 & 1.89\% & 1.70\% & \textbf{0.01\%} & 777.54 & 337.59 & \textbf{31.03} \\
            25 & 20000 & 1.5 & 1.46\% & 1.62\% & \textbf{-1.18\%} & 1062.29 & 377.01 & \textbf{42.06} \\
            25 & 20000 & 2 & 1.65\% & 2.04\% & \textbf{-2.75\%} & 975.42 & 378.24 & \textbf{34.88} \\
            \bottomrule
        \end{tabular}%
    }\par\smallskip
    \parbox{\linewidth}{\footnotesize *Each value is the average or count over 10 independent instances. Time limit: 3\,h.}
\end{table}

\begin{table}[tbp]
    \centering
    \caption{BPC performance summary (data type = C).}
    \label{tab:bpc_c}
    \small
    \setlength{\tabcolsep}{5pt}
    \resizebox{\linewidth}{!}{%
        \begin{tabular}{rrr|rrrrrrr}
            \toprule
            \multicolumn{3}{c}{\textbf{graph}} & \multicolumn{7}{c}{\textbf{BPC}} \\
            $n$ & $N$ & $d$ & score gap & time & time find sol & \# solved (/10) & root opt gap & opt gap & \# explored nodes \\
            \midrule
            10 & 5000 & 0.5 & 0.00\% & 3.51 & 0.66 & 10 & 0.75\% & 0.00\% & 3.40 \\
            10 & 5000 & 1 & 0.00\% & 1832.01 & 11.06 & 9 & 2.87\% & 0.01\% & 97.80 \\
            10 & 5000 & 1.5 & \textbf{0.00\%} & 6672.47 & 39.83 & 4 & 4.98\% & 0.53\% & 180.90 \\
            10 & 5000 & 2 & \textbf{0.00\%} & 10800.00 & 525.16 & 0 & 8.21\% & 1.53\% & 177.30 \\
            10 & 20000 & 0.5 & 0.00\% & 3.96 & 0.70 & 10 & 0.90\% & 0.00\% & 4.60 \\
            10 & 20000 & 1 & 0.00\% & 3802.25 & 5.90 & 8 & 3.00\% & 0.05\% & 213.70 \\
            10 & 20000 & 1.5 & 0.00\% & 6876.34 & 30.71 & 4 & 6.10\% & 1.00\% & 201.30 \\
            10 & 20000 & 2 & \textbf{0.00\%} & 10800.00 & 124.41 & 0 & 9.20\% & 1.94\% & 151.50 \\
            15 & 5000 & 0.5 & 0.00\% & 158.11 & 5.70 & 10 & 0.67\% & 0.00\% & 10.90 \\
            15 & 5000 & 1 & \textbf{0.00\%} & 8734.92 & 501.97 & 2 & 4.70\% & 1.33\% & 78.50 \\
            15 & 5000 & 1.5 & \textbf{0.00\%} & 10800.00 & 1203.88 & 0 & 7.39\% & 4.76\% & 18.30 \\
            15 & 5000 & 2 & \textbf{0.01\%} & 10800.00 & 3784.44 & 0 & 10.59\% & 9.08\% & 4.60 \\
            15 & 20000 & 0.5 & 0.00\% & 74.06 & 6.19 & 10 & 0.90\% & 0.00\% & 8.90 \\
            15 & 20000 & 1 & 0.00\% & 8322.82 & 107.11 & 3 & 4.03\% & 1.42\% & 74.20 \\
            15 & 20000 & 1.5 & \textbf{0.00\%} & 10800.00 & 1837.66 & 0 & 8.72\% & 5.53\% & 15.00 \\
            15 & 20000 & 2 & \textbf{0.00\%} & 10800.00 & 3847.11 & 0 & 11.31\% & 10.01\% & 4.70 \\
            \bottomrule
        \end{tabular}%
    }\par\smallskip
    \parbox{\linewidth}{\footnotesize *Each value is the average over 10 independent instances, except \# solved (count). Time limit: 3\,h. Highlighted values indicate that BPC outperforms both DCA and GI.}
\end{table}

\begin{table}[tbp]
    \centering
    \caption{BPC performance summary (data type = D).}
    \label{tab:bpc_d}
    \small
    \setlength{\tabcolsep}{5pt}
    \resizebox{\linewidth}{!}{%
        \begin{tabular}{rrr|rrrrrrr}
            \toprule
            \multicolumn{3}{c}{\textbf{graph}} & \multicolumn{7}{c}{\textbf{BPC}} \\
            $n$ & $N$ & $d$ & score gap & time & time find sol & \# solved (/10) & root opt gap & opt gap & \# explored nodes \\
            \midrule
            10 & 5000 & 0.5 & 0.00\% & 10.59 & 1.62 & 10 & 0.33\% & 0.00\% & 3.80 \\
            10 & 5000 & 1 & 0.00\% & 41.83 & 4.14 & 10 & 0.94\% & 0.00\% & 12.50 \\
            10 & 5000 & 1.5 & -0.29\% & 57.14 & 11.53 & 10 & 0.92\% & 0.00\% & 16.00 \\
            10 & 5000 & 2 & -6.73\% & 79.48 & 8.44 & 10 & 1.11\% & 0.00\% & 19.20 \\
            10 & 20000 & 0.5 & 0.00\% & 16.36 & 3.65 & 10 & 0.43\% & 0.00\% & 5.00 \\
            10 & 20000 & 1 & 0.00\% & 97.74 & 5.84 & 10 & 1.19\% & 0.00\% & 25.80 \\
            10 & 20000 & 1.5 & \textbf{0.00\%} & 212.71 & 7.99 & 10 & 2.29\% & 0.00\% & 52.60 \\
            10 & 20000 & 2 & \textbf{-1.28\%} & 396.64 & 31.95 & 10 & 2.42\% & 0.00\% & 77.00 \\
            15 & 5000 & 0.5 & 0.00\% & 1054.95 & 255.52 & 10 & 0.31\% & 0.00\% & 4.80 \\
            15 & 5000 & 1 & -0.31\% & 5305.38 & 469.61 & 9 & 0.86\% & 0.00\% & 22.60 \\
            15 & 5000 & 1.5 & -0.30\% & 6854.78 & 428.19 & 9 & 0.98\% & 0.01\% & 29.30 \\
            15 & 5000 & 2 & -4.50\% & 7037.68 & 586.19 & 8 & 1.02\% & 0.02\% & 27.60 \\
            15 & 20000 & 0.5 & 0.00\% & 2523.76 & 340.93 & 10 & 0.44\% & 0.00\% & 7.70 \\
            15 & 20000 & 1 & \textbf{0.00\%} & 9087.37 & 804.16 & 3 & 1.96\% & 0.15\% & 32.20 \\
            15 & 20000 & 1.5 & \textbf{0.00\%} & 10550.16 & 1011.23 & 1 & 3.29\% & 0.50\% & 34.40 \\
            15 & 20000 & 2 & \textbf{-0.70\%} & 10800.00 & 1843.34 & 0 & 3.19\% & 0.46\% & 28.20 \\
            \bottomrule
        \end{tabular}%
    }\par\smallskip
    \parbox{\linewidth}{\footnotesize *Each value is the average over 10 independent instances, except \# solved (count). Time limit: 3\,h. Highlighted values indicate that BPC outperforms both DCA and GI.}
\end{table}

Tables~\ref{tab:bpc_c} and~\ref{tab:bpc_d} report the branch-price-and-cut results. The columns report: ``score gap'', the BIC score gap between the learned DAG and the ground-truth DAG; ``time'', the total runtime; ``time find sol'', the time used when the best incumbent is found; ``\# solved'', the number of instances solved to optimality (out of 10); ``root opt gap'', the optimality gap after solving the root node; ``opt gap'', the final optimality gap at termination or at the time limit; and ``\# explored nodes'', the number of branch-and-bound nodes explored. The reported metrics are averaged or counted over 10 independent instances.

The branch-price-and-cut results show that BPC achieves BIC score gaps no larger than those of either DCA-based heuristics or GOBNILP across all tested instances, while typically finding high-quality incumbent solutions well before the time limit. For Gaussian data, BPC solves all sparse instances with $d=0.5$, but fewer dense instances are solved within the time limit. The root and final gaps both increase with density, indicating that dense Gaussian networks are harder to certify. For multinomial data, BPC gives stronger certificates. All $n=10$ instances and most $n=15$ instances with smaller sample size are solved. The hardest cases occur for larger $n$, larger sample size, and higher density. Even when optimality is not proved, the final gaps remain small. Overall, the main difficulty of BPC is closing the optimality gap rather than finding a good DAG.

\subsection{Performance Comparison of Graph Accuracy}

This section presents our graph accuracy results. For readability, the main text reports results for a representative subset of methods and omits Diving-DCA and PC, which do not outperform the other methods in most settings. The complete graph-recovery results for all methods are provided in Appendix~\ref{appendix:supplementary_experiments}.

\begin{table}[tbp]
    \centering
    \caption{Average graph-recovery metrics by selected method (data type = C).}
    \label{tab:compare_graph_instances_focused_c}
    \small
    \renewcommand{\arraystretch}{1.18}
    \setlength{\tabcolsep}{3pt}
    \resizebox{\linewidth}{!}{%
        \begin{tabular}{rrr|rrrrr|rrrrr|rrrrr}
            \toprule
            \multicolumn{3}{c|}{\textbf{graph}} & \multicolumn{5}{c|}{\textbf{precision}} & \multicolumn{5}{c|}{\textbf{recall}} & \multicolumn{5}{c}{\textbf{SHD}} \\
            $n$ & $N$ & $d$ & RM-DCA & GI & BPC & HC & MMHC & RM-DCA & GI & BPC & HC & MMHC & RM-DCA & GI & BPC & HC & MMHC \\
            \midrule
            10 & 5000 & 0.5 & \textbf{0.99} & \textbf{0.99} & \textbf{0.99} & 0.96 & 0.97 & \textbf{0.99} & \textbf{0.99} & \textbf{0.99} & 0.97 & 0.94 & \textbf{0.10} & \textbf{0.10} & \textbf{0.10} & 0.30 & 0.30 \\
            10 & 5000 & 1 & 0.89 & \textbf{0.96} & \textbf{0.96} & 0.88 & 0.91 & 0.95 & \textbf{0.97} & \textbf{0.97} & 0.96 & 0.93 & 1.90 & \textbf{0.60} & \textbf{0.60} & 2.00 & 2.30 \\
            10 & 5000 & 1.5 & 0.86 & 0.96 & \textbf{0.99} & 0.80 & 0.86 & 0.87 & 0.97 & \textbf{0.98} & 0.93 & 0.79 & 3.70 & 1.20 & \textbf{0.10} & 5.50 & 4.70 \\
            10 & 5000 & 2 & 0.78 & 0.72 & \textbf{0.95} & 0.63 & 0.72 & 0.94 & 0.75 & \textbf{0.95} & 0.78 & 0.53 & 7.30 & 10.70 & \textbf{1.70} & 14.40 & 13.60 \\
            10 & 20000 & 0.5 & 0.90 & \textbf{0.96} & \textbf{0.96} & \textbf{0.96} & \textbf{0.96} & \textbf{0.98} & \textbf{0.98} & \textbf{0.98} & \textbf{0.98} & \textbf{0.98} & 1.00 & \textbf{0.30} & \textbf{0.30} & \textbf{0.30} & \textbf{0.30} \\
            10 & 20000 & 1 & 0.91 & \textbf{0.98} & \textbf{0.98} & 0.95 & 0.98 & 0.95 & \textbf{1.00} & \textbf{1.00} & 0.98 & 0.96 & 2.20 & \textbf{0.20} & \textbf{0.20} & 1.00 & 1.00 \\
            10 & 20000 & 1.5 & 0.92 & 0.98 & \textbf{0.99} & 0.75 & 0.89 & 0.97 & 0.97 & \textbf{0.99} & 0.94 & 0.80 & 1.90 & 0.60 & \textbf{0.10} & 8.00 & 4.90 \\
            10 & 20000 & 2 & 0.78 & 0.74 & \textbf{1.00} & 0.67 & 0.81 & 0.87 & 0.76 & \textbf{0.96} & 0.87 & 0.66 & 7.40 & 9.30 & \textbf{0.40} & 13.80 & 9.50 \\
            15 & 5000 & 0.5 & 0.93 & 0.93 & 0.93 & 0.94 & \textbf{1.00} & 0.98 & 0.93 & 0.93 & 0.98 & \textbf{0.99} & 1.00 & 0.90 & 0.90 & 1.00 & \textbf{0.20} \\
            15 & 5000 & 1 & 0.82 & 0.89 & \textbf{0.95} & 0.82 & 0.92 & 0.93 & 0.91 & \textbf{0.95} & 0.93 & 0.87 & 5.20 & 2.80 & \textbf{1.00} & 5.60 & 3.30 \\
            15 & 5000 & 1.5 & 0.80 & 0.95 & \textbf{0.98} & 0.70 & 0.86 & 0.95 & 0.96 & \textbf{1.00} & 0.85 & 0.75 & 7.10 & 2.10 & \textbf{0.50} & 12.40 & 8.70 \\
            15 & 5000 & 2 & 0.76 & 0.71 & \textbf{0.93} & 0.66 & 0.71 & 0.95 & 0.78 & \textbf{0.99} & 0.89 & 0.54 & 10.60 & 14.50 & \textbf{3.30} & 19.10 & 18.90 \\
            15 & 20000 & 0.5 & 0.95 & 0.96 & 0.96 & 0.97 & \textbf{1.00} & 0.95 & 0.97 & 0.97 & 0.98 & \textbf{1.00} & 0.80 & 0.50 & 0.50 & 0.40 & \textbf{0.00} \\
            15 & 20000 & 1 & 0.94 & 0.87 & \textbf{0.98} & 0.89 & 0.96 & 0.97 & 0.89 & \textbf{0.98} & 0.94 & 0.90 & 1.60 & 3.80 & \textbf{0.50} & 3.20 & 2.10 \\
            15 & 20000 & 1.5 & 0.80 & 0.95 & \textbf{0.99} & 0.75 & 0.88 & 0.93 & 0.96 & \textbf{1.00} & 0.95 & 0.78 & 8.10 & 2.00 & \textbf{0.20} & 9.20 & 8.30 \\
            15 & 20000 & 2 & 0.73 & 0.68 & \textbf{0.97} & 0.62 & 0.77 & 0.95 & 0.75 & \textbf{0.98} & 0.89 & 0.60 & 13.20 & 16.60 & \textbf{1.30} & 19.50 & 16.10 \\
            20 & 5000 & 0.5 & 0.94 & 0.93 & -- & 0.93 & \textbf{0.99} & 0.98 & 0.97 & -- & 0.98 & \textbf{0.99} & 1.10 & 1.20 & -- & 1.20 & \textbf{0.30} \\
            20 & 5000 & 1 & 0.88 & 0.90 & -- & 0.88 & \textbf{0.96} & \textbf{0.97} & 0.93 & -- & 0.94 & 0.93 & 3.50 & 2.90 & -- & 4.10 & \textbf{2.30} \\
            20 & 5000 & 1.5 & 0.79 & 0.82 & -- & 0.81 & \textbf{0.89} & \textbf{0.95} & 0.86 & -- & 0.92 & 0.74 & 10.10 & \textbf{9.60} & -- & 9.80 & 11.50 \\
            20 & 5000 & 2 & 0.69 & 0.68 & -- & 0.63 & \textbf{0.71} & \textbf{0.95} & 0.76 & -- & 0.89 & 0.51 & 22.00 & \textbf{20.80} & -- & 26.90 & 28.10 \\
            20 & 20000 & 0.5 & 0.96 & 0.95 & -- & 0.95 & \textbf{0.97} & 0.98 & 0.96 & -- & 0.97 & \textbf{0.99} & 0.70 & 0.80 & -- & 0.80 & \textbf{0.40} \\
            20 & 20000 & 1 & 0.89 & 0.92 & -- & 0.89 & \textbf{0.96} & \textbf{0.98} & 0.96 & -- & 0.97 & 0.95 & 4.20 & 2.30 & -- & 4.70 & \textbf{1.90} \\
            20 & 20000 & 1.5 & 0.80 & 0.87 & -- & 0.83 & \textbf{0.91} & \textbf{0.97} & 0.89 & -- & 0.92 & 0.81 & 9.90 & \textbf{6.90} & -- & 10.30 & 8.80 \\
            20 & 20000 & 2 & 0.68 & 0.57 & -- & 0.61 & \textbf{0.78} & \textbf{0.96} & 0.71 & -- & 0.87 & 0.55 & \textbf{22.30} & 30.20 & -- & 33.90 & 24.40 \\
            25 & 5000 & 0.5 & 0.95 & 0.88 & -- & 0.89 & \textbf{0.98} & 0.98 & 0.94 & -- & 0.98 & \textbf{1.00} & 1.10 & 2.50 & -- & 2.60 & \textbf{0.50} \\
            25 & 5000 & 1 & 0.84 & 0.92 & -- & 0.85 & \textbf{0.92} & 0.95 & 0.93 & -- & \textbf{0.96} & 0.93 & 6.40 & \textbf{2.90} & -- & 5.90 & 4.70 \\
            25 & 5000 & 1.5 & 0.72 & 0.73 & -- & 0.80 & \textbf{0.89} & 0.90 & 0.87 & -- & \textbf{0.95} & 0.80 & 18.60 & 18.40 & -- & 12.40 & \textbf{12.20} \\
            25 & 5000 & 2 & 0.62 & 0.57 & -- & 0.54 & \textbf{0.72} & \textbf{0.89} & 0.74 & -- & 0.87 & 0.55 & 33.90 & 37.00 & -- & 49.80 & \textbf{33.10} \\
            25 & 20000 & 0.5 & 0.92 & 0.91 & -- & 0.91 & \textbf{0.99} & 0.99 & 0.97 & -- & 0.96 & \textbf{1.00} & 1.70 & 1.80 & -- & 1.70 & \textbf{0.20} \\
            25 & 20000 & 1 & 0.84 & 0.88 & -- & 0.84 & \textbf{0.95} & \textbf{0.96} & 0.94 & -- & 0.94 & 0.96 & 7.80 & 4.90 & -- & 7.20 & \textbf{3.10} \\
            25 & 20000 & 1.5 & 0.77 & 0.66 & -- & 0.81 & \textbf{0.88} & \textbf{0.98} & 0.81 & -- & 0.95 & 0.80 & 14.00 & 23.30 & -- & 12.20 & \textbf{11.70} \\
            25 & 20000 & 2 & 0.63 & 0.50 & -- & 0.59 & \textbf{0.73} & \textbf{0.95} & 0.69 & -- & 0.86 & 0.52 & 32.30 & 46.60 & -- & 42.90 & \textbf{32.20} \\
            \bottomrule
        \end{tabular}%
    }\par\smallskip
    \parbox{\linewidth}{\footnotesize *Each value is the average over 10 independent instances. Time limit: 3\,h.}
\end{table}

\begin{table}[tbp]
    \centering
    \caption{Average graph-recovery metrics by selected method (data type = D).}
    \label{tab:compare_graph_instances_focused_d}
    \small
    \renewcommand{\arraystretch}{1.18}
    \setlength{\tabcolsep}{3pt}
    \resizebox{\linewidth}{!}{%
        \begin{tabular}{rrr|rrrrr|rrrrr|rrrrr}
            \toprule
            \multicolumn{3}{c|}{\textbf{graph}} & \multicolumn{5}{c|}{\textbf{precision}} & \multicolumn{5}{c|}{\textbf{recall}} & \multicolumn{5}{c}{\textbf{SHD}} \\
            $n$ & $N$ & $d$ & RM-DCA & GI & BPC & HC & MMHC & RM-DCA & GI & BPC & HC & MMHC & RM-DCA & GI & BPC & HC & MMHC \\
            \midrule
            10 & 5000 & 0.5 & 0.96 & \textbf{1.00} & \textbf{1.00} & 0.97 & \textbf{1.00} & 0.96 & \textbf{1.00} & \textbf{1.00} & 0.99 & \textbf{1.00} & 0.60 & \textbf{0.00} & \textbf{0.00} & 0.20 & \textbf{0.00} \\
            10 & 5000 & 1 & 0.82 & \textbf{1.00} & \textbf{1.00} & \textbf{1.00} & \textbf{1.00} & 0.92 & \textbf{0.97} & \textbf{0.97} & \textbf{0.97} & 0.96 & 2.90 & \textbf{0.20} & \textbf{0.20} & \textbf{0.20} & 0.40 \\
            10 & 5000 & 1.5 & 0.73 & \textbf{0.96} & \textbf{0.96} & 0.91 & 0.93 & 0.89 & \textbf{0.96} & \textbf{0.96} & 0.95 & 0.91 & 7.50 & \textbf{1.00} & \textbf{1.00} & 2.20 & 2.10 \\
            10 & 5000 & 2 & 0.76 & \textbf{0.96} & \textbf{0.96} & 0.88 & 0.92 & 0.70 & \textbf{0.84} & \textbf{0.84} & 0.79 & 0.76 & 9.70 & \textbf{3.40} & \textbf{3.40} & 6.30 & 6.00 \\
            10 & 20000 & 0.5 & 0.98 & \textbf{1.00} & \textbf{1.00} & 0.97 & \textbf{1.00} & \textbf{1.00} & \textbf{1.00} & \textbf{1.00} & 0.99 & \textbf{1.00} & 0.20 & \textbf{0.00} & \textbf{0.00} & 0.20 & \textbf{0.00} \\
            10 & 20000 & 1 & 0.90 & \textbf{1.00} & \textbf{1.00} & 0.94 & \textbf{1.00} & 0.97 & \textbf{1.00} & \textbf{1.00} & 0.97 & \textbf{1.00} & 2.00 & \textbf{0.00} & \textbf{0.00} & 1.00 & \textbf{0.00} \\
            10 & 20000 & 1.5 & 0.84 & \textbf{1.00} & \textbf{1.00} & 0.90 & 1.00 & 0.95 & 1.00 & \textbf{1.00} & 0.96 & 0.98 & 4.30 & 0.10 & \textbf{0.00} & 2.50 & 0.30 \\
            10 & 20000 & 2 & 0.77 & 0.94 & \textbf{0.97} & 0.76 & 0.92 & 0.80 & 0.92 & \textbf{0.94} & 0.84 & 0.90 & 7.90 & 2.20 & \textbf{1.60} & 8.10 & 3.50 \\
            15 & 5000 & 0.5 & 0.87 & \textbf{1.00} & \textbf{1.00} & \textbf{1.00} & \textbf{1.00} & 0.97 & \textbf{1.00} & \textbf{1.00} & \textbf{1.00} & \textbf{1.00} & 2.20 & \textbf{0.00} & \textbf{0.00} & \textbf{0.00} & \textbf{0.00} \\
            15 & 5000 & 1 & 0.74 & 0.97 & 0.97 & \textbf{0.98} & 0.97 & 0.69 & 0.96 & 0.96 & \textbf{0.97} & 0.95 & 8.10 & \textbf{1.00} & \textbf{1.00} & 1.10 & 1.40 \\
            15 & 5000 & 1.5 & 0.63 & \textbf{0.96} & \textbf{0.96} & 0.94 & \textbf{0.96} & 0.67 & \textbf{0.96} & \textbf{0.96} & \textbf{0.96} & 0.91 & 15.00 & \textbf{1.60} & \textbf{1.60} & 2.20 & 2.90 \\
            15 & 5000 & 2 & 0.70 & 0.98 & 0.98 & \textbf{0.99} & 0.97 & 0.58 & \textbf{0.88} & \textbf{0.88} & \textbf{0.88} & 0.81 & 17.40 & \textbf{4.20} & \textbf{4.20} & \textbf{4.20} & 6.80 \\
            15 & 20000 & 0.5 & 0.85 & \textbf{1.00} & \textbf{1.00} & \textbf{1.00} & \textbf{1.00} & 0.97 & \textbf{1.00} & \textbf{1.00} & \textbf{1.00} & \textbf{1.00} & 2.50 & \textbf{0.00} & \textbf{0.00} & \textbf{0.00} & \textbf{0.00} \\
            15 & 20000 & 1 & 0.76 & 0.97 & \textbf{1.00} & 0.96 & 0.98 & 0.86 & 0.99 & \textbf{1.00} & 0.98 & 0.98 & 7.10 & 0.80 & \textbf{0.00} & 1.00 & 0.80 \\
            15 & 20000 & 1.5 & 0.66 & \textbf{0.99} & \textbf{0.99} & 0.90 & 0.98 & 0.73 & 0.99 & \textbf{1.00} & 0.96 & 0.97 & 14.00 & 0.40 & \textbf{0.20} & 3.80 & 0.70 \\
            15 & 20000 & 2 & 0.61 & 0.96 & \textbf{1.00} & 0.86 & 0.96 & 0.71 & 0.93 & \textbf{0.96} & 0.92 & 0.91 & 19.80 & 2.90 & \textbf{1.20} & 6.00 & 3.90 \\
            20 & 5000 & 0.5 & 0.70 & \textbf{1.00} & -- & \textbf{1.00} & \textbf{1.00} & 0.78 & \textbf{1.00} & -- & \textbf{1.00} & \textbf{1.00} & 8.20 & \textbf{0.00} & -- & \textbf{0.00} & \textbf{0.00} \\
            20 & 5000 & 1 & 0.70 & 0.97 & -- & 0.98 & \textbf{0.99} & 0.76 & 0.95 & -- & \textbf{0.96} & 0.95 & 12.60 & 1.40 & -- & \textbf{1.20} & 1.40 \\
            20 & 5000 & 1.5 & 0.72 & \textbf{0.98} & -- & 0.97 & \textbf{0.98} & 0.66 & \textbf{0.92} & -- & 0.90 & 0.88 & 18.40 & \textbf{2.90} & -- & 3.60 & 4.40 \\
            20 & 5000 & 2 & 0.65 & \textbf{0.98} & -- & 0.96 & 0.94 & 0.55 & \textbf{0.84} & -- & 0.82 & 0.74 & 31.30 & \textbf{7.30} & -- & 9.20 & 13.00 \\
            20 & 20000 & 0.5 & 0.77 & \textbf{1.00} & -- & \textbf{1.00} & \textbf{1.00} & 0.91 & \textbf{1.00} & -- & \textbf{1.00} & \textbf{1.00} & 6.10 & \textbf{0.00} & -- & \textbf{0.00} & \textbf{0.00} \\
            20 & 20000 & 1 & 0.68 & 0.95 & -- & 0.98 & \textbf{1.00} & 0.78 & 0.97 & -- & \textbf{0.99} & 0.98 & 11.70 & 1.30 & -- & \textbf{0.50} & \textbf{0.50} \\
            20 & 20000 & 1.5 & 0.63 & 0.96 & -- & 0.98 & \textbf{0.99} & 0.67 & 0.95 & -- & \textbf{0.98} & 0.94 & 19.90 & 2.30 & -- & \textbf{1.40} & 1.90 \\
            20 & 20000 & 2 & 0.67 & 0.89 & -- & 0.98 & \textbf{1.00} & 0.65 & 0.89 & -- & \textbf{0.95} & 0.88 & 26.20 & 7.80 & -- & \textbf{3.10} & 5.70 \\
            25 & 5000 & 0.5 & 0.67 & \textbf{1.00} & -- & \textbf{1.00} & \textbf{1.00} & 0.71 & \textbf{0.99} & -- & \textbf{0.99} & 0.99 & 10.10 & \textbf{0.20} & -- & \textbf{0.20} & 0.30 \\
            25 & 5000 & 1 & 0.67 & 0.96 & -- & \textbf{0.98} & 0.98 & 0.71 & 0.94 & -- & \textbf{0.95} & 0.94 & 18.50 & 1.80 & -- & \textbf{1.40} & 2.30 \\
            25 & 5000 & 1.5 & 0.60 & \textbf{0.99} & -- & 0.95 & 0.97 & 0.51 & \textbf{0.93} & -- & 0.92 & 0.85 & 28.20 & \textbf{2.60} & -- & 4.40 & 7.30 \\
            25 & 5000 & 2 & 0.59 & 0.96 & -- & \textbf{0.96} & 0.95 & 0.45 & \textbf{0.85} & -- & 0.84 & 0.72 & 39.50 & \textbf{9.20} & -- & 9.40 & 16.90 \\
            25 & 20000 & 0.5 & 0.75 & \textbf{1.00} & -- & \textbf{1.00} & \textbf{1.00} & 0.86 & \textbf{1.00} & -- & \textbf{1.00} & \textbf{1.00} & 6.50 & \textbf{0.00} & -- & \textbf{0.00} & \textbf{0.00} \\
            25 & 20000 & 1 & 0.62 & 0.98 & -- & 0.99 & \textbf{1.00} & 0.77 & 0.99 & -- & 0.99 & \textbf{0.99} & 18.90 & 0.60 & -- & \textbf{0.20} & 0.30 \\
            25 & 20000 & 1.5 & 0.56 & 0.98 & -- & 0.98 & \textbf{1.00} & 0.66 & 0.97 & -- & \textbf{0.98} & 0.95 & 29.10 & \textbf{1.60} & -- & 1.70 & 2.40 \\
            25 & 20000 & 2 & 0.61 & 0.93 & -- & 0.96 & \textbf{0.98} & 0.57 & 0.90 & -- & \textbf{0.94} & 0.85 & 34.90 & 6.80 & -- & \textbf{4.90} & 8.60 \\
            \bottomrule
        \end{tabular}%
    }\par\smallskip
    \parbox{\linewidth}{\footnotesize *Each value is the average over 10 independent instances. Time limit: 3\,h.}
\end{table}

Table~\ref{tab:compare_graph_instances_focused_c} reports the graph-recovery performance for continuous Gaussian data. For small instances ($n=10,15$), BPC gives the best recovery accuracy in most settings, with the highest precision and recall and the smallest SHD. For larger instances, BPC is not reported because solving or certifying the root node often exceeds the time limit. Among the remaining methods, RM-DCA is competitive in precision and usually achieves high recall, especially as the graph size increases. In contrast, MMHC often attains higher precision but lower recall, indicating that it tends to return sparser graphs. This pattern suggests a difference between score-based and constraint-based approaches: score-based methods such as RM-DCA and HC tend to recover more true arcs, while constraint-based methods such as MMHC and PC are more conservative.

Table~\ref{tab:compare_graph_instances_focused_d} gives the corresponding results for discrete multinomial data. For smaller instances ($n=10,15$), BPC achieves strong graph-recovery performance, with high precision and recall in most settings and the smallest or comparable SHD. More importantly, BPC provides optimality certificates for all tested $n=10$ instances and many $n=15$ instances, demonstrating its ability to combine accurate graph recovery with rigorous optimality guarantees. For larger instances, solving or certifying the root node becomes computationally more demanding and often exceeds the time limit; hence, BPC results are not reported. Among the methods evaluated on these larger instances, GOBNILP remains the most effective score-based approach. The DCA-based heuristics remain applicable, but their graph accuracy is weaker than GOBNILP, particularly as $n$ and density increase. This is consistent with the score-gap results: DCA pricing is more effective for Gaussian scores, whereas GOBNILP is preferable for discrete data.

The strong performance of GOBNILP on multinomial instances also suggests a natural complementarity with our exact branch-price-and-cut framework. GOBNILP can rapidly provide high-quality parent sets and incumbent DAGs, whereas branch-price-and-cut supplies the valid lower bounds and certification needed for exact solution. This motivates using the columns identified by GOBNILP to warm-start the branch-price-and-cut algorithm. Supplementary experiments on this hybrid strategy are reported in Appendix~\ref{appendix:gobnilp_warmstart}.

\section{Conclusion}

This paper develops a scalable column-generation framework for score-based Bayesian network structure learning by exploiting the difference-of-submodular structure of the pricing problem. The framework supports both heuristic and exact pricing: DCA enables fast column generation, while exact pricing provides valid bounds and global certification. Computational results show that the heuristic approach is particularly effective on Gaussian instances. The exact method typically finds high-quality incumbents quickly, although closing the optimality gap remains challenging. This is due to the computational cost of exact pricing and the number of branch-and-bound nodes that may need to be explored.

Several directions remain for future work. First, the proposed framework could be combined with strong existing BNSL heuristics and exact solvers, such as GOBNILP, to exploit complementary strengths in incumbent generation and certification. Second, it would be useful to investigate whether similarly explicit and computationally exploitable DS structures exist for other BNSL scores or formulations with additional structural constraints. Finally, improving the exact pricing procedure, strengthening lower bounds, and reducing the branch-and-bound search tree are important directions for improving the scalability of the exact framework. Progress along these directions would further extend the practical reach of exact optimization methods for large-scale BNSL.

\clearpage

\appendix

\section{The Data matrix and Scoring Functions} \label{appendix:define_score}

We denote $D$ as the dataset, which is an $N\times n$ matrix where $N$ is the sample size and $n$ is the number of random variables (nodes in Bayesian Network). The entry $D_{ij}$ is the value of $j$-th variable $X_j$ in the $i$-th observation. For discrete labeled data, each label is mapped to a distinct numerical value.

We use the $\ell_0$-penalized log-likelihood function as the scoring function of a DAG, which is
$$
    \score(G; D) := \log(L(G;D)) - \Lambda\cdot k(G)
$$ for some $\Lambda\geq0$. Here, $L(G;D)$ is the likelihood of the graph structure $G$ under data $D$, and $k(G)$ is the number of free parameters to be estimated under the assumed distribution in the graphical model.
A crucial property of this scoring function is that it can be decomposed into node-specific local scores$$
    \score(G;D) = \sum_{i=1}^n \score_i(\text{pa}_i(G)),
$$ where each local score $\score_i(\text{pa}_i(G))$ only depends on a node $i$, its parent set $\text{pa}_i(G)$ and data $D$ (omitted for notational simplicity).

For continuous data, we assume that variables $\{X_i\}_{i\in V}$ are mean-normalized such that $\bE[X_i]=0$. We also assume that if $J$ is the parent set of node $i$, then $X_i \sim N(\alpha_{i J}^{\top}\bx_J, \sigma_{i\gets J}^2)$ \citep{van20130}, where $\bx_J=\{x_j\}_{j\in J}$. The parameters $\alpha_{iJ}$ and $\sigma_{i\gets J}^2$ are unknown. The likelihood function defining $\score_i(J)$ has included these parameters by their maximum likelihood estimator, thus the score value only depends on $J=\text{pa}_i(G)$. The resulting local score $\score_i(J)$ in this context is
\begin{align*}
    \score_{i}(J) = & - \frac{N}{2}\log(\hat{\sigma}^2_{i\gets J})- \Lambda |J| - \frac{N}{2}(1+\log(2\pi)),
\end{align*}
where
$$
    \hat{\sigma}^2_{i\gets J} = \min_{\alpha\in\mathbb{R}^{|J|}} \mathbb{E}_{\hat{\mathbb{P}}}\left[(\alpha^\top \bx_J - X_i)^2\right]
$$
denotes the empirical residual variance (under the empirical distribution $\hat{\bP}$) of the linear regression predicting $X_i$ (with $\bE[X_i]=0$) from the features $\bx_J$. For simplicity, we will ignore the constant $- \frac{N}{2}(1+\log(2\pi))$ in our pricing problem optimization framework established based on Theorem~\ref{thm:gaussian_ds}.

For discrete data, we assume that if $J$ is the parent set of node $i$, then $X_i$ follows a multinomial distribution with parameters depending on the configuration of the parent set values $\bx_J:=\{x_j\}_{j \in J}$. The local score for discrete data using multinomial likelihood is
\begin{align*}
    \score_{i}(J) =& \sum_{x_i\in \mathcal{S}_i} \sum_{\bx_J \in \mathcal{S}_J} \#(x_i,\bx_J) \log\left(\frac{\#(x_i,\bx_J)}{\#(\bx_J)}\right) - \Lambda \cdot (a_i-1)\prod_{j\in J}a_j,
\end{align*}
where $\mathcal{S}_i$ and $\mathcal{S}_J$ represent the sets of possible values that $X_i$ and $\bX_J$ can take, respectively. The arity (i.e., the number of possible values it can take) of variable $X_j$ is denoted by $a_j$ for $j=1, \ldots,n$. The count function $\#(x_i,\bx_J) = \Count\left((X_i,\mathbf{X}_J)=(x_i,\mathbf{x}_J)\right)$ counts joint occurrences in the dataset $D$, and $\#(\bx_J) = \Count(\bX_J=\bx_J)$ provides the corresponding marginal counts.

\section{Explicit Form of the Lov\'{a}sz Extension} \label{appendix:lovasz_extension}
The Lov\'asz extensions of $g(\cdot)$ and $f(\cdot)$, together with their subgradients, are evaluated using the ordered marginal increments defined in Section~\ref{sec:pricing_oracle_implications}. We illustrate this calculation for the Gaussian score component $g(\cdot)$; the Gaussian component $f(\cdot)$ and both multinomial components are treated analogously using their respective set-function definitions in Section~\ref{sec:submodular_facts}.

Given a vector $\bx \in [0,1]^{n-1}$, whose coordinates are indexed by $V\setminus\{i\}$, let $\sigma$ be a permutation of $V\setminus\{i\}$ such that $x_{\sigma(1)} \ge x_{\sigma(2)} \ge \dots \ge x_{\sigma(n-1)}$. The Lov\'{a}sz extension $g^L(\bx)$ is computed as
\begin{align*}
    g^L(\bx)
    ={}& \frac{N}{2}\ldet\!\big(\hat{\Sigma}_{\{i\}}\big) \\
    &+ x_{\sigma(1)}\Bigl[
    \frac{N}{2}\ldet\!\big(\hat{\Sigma}_{\{i,\sigma(1)\}}\big)
    - \frac{N}{2}\ldet\!\big(\hat{\Sigma}_{\{i\}}\big)
    + \sum_{\substack{C\in\hat{\mathcal C}:\\
    i,\sigma(1)\in C}}\mu_C^*
    + \pi_{i\sigma(1)}^* + \Lambda
    \Bigr] \\
    &+ x_{\sigma(2)}\Bigl[
    \frac{N}{2}\ldet\!\big(
    \hat{\Sigma}_{\{i,\sigma(1),\sigma(2)\}}\big)
    - \frac{N}{2}\ldet\!\big(
    \hat{\Sigma}_{\{i,\sigma(1)\}}\big)
    + \sum_{\substack{C\in\hat{\mathcal C}:\\
    i,\sigma(2)\in C,\\
    \sigma(1)\notin C}}\mu_C^*
    + \pi_{i\sigma(2)}^* + \Lambda
    \Bigr] \\
    &+ \dots \\
    &+ x_{\sigma(n-1)}\Bigl[
    \frac{N}{2}\ldet\!\big(
    \hat{\Sigma}_{\{i,\sigma(1),\dots,\sigma(n-1)\}}\big)
    - \frac{N}{2}\ldet\!\big(
    \hat{\Sigma}_{\{i,\sigma(1),\dots,\sigma(n-2)\}}\big) \\
    &\qquad {}+ \sum_{\substack{C\in\hat{\mathcal C}:\\
    i,\sigma(n-1)\in C,\\
    \sigma(1),\dots,\sigma(n-2)\notin C}}\mu_C^*
    + \pi_{i\sigma(n-1)}^* + \Lambda
    \Bigr] \\
    &- \lambda_i^*
    + \frac{N}{2}\bigl[\log(2\pi)+1\bigr],
\end{align*}
where, for brevity, $\hat{\Sigma}_J$ denotes the principal submatrix $\hat{\Sigma}_{J,J}$, and $\ldet(\cdot)$ denotes the log determinant.

A subgradient $\mathbf{s} \in \partial g^L(\bx)$ can be obtained from the ordered coefficients above. Its components, with respect to the ordering induced by $\sigma$, are given by
$$
    s_{\sigma(k)} =
    \begin{cases}
        \begin{aligned}
            &\frac{N}{2}\ldet\!\big(
            \hat{\Sigma}_{\{i,\sigma(1)\}}\big)
            - \frac{N}{2}\ldet\!\big(\hat{\Sigma}_{\{i\}}\big)
            + \displaystyle\sum_{\substack{C\in\hat{\mathcal C}:\\
            i,\sigma(1)\in C}}\mu_C^*
            + \pi_{i\sigma(1)}^* + \Lambda,
        \end{aligned}
        & k=1, \\[2ex]
        \begin{aligned}
            &\frac{N}{2}\ldet\!\big(
            \hat{\Sigma}_{\{i,\sigma(1),\dots,\sigma(k)\}}\big)
            - \frac{N}{2}\ldet\!\big(
            \hat{\Sigma}_{\{i,\sigma(1),\dots,\sigma(k-1)\}}\big) \\
            &\qquad {}+ \displaystyle\sum_{\substack{C\in\hat{\mathcal C}:\\
            i,\sigma(k)\in C,\\
            \sigma(1),\dots,\sigma(k-1)\notin C}}
            \mu_C^*
            + \pi_{i\sigma(k)}^* + \Lambda,
        \end{aligned}
        & 2\le k\le n-1.
    \end{cases}
$$

\section{Row Generation and the Separation Problem} \label{appendix:row_generation}

The exponential number of cluster constraints can be handled through row generation \citep{10.5555/3020548.3020567}. This cutting plane approach starts with a restricted set $\hat{\bC}$ and sequentially adds constraints violated by the current solution $x^*$. For an integer solution $x^*$, the separation problem identifies violated cluster constraints via cycle detection in the decoded graph from $x^*$ (using, e.g., depth-first search). For a fractional solution of restricted master linear program, the separation problem identifies maximally violated cluster constraints through
$$
    \max_C \left\{ \sum_{i\in C} \sum_{J: J\cap C \neq \emptyset} x^*_{i\gets J} - |C| \right\},
$$
which can be formulated as an \emph{Separation IP} as follows:
\begin{subequations}
    \begin{align}  \label{prb: separation IP}
        \max_{y,z} \quad & \sum_{i=1}^n \sum_{J\in \hat{\bbP}_i} x^*_{i\gets J}\cdot y_{iJ} -\sum_{i=1}^n z_i\\
        \text{s.t.} \quad & y_{iJ} \leq z_i , \quad i=1,\ldots,n, \quad J\in \hat{\bbP}_i,\\
        & y_{iJ} \leq \sum_{i'\in J} z_{i'} , \quad i=1,\ldots,n, \quad J\in \hat{\bbP}_i,\\
        & \sum_{i=1}^n z_i \geq 1,\\
        & y_{iJ}\in \{0,1\}, \quad i=1,\ldots,n, \quad J\in \hat{\bbP}_i\\
        & z_i\in \{0,1\}, \quad i=1,\ldots,n.
    \end{align}
\end{subequations}

The optimal solution $(y^*, z^*)$ of Problem~\eqref{prb: separation IP} defines the new cluster $C^* = \{i: z_i^* = 1\}$ to be added to $\hat{\bC}$.

The branch-price-and-cut algorithm solves each node by iteratively alternating between column generation for variable selection and row generation for constraint enforcement, thereby dynamically refining both the solution space and the constraint set.

\section{Proof of Lemma~\ref{lemma:node_LB}}
\label{appendix:proof_lb}

\begin{proof}
    Let $(x,y)$ be any feasible solution of the full master LP at branch-and-bound node $\bN$. Here $x_{i\gets J}$ denotes the parent-set column variable and $y_{i\gets j}$ denotes the arc-linking variable. Let
    $$
        (\lambda^*,\mu^*,\pi^*,\rho^*,\sigma^*)
    $$
    be an optimal dual solution of the current RMLP, where $\lambda_i^*$ is the dual variable for the one-parent-set constraint, $\mu_C^*\ge 0$ is the dual variable for cluster constraint $C$, $\pi_{ij}^*$ is the dual variable for the arc-linking equality, and $\rho_{ij}^*,\sigma_{ij}^*\ge 0$ are the dual variables associated with the lower and upper arc-fixing bounds
    $$
        \ell_{ij}(\bN)\le y_{i\gets j}\le u_{ij}(\bN).
    $$
    For cluster constraints not present in the current RMLP, set $\mu_C^*=0$.

    By the definition of the reduced cost,
    $$
        z_i(J;\lambda^*,\mu^*,\pi^*)
        =
        c_{i\gets J}
        -\lambda_i^*
        +
        \sum_{\substack{C\in\bC:\\ i\in C,\ J\cap C\neq\emptyset}}
        \mu_C^*
        +
        \sum_{j\in J}\pi_{ij}^*.
    $$
    Equivalently,
    $$
        c_{i\gets J}
        =
        z_i(J;\lambda^*,\mu^*,\pi^*)
        -
        \sum_{\substack{C\in\bC:\\ i\in C,\ J\cap C\neq\emptyset}}
        \mu_C^*
        +
        \lambda_i^*
        -
        \sum_{j\in J}\pi_{ij}^* .
    $$
    Therefore, the objective value of $(x,y)$ satisfies

    \begin{equation}
        \label{eq:objective_decomposition}
        \begin{aligned}
            \sum_{i\in V}\sum_{J\in\bbP_i^{\bN}}
            c_{i\gets J}x_{i\gets J}
            &=
            \sum_{i\in V}\sum_{J\in\bbP_i^{\bN}}
            z_i(J;\lambda^*,\mu^*,\pi^*)x_{i\gets J}
            \\
            &\quad
            -
            \sum_{C\in\bC}
            \mu_C^*
            \sum_{i\in C}
            \sum_{\substack{J\in\bbP_i^{\bN}:\\J\cap C\neq\emptyset}}
            x_{i\gets J}
            \\
            &\quad
            +
            \sum_{i\in V}
            \lambda_i^*
            \sum_{J\in\bbP_i^{\bN}}x_{i\gets J}
            -
            \sum_{i,j\in V:\,i\neq j}
            \pi_{ij}^*
            \sum_{\substack{J\in\bbP_i^{\bN}:\\j\in J}}
            x_{i\gets J}.
        \end{aligned}
    \end{equation}

    By the linking constraints,
    $$
        \sum_{\substack{J\in\bbP_i^{\bN}:\\j\in J}}
        x_{i\gets J}
        =
        y_{i\gets j}.
    $$
    Moreover, since $(x,y)$ is feasible for the full node LP,
    $$
        -
        \sum_{i\in C}
        \sum_{\substack{J\in\bbP_i^{\bN}:\\J\cap C\neq\emptyset}}
        x_{i\gets J}
        \ge 1-|C|,
        \qquad C\in\bC,
    $$
    and
    $$
        \sum_{J\in\bbP_i^{\bN}}x_{i\gets J}=1,
        \qquad i\in V.
    $$
    The restricted dual feasibility condition for the arc variables gives
    $$
        \pi_{ij}^*+\rho_{ij}^*-\sigma_{ij}^*=0.
    $$
    Thus,
    $$
        -\pi_{ij}^*y_{i\gets j}
        =
        \rho_{ij}^*y_{i\gets j}
        -
        \sigma_{ij}^*y_{i\gets j}
        \ge
        \ell_{ij}(\bN)\rho_{ij}^*
        -
        u_{ij}(\bN)\sigma_{ij}^* .
    $$
    Applying the preceding inequalities to \eqref{eq:objective_decomposition}, we obtain
    \begin{align*}
        \sum_{i\in V}\sum_{J\in\bbP_i^{\bN}}
        c_{i\gets J}x_{i\gets J}
        &\ge
        \sum_{i\in V}\sum_{J\in\bbP_i^{\bN}}
        z_i(J;\lambda^*,\mu^*,\pi^*)x_{i\gets J}
        \\
        &\quad
        +
        \sum_{C\in\bC}(1-|C|)\mu_C^*
        +
        \sum_{i\in V}\lambda_i^*
        \\
        &\quad
        +
        \sum_{i,j\in V:\,i\neq j}
        \ell_{ij}(\bN)\rho_{ij}^*
        -
        \sum_{i,j\in V:\,i\neq j}
        u_{ij}(\bN)\sigma_{ij}^* .
    \end{align*}
    The last four terms are the dual objective value of the current RMLP at the optimal dual solution. By strong duality for the RMLP, they equal $\bar z_{\mathrm{LP}}(\bN)$. Hence
    $$
        \sum_{i\in V}\sum_{J\in\bbP_i^{\bN}}
        c_{i\gets J}x_{i\gets J}
        \ge
        \bar z_{\mathrm{LP}}(\bN)
        +
        \sum_{i\in V}\sum_{J\in\bbP_i^{\bN}}
        z_i(J;\lambda^*,\mu^*,\pi^*)x_{i\gets J}.
    $$

    For each $i\in V$, define the exact pricing value
    $$
        \rc_i(\bN)
        :=
        \min_{J\in\bbP_i^{\bN}}
        z_i(J;\lambda^*,\mu^*,\pi^*).
    $$

    Since
    $$
        z_i(J;\lambda^*,\mu^*,\pi^*)\ge \rc_i(\bN),
        \qquad J\in\bbP_i^{\bN},
    $$
    and
    $$
        x_{i\gets J}\ge 0,
        \qquad
        \sum_{J\in\bbP_i^{\bN}}x_{i\gets J}=1,
    $$
    we have
    $$
        \sum_{J\in\bbP_i^{\bN}}
        z_i(J;\lambda^*,\mu^*,\pi^*)x_{i\gets J}
        \ge
        \rc_i(\bN).
    $$
    Summing over $i\in V$ yields
    $$
        \sum_{i\in V}\sum_{J\in\bbP_i^{\bN}}
        c_{i\gets J}x_{i\gets J}
        \ge
        \bar z_{\mathrm{LP}}(\bN)
        +
        \sum_{i\in V}\rc_i(\bN)
        =
        v(\bN).
    $$
    Because $(x,y)$ was an arbitrary feasible solution of the full node LP, the inequality holds in particular for an optimal full-node LP solution. Therefore,
    $$
        v(\bN)
        \le
        z_{\mathrm{LP}}(\bN),
    $$
    which proves the lemma.

\end{proof}

\section{Algorithm Implementations}

\subsection{Accelerated Subgradient Evaluation} \label{appendix:accelerate_dca}

Computing the subgradient of the Lov\'asz extension requires evaluating $\log\det(\hat{\Sigma}_J)$ or the entropy $H(J)$ for a sequence of nested subsets $J = \emptyset, J_1, \ldots, J_{n-1} = V \setminus \{i\}$ induced by a permutation of $V \setminus \{i\}$. Naively recomputing these quantities for all $O(n)$ subsets would be prohibitively expensive. Instead, we exploit incremental structure to update these values efficiently.

\subsubsection*{Continuous case.}

For the continuous case, we compute the nested values $\log\det(\hat{\Sigma}_J)$ using Cholesky factorization. For any fixed permutation $\sigma$ of the index set $\{1,2,\ldots,n-1\}$, consider the permuted covariance matrix
$$
    \hat{\Sigma}_{\sigma(1),\ldots,\sigma(n-1)} = L L^\top,
$$
where $L$ is its lower-triangular Cholesky factor. By the lemma below, for any $m < n-1$, the Cholesky factor of the leading principal submatrix $\hat{\Sigma}_{\sigma(1),\ldots,\sigma(m)}$ is given by the leading $m \times m$ block of $L$. Thus, $\log\det(\hat{\Sigma}_{\sigma(1),\ldots,\sigma(m)})$ can be obtained directly from $L$ without recomputing a Cholesky decomposition.

\begin{lemma}
    \label{lemma:cholesky}
    Let $M$ be a $p \times p$ positive definite symmetric matrix with lower-triangular Cholesky factor $L$. In block form, these matrices can be written as
    $$
        M =
        \begin{bmatrix}
            M_{11} & M_{12} \\
            M_{21} & M_{22}
        \end{bmatrix},
        \quad
        L =
        \begin{bmatrix}
            L_1 & O \\
            Y & L_2
        \end{bmatrix},
    $$
    where $M_{11}$ and $L_1$ are $m \times m$ blocks ($m < p$), and $O$ is a zero matrix of appropriate size. Then $L_1$ is the Cholesky factor of $M_{11}$, and consequently,
    $$
        \log\det(M_{11})
        = \log\bigl(\det(L_1)^2\bigr)
        = 2\sum_{k=1}^m \log L_{k,k}.
    $$
\end{lemma}

Therefore, a single Cholesky decomposition of the permuted covariance matrix suffices to obtain all $\log\det(\hat{\Sigma}_J)$ values required for the subgradient computation.

\subsubsection*{Discrete case.}

For the discrete case, efficiently updating $H(J)$ relies on incremental updates of joint frequency counts. For nested index sets $J \subset J'$, we can obtain the joint counts for $X_J$ from those for $X_{J'}$ by marginalization, rather than recomputing counts from the raw data. Concretely, we first compute the joint frequency table of $X_{J'}$, and then obtain the frequency table for $X_J$ by summing over the coordinates in $J' \setminus J$. This avoids repeated passes over the dataset and yields all entropy values $H(J)$ required for the subgradient in $O(n)$ marginalization steps, instead of $O(n)$ full counting operations.

\subsubsection*{Caching.}

Finally, once $\log\det(\hat{\Sigma}_J)$ or $H(J)$ has been evaluated during the computation of $y^t$, it is important to cache these values for reuse in subsequent iterations. This simple caching strategy substantially improves the practical efficiency of DCA when solving the pricing problem.

\subsection{Solve Node in Branch-Price-and-Cut Tree} \label{appendix:node_processing}

Algorithm~\ref{alg:process_node} details the solution of a single node $\bN$ in the branch-price-and-cut tree. The procedure consists of four main stages: (i) heuristic column and row generation (Lines~\ref{line: heuristic cg_alg2}–\ref{line: row generation_alg2}), (ii) exact pricing (Line~\ref{line: exact pricing_alg2}), (iii) solving the restricted master IP (RMIP, Line~\ref{line: RMIP_alg2}), and (iv) pruning / branching decisions. Heuristic and exact pricing operate on the LP relaxation (RMLP), while the RMIP is solved to obtain a node-specific upper bound $UB(\bN)$.

Lines~\ref{line: repeat_loop_start_alg2}–\ref{line: until_loop_end_alg2} iteratively perform heuristic column generation and row generation. Heuristic column generation aims to quickly identify promising columns by approximate methods. One approach is a small-parent-set search that, for each node $i$, enumerates all parent sets $J \subseteq V \setminus \{i\}$ of small cardinality (e.g., $|J|\le 3$) that respect the branching constraints, and adds any columns $x_{i\gets J}$ with negative reduced cost to the RMLP. This is typically fast when learning sparse graphs. In addition, we apply the DCA scheme from Section~\ref{sec:dca_pricing} to the DS pricing formulation for each node $i$, with variable bounds $x_j$, $j \in V\setminus\{i\}$, chosen to respect the branching requirements. From the DCA output $\bx$, we recover the corresponding parent set $J = \{j : x_j = 1\}$; if the reduced cost of $x_{i\gets J}$ is negative, this column is also added.

We also perform row generation by solving the separation IP~\eqref{prb: separation IP}, which efficiently identifies violated cluster constraints. The heuristic column/row generation loop terminates once no new columns or violated constraints can be found. In practice, this phase is typically much faster than exact pricing, which dominates the overall runtime.

Next, exact pricing is performed once for each graph node $i$ to identify any remaining columns $x_{i\gets J}$ with negative reduced cost and to obtain a rigorous lower bound for the current branch-and-bound node. This lower bound is denoted by $v(\bN)$ and is derived from the sum of node-specific pricing objectives and the current dual solution; its computation is detailed in Section~\ref{sec:lp_certification}. Afterwards, we solve the RMIP with the selected columns and constraints to obtain a node-specific upper bound $UB(\bN)$ and a node incumbent $\bx^*_\bN$ (Line~\ref{line: RMIP_alg2}). If $UB(\bN)$ is smaller than the current global upper bound $UB$, we update $UB \gets UB(\bN)$ and the global incumbent $\bx^* \gets \bx^*_\bN$. Based on the resulting node bounds and solution, we decide whether to prune the node (Lines~\ref{line: prune by bound_alg2}, \ref{line: prune by integrality_alg2}) or to keep it for further branching. The flag $\bN.\texttt{completely\_solved}$ indicates whether the RMLP at the node has been fully solved, i.e., all reduced costs from exact pricing are nonnegative.

\begin{algorithm}
    \caption{ProcessNode($\bN$)}
    \label{alg:process_node}
    \begin{algorithmic}[1]

        \Repeat \label{line: repeat_loop_start_alg2}
            \State $\texttt{HeuristicColumnGeneration}(\bN)$
            \label{line: heuristic cg_alg2}
            \State $\texttt{RowGeneration}(\bN)$
            \Comment{Add violated cluster constraints}
            \label{line: row generation_alg2}
        \Until{no columns/clusters added}
        \label{line: until_loop_end_alg2}

        \State $v(\bN) \gets \texttt{ExactColumnGeneration}(\bN)$
        \Comment{Solve pricing exactly}
        \label{line: exact pricing_alg2}
        \If{\textnormal{all reduced costs} $\geq 0$}
            \State $\bN.\texttt{completely\_solved} \gets \text{True}$
        \EndIf
        \If{\texttt{RMIP} is infeasible}
            \Comment{Prune by infeasibility}
            \State Prune $\bN$; \Return $(v(\bN),\bx^*,UB,\text{pruned})$
        \EndIf
        \State $UB(\bN), \bx^*_\bN \gets \texttt{RMIP}(\bN)$
        \Comment{Solve restricted master IP}
        \label{line: RMIP_alg2}

        \If{$UB(\bN) < UB$}
            \State $UB \gets UB(\bN)$; $\bx^* \gets \bx^*_\bN$
        \EndIf
        \If{$v(\bN) \geq UB$}
            \Comment{Prune by bound}
            \State Prune $\bN$; \Return $(v(\bN),\bx^*,UB,\text{pruned})$
            \label{line: prune by bound_alg2}
        \EndIf
        \If{$\bx^*_\bN$ is integral}
            \If{$\bN.\texttt{completely\_solved}$}
                \State Prune $\bN$; \Return $(v(\bN),\bx^*,UB,\text{pruned})$
                \label{line: prune by integrality_alg2}
                \Comment{Prune only if integral and completely solved}
            \EndIf
        \EndIf

        \State \Return $(v(\bN),\bx^*,UB,\text{active})$
    \end{algorithmic}
\end{algorithm}

\subsubsection*{Avoiding infeasibility due to restricted columns.}
It may happen that the RMIP is infeasible at a node even though the original IP~\eqref{prb:masterIP} is feasible there, because some feasible parent-set columns consistent with $\Omega_{\text{obl}}$, $\Omega_{\text{forb}}$ and the cluster constraints have not yet been generated. The requirements in $\Omega_{\text{forb}}$ do not lead to this issue, since we initialize the column pool with $\hat{\bbP}_i = \{\emptyset\}$ for each $i \in V$. Forbidding edges never forbids the empty parent set, and $\emptyset$ always satisfies the cluster constraints. In contrast, requirements in $\Omega_{\text{obl}}$ can exclude the empty parent set. To avoid such “false” infeasibility, we ensure that for each node $i$ there is at least one basic parent-set pattern that satisfies $\Omega_{\text{obl}}[i]$ and is present in $\hat{\bbP}_i$. Specifically, if $\Omega_{\text{obl}}[i] = \{j_1, j_2\}$, we add the parent set $J = \{j_1, j_2\}$ to $\hat{\bbP}_i$. After adding this basic pattern, if the RMIP at the node remains infeasible, then the original IP is indeed infeasible at that branch.

\subsection{Acceleration Strategies in Branch-Price-and-Cut} \label{appendix:accelerate_bpc}

To accelerate the branch-price-and-cut solution process while maintaining optimality guarantees, we employ several techniques.

\subsubsection*{Heuristic Column Generation}
It is not necessary to solve all pricing problems exactly at every column generation iteration. In early iterations, we instead use heuristic approaches to search for improving columns. This includes a small-parent-set search and a DCA-based approach, as described in Section~\ref{appendix:node_processing}. After the heuristic column- and row-generation phase, exact column generation is performed to prove optimality or to compute a valid lower bound for the node. In practice, the heuristic phase typically identifies columns that significantly improve the RMLP bound before exact pricing is invoked.

\subsubsection*{Partial Node Solving}
\label{sec: partial node solving}
To improve computational efficiency, exact pricing (Line~\ref{line: exact pricing_alg2} in Algorithm~\ref{alg:process_node}) is performed only once per node $i\in V$. This may not solve the branch-and-bound node to optimality (e.g., some pricing subproblems may still yield negative reduced costs), but it yields a valid lower bound for the optimal value $z_{LP}$ at this branch-and-bound node, computed as
$$
    v(\bN) \;:=\; \bar{z}_{LP}(\bN) + \sum_{i\in V} \rc_i(\bN) \;\leq\; z_{LP}(\bN),
$$
where $\bar{z}_{LP}(\bN)$ is the objective value of the RMLP before adding columns from exact pricing, and $\rc_i(\bN)$ are the (possibly negative) reduced costs from the exact pricing problem for node $i$. As shown in Lemma~\ref{lemma:node_LB}, $v(\bN)$ is a valid lower bound on the optimal LP value $z_{LP}$ at node $\bN$.

We use the flag $\bN.\texttt{completely\_solved}$ to indicate whether the node has been fully solved. Pruning by integrality is safe only if the node is completely solved, i.e., no improving columns remain. By limiting the number of exact pricing iterations per node, this strategy prevents excessive time from being spent on exact pricing at a single node and accelerates exploration of the branch-and-bound tree.

A node selected via best-bound search may have an integer solution that is not completely solved ($\bN.\texttt{completely\_solved} = \texttt{False}$). Since such a node is ineligible for immediate branching (Algorithm~\ref{alg:branch_and_price}), we perform further column and row generation by repeated calls to \texttt{ProcessNode}($\bN$). This refinement continues until one of two conditions is met: the node solution becomes fractional, thereby enabling standard branching, or the node is pruned—either by bounding or by verifying the optimality of the current integer solution.

\subsubsection*{Reduced Cost Fixing for Termination}

When the global optimality gap is small, closing the remaining gap may still be time-consuming because of the tailing-off behavior of column generation \citep{lubbecke2005selected}. We therefore use reduced cost fixing \citep{irnich2010path} as a termination device.

The following reduced-cost fixing rule is standard in branch-and-price algorithms; see, e.g., \citet{irnich2010path}. At a branch-and-bound node $\bN$, let $v(\bN)$ be the current lower bound obtained from the restricted master LP, and let $\lambda^*$ be an optimal dual solution. For a candidate column $x_{i\gets J}$, denote its reduced cost set function by $z_i(J;\lambda^*)$. If
$$
    z_i(J;\lambda^*) \geq \mathrm{UB}(\bN)-v(\bN),
$$
then it satisfies $x_{i\gets J}=0$ in any integer solution at node $\bN$ with objective value strictly smaller than $\mathrm{UB}(\bN)$. Consequently, to solve the local problem at $\bN$ to optimality, it is sufficient to retain the generated columns together with all candidate columns satisfying
$$
    z_i(J;\lambda^*) < \mathrm{UB}(\bN)-v(\bN).
$$

The same idea can be used more aggressively for global termination. Since the global incumbent satisfies $\mathrm{UB}\leq \mathrm{UB}(\bN)$, we may replace the local threshold by the smaller global threshold $\mathrm{UB}-v(\bN)$. Then any column satisfying
$$
    z_i(J;\lambda^*) \geq \mathrm{UB}-v(\bN)
$$
cannot participate in an integer solution at node $\bN$ that improves the global incumbent, because such a solution would have objective value at least $v(\bN)+z_i(J;\lambda^*)\geq \mathrm{UB}$. Hence, for the purpose of either finding an incumbent-improving solution or pruning $\bN$ by bound, it is enough to keep only columns with
$$
    z_i(J;\lambda^*) < \mathrm{UB}-v(\bN).
$$
This may not solve the local master problem to optimality with respect to $\mathrm{UB}(\bN)$, since columns with
$$
    \mathrm{UB}-v(\bN)
    \leq z_i(J;\lambda^*)
    <
    \mathrm{UB}(\bN)-v(\bN)
$$
may still be needed for local optimality. However, these columns are irrelevant for improving the global incumbent.

In our implementation, this enumeration strategy is activated when the global gap $\delta=\mathrm{UB}-\mathrm{LB}$ is below a prescribed tolerance and the number of explored nodes exceeds a threshold. For each remaining open node, we solve the exact pricing problem repeatedly: after each priced column is found, we add it to the global column pool and add a no-good cut to exclude the same pricing solution. The process stops once the optimal reduced cost of the pricing problem is no smaller than the relevant threshold. The resulting restricted master contains all columns that can improve the incumbent at that node; hence the node can either produce a better incumbent or be pruned by bound, without further branching.

\section{Supplementary Experiments Materials}
\label{appendix:supplementary_experiments}

\subsection{Synthetic Data Generation}
\label{appendix:synthetic_data_generation}

We generate synthetic Bayesian networks and data following existing simulation designs. Each instance is characterized by the number of nodes $n$, the sample size $N$, and the average in-degree $d$ of the ground-truth DAG. We consider
$$
    n\in\{10,15,20,25\},\qquad
    N\in\{5000,20000\},\qquad
    d\in\{0.5,1,1.5,2\}.
$$
For each $(n,N,d)$ configuration, we independently generate 10 DAG instances and their corresponding datasets.

\paragraph{Generating DAG Structures.}
Following the experimental setup in \citet{kalisch2007estimating}, we first fix a topological order of the $n$ nodes and allow edges only from lower-order to higher-order nodes, giving $n(n-1)/2$ possible directed edges. We do not impose a maximum in-degree. Instead, each possible edge is included independently with probability $p$, chosen to achieve the specified expected average in-degree $d$. Since the expected number of edges is $p n(n-1)/2$, we set
$$
    p=\frac{2d}{n-1}.
$$
After generating the DAG, we randomly generate the parameters of the conditional distribution associated with each node and then simulate $N$ observations according to the resulting Bayesian network.

\paragraph{Simulating Continuous Data.}
For continuous data, we follow the procedure in \citet{bhattacharya2021differentiable}. Conditional on its parents, each variable follows a Gaussian distribution whose mean depends linearly on the parent variables. The corresponding linear coefficients are drawn uniformly from
$$
    [-2,-0.5]\cup[0.5,2],
$$
and independent Gaussian noise with distribution $N(0,\sigma^2)$ is added. The variance parameter $\sigma^2$ is drawn uniformly from $[0.7,1.2]$.

\paragraph{Simulating Multinomial Data.}
For discrete data, we follow the procedure in \citet{spirtes1995learning}. Given the generated DAG, the conditional probability table for each node is generated separately for every configuration of its parents. The corresponding multinomial probability vector is sampled from a Dirichlet distribution with concentration parameter $\alpha=1$. The resulting conditional probability tables are then used to generate $N$ observations from the DAG.

\subsection{Branch-price-and-cut with GOBNILP warm-start}
\label{appendix:gobnilp_warmstart}

The results of GOBNILP method indicate that it is particularly effective for identifying high-quality parent sets on discrete instances: it is fast in most tested settings and often returns strong incumbent DAGs. However, GOBNILP is used here as a heuristic column-generation aid and does not, by itself, provide an optimality certificate for the full BNSL IP. This motivates an additional experiment in which we use GOBNILP to warm-start our branch-price-and-cut framework.

Specifically, we initialize the parent-set column pool with the parent sets appearing in the DAGs returned by GOBNILP. Such columns can improve the initial restricted master in two ways. First, they may produce a better incumbent DAG, thereby tightening the upper bound. Second, a richer initial column pool can reduce the magnitude of negative reduced costs encountered in exact pricing, leading to stronger node lower bounds and making the remaining optimality gap easier to close. This experiment tests whether the speed of GOBNILP and the certification ability of branch-price-and-cut can be combined effectively.

\begin{table}[tbp]
    \centering
    \caption{BPC+GI performance summary (data type = D).}
    \label{tab:bpc+gi}
    \small
    \setlength{\tabcolsep}{5pt}
    \resizebox{\linewidth}{!}{%
        \begin{tabular}{rrr|rrrrrr|rr}
            \toprule
            \multicolumn{3}{c}{\textbf{graph}} & \multicolumn{6}{c}{\textbf{BPC+GI}} & \multicolumn{2}{c}{\textbf{Improved}} \\
            $n$ & $N$ & $d$ & score gap & time & time find sol & \# solved & root opt gap & opt gap & time & opt gap\\
            \midrule
            10 & 5000 & 0.5 & 0.00\% & 10.25 & 1.59 & 10 & 0.33\% & 0.00\% & Y & - \\
            10 & 5000 & 1 & 0.00\% & 40.96 & 4.06 & 10 & 0.94\% & 0.00\% & Y & - \\
            10 & 5000 & 1.5 & -0.29\% & 51.56 & 11.19 & 10 & 0.92\% & 0.00\% & Y & - \\
            10 & 5000 & 2 & -6.73\% & 73.04 & 8.08 & 10 & 1.07\% & 0.00\% & Y & - \\
            10 & 20000 & 0.5 & 0.00\% & 15.90 & 3.59 & 10 & 0.43\% & 0.00\% & Y & - \\
            10 & 20000 & 1 & 0.00\% & 93.93 & 5.73 & 10 & 1.19\% & 0.00\% & Y & - \\
            10 & 20000 & 1.5 & 0.00\% & 207.42 & 7.78 & 10 & 2.28\% & 0.00\% & Y & - \\
            10 & 20000 & 2 & -1.28\% & 340.70 & 32.45 & 10 & 2.52\% & 0.00\% & Y & - \\
            15 & 5000 & 0.5 & 0.00\% & 1033.72 & 250.03 & 10 & 0.31\% & 0.00\% & Y & - \\
            15 & 5000 & 1 & -0.31\% & 5151.05 & 374.20 & 10 & 0.86\% & 0.00\% & Y & - \\
            15 & 5000 & 1.5 & -0.30\% & 6583.05 & 399.94 & 9 & 0.99\% & 0.00\% & Y & - \\
            15 & 5000 & 2 & -4.50\% & 7584.81 & 532.46 & 8 & 0.99\% & 0.01\% & - & Y \\
            15 & 20000 & 0.5 & 0.00\% & 2482.59 & 337.87 & 10 & 0.44\% & 0.00\% & Y & - \\
            15 & 20000 & 1 & 0.00\% & 9044.83 & 833.58 & 3 & 1.93\% & 0.14\% & Y & Y \\
            15 & 20000 & 1.5 & 0.00\% & 10739.89 & 1463.65 & 1 & 3.35\% & 0.44\% & - & Y  \\
            15 & 20000 & 2 & -0.70\% & 10800.00 & 2340.22 & 0 & 3.20\% & 0.46\% & - & - \\
            \bottomrule
        \end{tabular}%
    }\par\smallskip
    \parbox{\linewidth}{\footnotesize *Each value is the average over 10 independent instances, except \# solved (count). Time limit: 3\,h.}
\end{table}

The last two columns in Table~\ref{tab:bpc+gi} reports whether the GOBNILP-based column initialization improves the branch-price-and-cut performance. When the final optimality gap is zero, improvement refers to a reduction in total runtime. When the final optimality gap is positive, improvement refers to a smaller average optimality gap at the time limit. The results show that GOBNILP initialization improves performance on almost all tested instances. This suggests that high-quality initial columns can strengthen the restricted master early: they may yield better incumbent DAGs and reduce the magnitude of negative reduced costs encountered in exact pricing, thereby helping the algorithm close the optimality gap more efficiently.

\subsection{Complete Graph-recovery Results}

This section reports the complete graph-recovery results for all tested methods, including precision, recall, and structural Hamming distance (SHD).

\begin{landscape}

    \begin{table}[p]
        \centering
        \caption{Average graph-recovery metrics by method (data type = C).}
        \label{tab:compare_graph_instances_c}
    \small
    \setlength{\tabcolsep}{3pt}
    \resizebox{\linewidth}{!}{%
        \begin{tabular}{rrr|rrrrrrr|rrrrrrr|rrrrrrr}
            \toprule
            \multicolumn{3}{c|}{\textbf{graph}} & \multicolumn{7}{c|}{\textbf{precision}} & \multicolumn{7}{c|}{\textbf{recall}} & \multicolumn{7}{c}{\textbf{SHD}} \\
            $n$ & $N$ & $d$ & RM-DCA & Diving-DCA & GI & BPC & HC & MMHC & PC & RM-DCA & Diving-DCA & GI & BPC & HC & MMHC & PC & RM-DCA & Diving-DCA & GI & BPC & HC & MMHC & PC \\
            \midrule
            10 & 5000 & 0.5 & 0.99 & 0.92 & 0.99 & 0.99 & 0.96 & 0.97 & \textbf{1.00} & \textbf{0.99} & 0.98 & \textbf{0.99} & \textbf{0.99} & 0.97 & 0.94 & 0.97 & \textbf{0.10} & 0.80 & \textbf{0.10} & \textbf{0.10} & 0.30 & 0.30 & 0.20 \\
            10 & 5000 & 1 & 0.89 & 0.78 & \textbf{0.96} & \textbf{0.96} & 0.88 & 0.91 & 0.95 & 0.95 & 0.92 & \textbf{0.97} & \textbf{0.97} & 0.96 & 0.93 & 0.88 & 1.90 & 3.90 & \textbf{0.60} & \textbf{0.60} & 2.00 & 2.30 & 1.40 \\
            10 & 5000 & 1.5 & 0.86 & 0.76 & 0.96 & \textbf{0.99} & 0.80 & 0.86 & 0.85 & 0.87 & 0.87 & 0.97 & \textbf{0.98} & 0.93 & 0.79 & 0.77 & 3.70 & 6.50 & 1.20 & \textbf{0.10} & 5.50 & 4.70 & 4.90 \\
            10 & 5000 & 2 & 0.78 & 0.54 & 0.72 & \textbf{0.95} & 0.63 & 0.72 & 0.61 & 0.94 & 0.74 & 0.75 & \textbf{0.95} & 0.78 & 0.53 & 0.42 & 7.30 & 17.40 & 10.70 & \textbf{1.70} & 14.40 & 13.60 & 15.20 \\
            10 & 20000 & 0.5 & 0.90 & 0.88 & \textbf{0.96} & \textbf{0.96} & \textbf{0.96} & \textbf{0.96} & 0.95 & \textbf{0.98} & 0.97 & \textbf{0.98} & \textbf{0.98} & \textbf{0.98} & \textbf{0.98} & \textbf{0.98} & 1.00 & 1.30 & \textbf{0.30} & \textbf{0.30} & \textbf{0.30} & \textbf{0.30} & 0.50 \\
            10 & 20000 & 1 & 0.91 & 0.73 & \textbf{0.98} & \textbf{0.98} & 0.95 & 0.98 & 0.98 & 0.95 & 0.91 & \textbf{1.00} & \textbf{1.00} & 0.98 & 0.96 & 0.95 & 2.20 & 5.60 & \textbf{0.20} & \textbf{0.20} & 1.00 & 1.00 & 1.00 \\
            10 & 20000 & 1.5 & 0.92 & 0.69 & 0.98 & \textbf{0.99} & 0.75 & 0.89 & 0.78 & 0.97 & 0.84 & 0.97 & \textbf{0.99} & 0.94 & 0.80 & 0.74 & 1.90 & 9.30 & 0.60 & \textbf{0.10} & 8.00 & 4.90 & 7.00 \\
            10 & 20000 & 2 & 0.78 & 0.64 & 0.74 & \textbf{1.00} & 0.67 & 0.81 & 0.67 & 0.87 & 0.87 & 0.76 & \textbf{0.96} & 0.87 & 0.66 & 0.55 & 7.40 & 14.20 & 9.30 & \textbf{0.40} & 13.80 & 9.50 & 12.30 \\
            15 & 5000 & 0.5 & 0.93 & 0.94 & 0.93 & 0.93 & 0.94 & \textbf{1.00} & 0.96 & 0.98 & 0.98 & 0.93 & 0.93 & 0.98 & \textbf{0.99} & 0.98 & 1.00 & 0.80 & 0.90 & 0.90 & 1.00 & \textbf{0.20} & 0.70 \\
            15 & 5000 & 1 & 0.82 & 0.75 & 0.89 & \textbf{0.95} & 0.82 & 0.92 & 0.90 & 0.93 & 0.90 & 0.91 & \textbf{0.95} & 0.93 & 0.87 & 0.86 & 5.20 & 8.50 & 2.80 & \textbf{1.00} & 5.60 & 3.30 & 3.70 \\
            15 & 5000 & 1.5 & 0.80 & 0.61 & 0.95 & \textbf{0.98} & 0.70 & 0.86 & 0.80 & 0.95 & 0.86 & 0.96 & \textbf{1.00} & 0.85 & 0.75 & 0.71 & 7.10 & 17.30 & 2.10 & \textbf{0.50} & 12.40 & 8.70 & 9.90 \\
            15 & 5000 & 2 & 0.76 & 0.49 & 0.71 & \textbf{0.93} & 0.66 & 0.71 & 0.64 & 0.95 & 0.82 & 0.78 & \textbf{0.99} & 0.89 & 0.54 & 0.52 & 10.60 & 28.00 & 14.50 & \textbf{3.30} & 19.10 & 18.90 & 21.10 \\
            15 & 20000 & 0.5 & 0.95 & 0.94 & 0.96 & 0.96 & 0.97 & \textbf{1.00} & 0.99 & 0.95 & 0.97 & 0.97 & 0.97 & 0.98 & \textbf{1.00} & 0.99 & 0.80 & 1.00 & 0.50 & 0.50 & 0.40 & \textbf{0.00} & 0.10 \\
            15 & 20000 & 1 & 0.94 & 0.70 & 0.87 & \textbf{0.98} & 0.89 & 0.96 & 0.92 & 0.97 & 0.83 & 0.89 & \textbf{0.98} & 0.94 & 0.90 & 0.89 & 1.60 & 10.50 & 3.80 & \textbf{0.50} & 3.20 & 2.10 & 2.80 \\
            15 & 20000 & 1.5 & 0.80 & 0.53 & 0.95 & \textbf{0.99} & 0.75 & 0.88 & 0.75 & 0.93 & 0.82 & 0.96 & \textbf{1.00} & 0.95 & 0.78 & 0.67 & 8.10 & 21.40 & 2.00 & \textbf{0.20} & 9.20 & 8.30 & 10.90 \\
            15 & 20000 & 2 & 0.73 & 0.58 & 0.68 & \textbf{0.97} & 0.62 & 0.77 & 0.63 & 0.95 & 0.88 & 0.75 & \textbf{0.98} & 0.89 & 0.60 & 0.55 & 13.20 & 22.30 & 16.60 & \textbf{1.30} & 19.50 & 16.10 & 19.50 \\
            20 & 5000 & 0.5 & 0.94 & 0.76 & 0.93 & -- & 0.93 & \textbf{0.99} & 0.95 & 0.98 & 0.90 & 0.97 & -- & 0.98 & \textbf{0.99} & \textbf{0.99} & 1.10 & 5.90 & 1.20 & -- & 1.20 & \textbf{0.30} & 0.90 \\
            20 & 5000 & 1 & 0.88 & 0.63 & 0.90 & -- & 0.88 & \textbf{0.96} & 0.91 & \textbf{0.97} & 0.86 & 0.93 & -- & 0.94 & 0.93 & 0.89 & 3.50 & 14.40 & 2.90 & -- & 4.10 & \textbf{2.30} & 4.10 \\
            20 & 5000 & 1.5 & 0.79 & 0.47 & 0.82 & -- & 0.81 & \textbf{0.89} & 0.76 & \textbf{0.95} & 0.77 & 0.86 & -- & 0.92 & 0.74 & 0.67 & 10.10 & 35.00 & \textbf{9.60} & -- & 9.80 & 11.50 & 15.50 \\
            20 & 5000 & 2 & 0.69 & 0.51 & 0.68 & -- & 0.63 & \textbf{0.71} & 0.57 & \textbf{0.95} & 0.85 & 0.76 & -- & 0.89 & 0.51 & 0.42 & 22.00 & 39.80 & \textbf{20.80} & -- & 26.90 & 28.10 & 33.30 \\
            20 & 20000 & 0.5 & 0.96 & 0.84 & 0.95 & -- & 0.95 & \textbf{0.97} & 0.97 & 0.98 & 0.94 & 0.96 & -- & 0.97 & \textbf{0.99} & 0.97 & 0.70 & 4.00 & 0.80 & -- & 0.80 & \textbf{0.40} & 0.50 \\
            20 & 20000 & 1 & 0.89 & 0.67 & 0.92 & -- & 0.89 & \textbf{0.96} & 0.96 & \textbf{0.98} & 0.89 & 0.96 & -- & 0.97 & 0.95 & 0.95 & 4.20 & 13.30 & 2.30 & -- & 4.70 & \textbf{1.90} & 2.50 \\
            20 & 20000 & 1.5 & 0.80 & 0.52 & 0.87 & -- & 0.83 & \textbf{0.91} & 0.80 & \textbf{0.97} & 0.82 & 0.89 & -- & 0.92 & 0.81 & 0.71 & 9.90 & 32.00 & \textbf{6.90} & -- & 10.30 & 8.80 & 12.30 \\
            20 & 20000 & 2 & 0.68 & 0.54 & 0.57 & -- & 0.61 & \textbf{0.78} & 0.59 & \textbf{0.96} & 0.87 & 0.71 & -- & 0.87 & 0.55 & 0.46 & \textbf{22.30} & 36.80 & 30.20 & -- & 33.90 & 24.40 & 31.50 \\
            25 & 5000 & 0.5 & 0.95 & 0.78 & 0.88 & -- & 0.89 & \textbf{0.98} & 0.93 & 0.98 & 0.94 & 0.94 & -- & 0.98 & \textbf{1.00} & 0.99 & 1.10 & 5.70 & 2.50 & -- & 2.60 & \textbf{0.50} & 1.30 \\
            25 & 5000 & 1 & 0.84 & 0.52 & 0.92 & -- & 0.85 & \textbf{0.92} & 0.88 & 0.95 & 0.77 & 0.93 & -- & \textbf{0.96} & 0.93 & 0.90 & 6.40 & 25.10 & \textbf{2.90} & -- & 5.90 & 4.70 & 5.90 \\
            25 & 5000 & 1.5 & 0.72 & 0.50 & 0.73 & -- & 0.80 & \textbf{0.89} & 0.78 & 0.90 & 0.82 & 0.87 & -- & \textbf{0.95} & 0.80 & 0.71 & 18.60 & 39.50 & 18.40 & -- & 12.40 & \textbf{12.20} & 16.60 \\
            25 & 5000 & 2 & 0.62 & 0.47 & 0.57 & -- & 0.54 & \textbf{0.72} & 0.60 & \textbf{0.89} & 0.85 & 0.74 & -- & 0.87 & 0.55 & 0.44 & 33.90 & 56.00 & 37.00 & -- & 49.80 & \textbf{33.10} & 37.50 \\
            25 & 20000 & 0.5 & 0.92 & 0.80 & 0.91 & -- & 0.91 & \textbf{0.99} & 0.93 & 0.99 & 0.94 & 0.97 & -- & 0.96 & \textbf{1.00} & 1.00 & 1.70 & 4.70 & 1.80 & -- & 1.70 & \textbf{0.20} & 1.20 \\
            25 & 20000 & 1 & 0.84 & 0.58 & 0.88 & -- & 0.84 & \textbf{0.95} & 0.91 & \textbf{0.96} & 0.83 & 0.94 & -- & 0.94 & \textbf{0.96} & 0.91 & 7.80 & 22.00 & 4.90 & -- & 7.20 & \textbf{3.10} & 4.70 \\
            25 & 20000 & 1.5 & 0.77 & 0.49 & 0.66 & -- & 0.81 & \textbf{0.88} & 0.79 & \textbf{0.98} & 0.83 & 0.81 & -- & 0.95 & 0.80 & 0.73 & 14.00 & 38.10 & 23.30 & -- & 12.20 & \textbf{11.70} & 15.30 \\
            25 & 20000 & 2 & 0.63 & 0.43 & 0.50 & -- & 0.59 & \textbf{0.73} & 0.61 & \textbf{0.95} & 0.84 & 0.69 & -- & 0.86 & 0.52 & 0.47 & 32.30 & 66.67 & 46.60 & -- & 42.90 & \textbf{32.20} & 37.60 \\
            \bottomrule
        \end{tabular}%
    }\par\smallskip
    \parbox{\linewidth}{\footnotesize *Each value is the average over 10 independent instances. Time limit: 3\,h.}
\end{table}

\end{landscape}

\begin{landscape}

    \begin{table}[tbp]
        \centering
        \caption{Average graph-recovery metrics by method (data type = D).}
        \label{tab:compare_graph_instances_d}
    \small
    \setlength{\tabcolsep}{3pt}
    \resizebox{\linewidth}{!}{%
        \begin{tabular}{rrr|rrrrrrr|rrrrrrr|rrrrrrr}
            \toprule
            \multicolumn{3}{c|}{\textbf{graph}} & \multicolumn{7}{c|}{\textbf{precision}} & \multicolumn{7}{c|}{\textbf{recall}} & \multicolumn{7}{c}{\textbf{SHD}} \\
            $n$ & $N$ & $d$ & RM-DCA & Diving-DCA & GI & BPC & HC & MMHC & PC & RM-DCA & Diving-DCA & GI & BPC & HC & MMHC & PC & RM-DCA & Diving-DCA & GI & BPC & HC & MMHC & PC \\
            \midrule
            10 & 5000 & 0.5 & 0.96 & 0.94 & \textbf{1.00} & \textbf{1.00} & 0.97 & \textbf{1.00} & 0.83 & 0.96 & 0.96 & \textbf{1.00} & \textbf{1.00} & 0.99 & \textbf{1.00} & 0.92 & 0.60 & 0.60 & \textbf{0.00} & \textbf{0.00} & 0.20 & \textbf{0.00} & 1.40 \\
            10 & 5000 & 1 & 0.82 & 0.82 & \textbf{1.00} & \textbf{1.00} & \textbf{1.00} & \textbf{1.00} & 0.85 & 0.92 & 0.87 & \textbf{0.97} & \textbf{0.97} & \textbf{0.97} & 0.96 & 0.83 & 2.90 & 3.70 & \textbf{0.20} & \textbf{0.20} & \textbf{0.20} & 0.40 & 2.20 \\
            10 & 5000 & 1.5 & 0.73 & 0.78 & \textbf{0.96} & \textbf{0.96} & 0.91 & 0.93 & 0.80 & 0.89 & 0.82 & \textbf{0.96} & \textbf{0.96} & 0.95 & 0.91 & 0.75 & 7.50 & 5.70 & \textbf{1.00} & \textbf{1.00} & 2.20 & 2.10 & 5.10 \\
            10 & 5000 & 2 & 0.76 & 0.78 & \textbf{0.96} & \textbf{0.96} & 0.88 & 0.92 & 0.67 & 0.70 & 0.72 & \textbf{0.84} & \textbf{0.84} & 0.79 & 0.76 & 0.57 & 9.70 & 9.40 & \textbf{3.40} & \textbf{3.40} & 6.30 & 6.00 & 9.90 \\
            10 & 20000 & 0.5 & 0.98 & 0.87 & \textbf{1.00} & \textbf{1.00} & 0.97 & \textbf{1.00} & 0.90 & \textbf{1.00} & 0.95 & \textbf{1.00} & \textbf{1.00} & 0.99 & \textbf{1.00} & 0.90 & 0.20 & 1.40 & \textbf{0.00} & \textbf{0.00} & 0.20 & \textbf{0.00} & 0.80 \\
            10 & 20000 & 1 & 0.90 & 0.79 & \textbf{1.00} & \textbf{1.00} & 0.94 & \textbf{1.00} & 0.99 & 0.97 & 0.94 & \textbf{1.00} & \textbf{1.00} & 0.97 & \textbf{1.00} & 0.99 & 2.00 & 4.70 & \textbf{0.00} & \textbf{0.00} & 1.00 & \textbf{0.00} & 0.20 \\
            10 & 20000 & 1.5 & 0.84 & 0.80 & \textbf{1.00} & \textbf{1.00} & 0.90 & \textbf{1.00} & 0.91 & 0.95 & 0.89 & \textbf{1.00} & \textbf{1.00} & 0.96 & 0.98 & 0.89 & 4.30 & 5.30 & 0.10 & \textbf{0.00} & 2.50 & 0.30 & 2.00 \\
            10 & 20000 & 2 & 0.77 & 0.69 & 0.94 & \textbf{0.97} & 0.76 & 0.92 & 0.85 & 0.80 & 0.77 & 0.92 & \textbf{0.94} & 0.84 & 0.90 & 0.83 & 7.90 & 11.20 & 2.20 & \textbf{1.60} & 8.10 & 3.50 & 3.90 \\
            15 & 5000 & 0.5 & 0.87 & 0.86 & \textbf{1.00} & \textbf{1.00} & \textbf{1.00} & \textbf{1.00} & 0.93 & 0.97 & 0.92 & \textbf{1.00} & \textbf{1.00} & \textbf{1.00} & \textbf{1.00} & 0.97 & 2.20 & 2.50 & \textbf{0.00} & \textbf{0.00} & \textbf{0.00} & \textbf{0.00} & 0.90 \\
            15 & 5000 & 1 & 0.74 & 0.75 & 0.97 & 0.97 & \textbf{0.98} & 0.97 & 0.83 & 0.69 & 0.79 & 0.96 & 0.96 & \textbf{0.97} & 0.95 & 0.81 & 8.10 & 7.60 & \textbf{1.00} & \textbf{1.00} & 1.10 & 1.40 & 4.30 \\
            15 & 5000 & 1.5 & 0.63 & 0.68 & \textbf{0.96} & \textbf{0.96} & 0.94 & \textbf{0.96} & 0.71 & 0.67 & 0.71 & \textbf{0.96} & \textbf{0.96} & \textbf{0.96} & 0.91 & 0.66 & 15.00 & 14.00 & \textbf{1.60} & \textbf{1.60} & 2.20 & 2.90 & 9.30 \\
            15 & 5000 & 2 & 0.70 & 0.70 & 0.98 & 0.98 & \textbf{0.99} & 0.97 & 0.61 & 0.58 & 0.61 & 0.88 & 0.88 & \textbf{0.88} & 0.81 & 0.55 & 17.40 & 17.40 & \textbf{4.20} & \textbf{4.20} & \textbf{4.20} & 6.80 & 16.30 \\
            15 & 20000 & 0.5 & 0.85 & 0.91 & \textbf{1.00} & \textbf{1.00} & \textbf{1.00} & \textbf{1.00} & 0.92 & 0.97 & \textbf{1.00} & \textbf{1.00} & \textbf{1.00} & \textbf{1.00} & \textbf{1.00} & 0.93 & 2.50 & 1.30 & \textbf{0.00} & \textbf{0.00} & \textbf{0.00} & \textbf{0.00} & 1.00 \\
            15 & 20000 & 1 & 0.76 & 0.75 & 0.97 & \textbf{1.00} & 0.96 & 0.98 & 0.93 & 0.86 & 0.82 & 0.99 & \textbf{1.00} & 0.98 & 0.98 & 0.92 & 7.10 & 6.50 & 0.80 & \textbf{0.00} & 1.00 & 0.80 & 1.50 \\
            15 & 20000 & 1.5 & 0.66 & 0.63 & \textbf{0.99} & \textbf{0.99} & 0.90 & 0.98 & 0.82 & 0.73 & 0.70 & 0.99 & \textbf{1.00} & 0.96 & 0.97 & 0.82 & 14.00 & 13.80 & 0.40 & \textbf{0.20} & 3.80 & 0.70 & 5.20 \\
            15 & 20000 & 2 & 0.61 & 0.64 & 0.96 & \textbf{1.00} & 0.86 & 0.96 & 0.66 & 0.71 & 0.71 & 0.93 & \textbf{0.96} & 0.92 & 0.91 & 0.68 & 19.80 & 18.30 & 2.90 & \textbf{1.20} & 6.00 & 3.90 & 12.00 \\
            20 & 5000 & 0.5 & 0.70 & 0.79 & \textbf{1.00} & -- & \textbf{1.00} & \textbf{1.00} & 0.93 & 0.78 & 0.90 & \textbf{1.00} & -- & \textbf{1.00} & \textbf{1.00} & 0.96 & 8.20 & 5.60 & \textbf{0.00} & -- & \textbf{0.00} & \textbf{0.00} & 1.20 \\
            20 & 5000 & 1 & 0.70 & 0.69 & 0.97 & -- & 0.98 & \textbf{0.99} & 0.78 & 0.76 & 0.71 & 0.95 & -- & \textbf{0.96} & 0.95 & 0.74 & 12.60 & 13.00 & 1.40 & -- & \textbf{1.20} & 1.40 & 6.70 \\
            20 & 5000 & 1.5 & 0.72 & 0.72 & \textbf{0.98} & -- & 0.97 & \textbf{0.98} & 0.73 & 0.66 & 0.64 & \textbf{0.92} & -- & 0.90 & 0.88 & 0.68 & 18.40 & 18.20 & \textbf{2.90} & -- & 3.60 & 4.40 & 12.20 \\
            20 & 5000 & 2 & 0.65 & 0.75 & \textbf{0.98} & -- & 0.96 & 0.94 & 0.61 & 0.55 & 0.59 & \textbf{0.84} & -- & 0.82 & 0.74 & 0.47 & 31.30 & 25.40 & \textbf{7.30} & -- & 9.20 & 13.00 & 23.60 \\
            20 & 20000 & 0.5 & 0.77 & 0.84 & \textbf{1.00} & -- & \textbf{1.00} & \textbf{1.00} & 0.95 & 0.91 & 0.94 & \textbf{1.00} & -- & \textbf{1.00} & \textbf{1.00} & 0.98 & 6.10 & 3.70 & \textbf{0.00} & -- & \textbf{0.00} & \textbf{0.00} & 1.00 \\
            20 & 20000 & 1 & 0.68 & 0.60 & 0.95 & -- & 0.98 & \textbf{1.00} & 0.88 & 0.78 & 0.70 & 0.97 & -- & \textbf{0.99} & 0.98 & 0.89 & 11.70 & 14.60 & 1.30 & -- & \textbf{0.50} & \textbf{0.50} & 3.40 \\
            20 & 20000 & 1.5 & 0.63 & 0.66 & 0.96 & -- & 0.98 & \textbf{0.99} & 0.82 & 0.67 & 0.70 & 0.95 & -- & \textbf{0.98} & 0.94 & 0.78 & 19.90 & 19.20 & 2.30 & -- & \textbf{1.40} & 1.90 & 7.60 \\
            20 & 20000 & 2 & 0.67 & 0.64 & 0.89 & -- & 0.98 & \textbf{1.00} & 0.65 & 0.65 & 0.62 & 0.89 & -- & \textbf{0.95} & 0.88 & 0.60 & 26.20 & 27.90 & 7.80 & -- & \textbf{3.10} & 5.70 & 19.00 \\
            25 & 5000 & 0.5 & 0.67 & 0.78 & \textbf{1.00} & -- & \textbf{1.00} & \textbf{1.00} & 0.90 & 0.71 & 0.86 & \textbf{0.99} & -- & \textbf{0.99} & \textbf{0.99} & 0.91 & 10.10 & 6.80 & \textbf{0.20} & -- & \textbf{0.20} & 0.30 & 2.20 \\
            25 & 5000 & 1 & 0.67 & 0.64 & 0.96 & -- & \textbf{0.98} & \textbf{0.98} & 0.74 & 0.71 & 0.67 & 0.94 & -- & \textbf{0.95} & 0.94 & 0.72 & 18.50 & 18.80 & 1.80 & -- & \textbf{1.40} & 2.30 & 9.60 \\
            25 & 5000 & 1.5 & 0.60 & 0.59 & \textbf{0.99} & -- & 0.95 & 0.97 & 0.66 & 0.51 & 0.54 & \textbf{0.93} & -- & 0.92 & 0.85 & 0.58 & 28.20 & 29.20 & \textbf{2.60} & -- & 4.40 & 7.30 & 18.40 \\
            25 & 5000 & 2 & 0.59 & 0.68 & \textbf{0.96} & -- & \textbf{0.96} & 0.95 & 0.59 & 0.45 & 0.50 & \textbf{0.85} & -- & 0.84 & 0.72 & 0.44 & 39.50 & 34.30 & \textbf{9.20} & -- & 9.40 & 16.90 & 31.40 \\
            25 & 20000 & 0.5 & 0.75 & 0.81 & \textbf{1.00} & -- & \textbf{1.00} & \textbf{1.00} & 0.90 & 0.86 & 0.92 & \textbf{1.00} & -- & \textbf{1.00} & \textbf{1.00} & 0.98 & 6.50 & 5.30 & \textbf{0.00} & -- & \textbf{0.00} & \textbf{0.00} & 1.90 \\
            25 & 20000 & 1 & 0.62 & 0.65 & 0.98 & -- & \textbf{0.99} & \textbf{1.00} & 0.88 & 0.77 & 0.73 & \textbf{0.99} & -- & \textbf{0.99} & \textbf{0.99} & 0.85 & 18.90 & 16.60 & 0.60 & -- & \textbf{0.20} & 0.30 & 4.10 \\
            25 & 20000 & 1.5 & 0.56 & 0.62 & 0.98 & -- & 0.98 & \textbf{1.00} & 0.83 & 0.66 & 0.67 & 0.97 & -- & \textbf{0.98} & 0.95 & 0.80 & 29.10 & 23.90 & \textbf{1.60} & -- & 1.70 & 2.40 & 9.40 \\
            25 & 20000 & 2 & 0.61 & 0.62 & 0.93 & -- & 0.96 & \textbf{0.98} & 0.67 & 0.57 & 0.61 & 0.90 & -- & \textbf{0.94} & 0.85 & 0.59 & 34.90 & 35.20 & 6.80 & -- & \textbf{4.90} & 8.60 & 23.50 \\
            \bottomrule
        \end{tabular}%
    }\par\smallskip
    \parbox{\linewidth}{\footnotesize *Each value is the average over 10 independent instances. Time limit: 3\,h.}
\end{table}

\end{landscape}

\clearpage
\bibliographystyle{plainnat}
\bibliography{ref_arXiv}

\end{document}

%% file: chars.tex
\def \bx {\mathbf{x}}
\def \bE {\mathbb{E}}
\def \bP {\mathbb{P}}

\def \bbP {\mathcal{P}}
\def \bC {\mathcal{C}}
\def \bH {\mathcal{H}}
\def \bN {\mathcal{N}}
\def \bL {\mathcal{L}}

\def \det {\mathrm{det}}
\def \ldet {\text{ldet}}

\def \score {\texttt{Score}}
\def \Count {\texttt{Count}}
\def \pa {\texttt{pa}}

\def \by {\mathbf{y}}
\def \bs {\mathbf{s}}
\def \rc {\text{rc}}

\def \bX {\mathbf{X}}

%% file: ref_arXiv.bib
@inproceedings{jaakkola2010learning,
    author = {Jaakkola, Tommi and Sontag, David and Globerson, Amir and Meila, Marina},
    editor = {Teh, Yee Whye and Titterington, Mike},
    title = {Learning {B}ayesian network structure using {LP} relaxations},
    booktitle = {Proceedings of the Thirteenth International Conference on Artificial Intelligence and Statistics},
    series = {Proceedings of Machine Learning Research},
    volume = {9},
    pages = {358--365},
    publisher = {PMLR},
    year = {2010}
}

@inproceedings{10.5555/3020548.3020567,
    author = {Cussens, James},
    title = {{Bayesian} network learning with cutting planes},
    booktitle = {Proceedings of the Twenty-Seventh Conference on Uncertainty in Artificial Intelligence},
    pages = {153--160},
    publisher = {AUAI Press},
    year = {2011},
    isbn = {9780974903972}
}

@article{manzour2021integer,
    author = {Manzour, Hasan and K{\"u}{\c{c}}{\"u}kyavuz, Simge and Wu, Hao-Hsiang and Shojaie, Ali},
    title = {Integer programming for learning directed acyclic graphs from continuous data},
    journal = {INFORMS Journal on Optimization},
    volume = {3},
    number = {1},
    pages = {46--73},
    year = {2021},
    doi = {10.1287/ijoo.2019.0040}
}

@inproceedings{cussens2023branch,
    author = {Cussens, James},
    editor = {van der Schaar, Mihaela and Zhang, Cheng and Janzing, Dominik},
    title = {Branch-price-and-cut for causal discovery},
    booktitle = {Proceedings of the Second Conference on Causal Learning and Reasoning},
    series = {Proceedings of Machine Learning Research},
    volume = {213},
    pages = {642--661},
    publisher = {PMLR},
    year = {2023}
}

@inproceedings{el2023difference,
    author = {El Halabi, Marwa and Orfanides, George and Hoheisel, Tim},
    editor = {Krause, Andreas and Brunskill, Emma and Cho, Kyunghyun and Engelhardt, Barbara and Sabato, Sivan and Scarlett, Jonathan},
    title = {Difference of submodular minimization via {DC} programming},
    booktitle = {Proceedings of the 40th International Conference on Machine Learning},
    series = {Proceedings of Machine Learning Research},
    volume = {202},
    pages = {9172--9201},
    publisher = {PMLR},
    year = {2023}
}

@article{chickering2004large,
    author = {Chickering, David Maxwell and Heckerman, David and Meek, Christopher},
    title = {Large-sample learning of {B}ayesian networks is {NP}-hard},
    journal = {Journal of Machine Learning Research},
    volume = {5},
    number = {Oct},
    pages = {1287--1330},
    year = {2004}
}

@article{heckerman1995learning,
    author = {Heckerman, David and Geiger, Dan and Chickering, David M.},
    title = {Learning {Bayesian} networks: The combination of knowledge and statistical data},
    journal = {Machine Learning},
    volume = {20},
    number = {3},
    pages = {197--243},
    year = {1995},
    doi = {10.1007/bf00994016}
}

@book{spirtes2000causation,
    author = {Spirtes, Peter and Glymour, Clark and Scheines, Richard},
    title = {Causation, Prediction, and Search},
    edition = {Second},
    publisher = {MIT Press},
    year = {2001},
    doi = {10.7551/mitpress/1754.001.0001}
}

@article{tsamardinos2006max,
    author = {Tsamardinos, Ioannis and Brown, Laura E. and Aliferis, Constantin F.},
    title = {The max-min hill-climbing {B}ayesian network structure learning algorithm},
    journal = {Machine Learning},
    volume = {65},
    number = {1},
    pages = {31--78},
    year = {2006},
    doi = {10.1007/s10994-006-6889-7}
}

@article{koivisto2004exact,
    author = {Koivisto, Mikko and Sood, Kismat},
    title = {Exact {B}ayesian structure discovery in {B}ayesian networks},
    journal = {Journal of Machine Learning Research},
    volume = {5},
    number = {May},
    pages = {549--573},
    year = {2004}
}

@inproceedings{silander2012simple,
    author = {Silander, Tomi and Myllym{\"a}ki, Petri},
    title = {A simple approach for finding the globally optimal {B}ayesian network structure},
    booktitle = {Proceedings of the Twenty-Second Conference on Uncertainty in Artificial Intelligence},
    pages = {445--452},
    publisher = {AUAI Press},
    year = {2006}
}

@article{gilmore1961linear,
    author = {Gilmore, Paul C and Gomory, Ralph E},
    title = {A linear programming approach to the cutting-stock problem},
    journal = {Operations Research},
    volume = {9},
    number = {6},
    pages = {849--859},
    year = {1961},
    doi = {10.1287/opre.9.6.849}
}

@inproceedings{iyer2012algorithms,
    author = {Iyer, Rishabh and Bilmes, Jeff A.},
    editor = {de Freitas, Nando and Murphy, Kevin},
    title = {Algorithms for approximate minimization of the difference between submodular functions, with applications},
    booktitle = {Proceedings of the 28th Conference on Uncertainty in Artificial Intelligence},
    series = {Proceedings of Machine Learning Research},
    volume = {R10},
    pages = {405--415},
    publisher = {PMLR},
    year = {2012}
}

@article{akaike1974new,
    author = {Akaike, Hirotugu},
    title = {A new look at the statistical model identification},
    journal = {IEEE Transactions on Automatic Control},
    volume = {19},
    number = {6},
    pages = {716--723},
    year = {1974},
    doi = {10.1109/tac.1974.1100705}
}

@article{schwarz1978estimating,
    author = {Schwarz, Gideon},
    title = {Estimating the dimension of a model},
    journal = {The Annals of Statistics},
    volume = {6},
    number = {2},
    pages = {461--464},
    year = {1978},
    doi = {10.1214/aos/1176344136}
}

@book{fujishige2005submodular,
    author = {Fujishige, Satoru},
    title = {Submodular Functions and Optimization},
    series = {Annals of Discrete Mathematics},
    volume = {58},
    edition = {Second},
    publisher = {Elsevier},
    year = {2005},
    isbn = {9780444520869}
}

@incollection{lovasz1983submodular,
    author = {Lov{\'a}sz, L{\'a}szl{\'o}},
    title = {Submodular functions and convexity},
    booktitle = {Mathematical Programming The State of the Art},
    pages = {235--257},
    publisher = {Springer},
    year = {1983},
    doi = {10.1007/978-3-642-68874-4_10}
}

@article{fujishige1978polymatroidal,
    author = {Fujishige, Satoru},
    title = {Polymatroidal dependence structure of a set of random variables},
    journal = {Information and Control},
    volume = {39},
    number = {1},
    pages = {55--72},
    year = {1978},
    doi = {10.1016/s0019-9958(78)91063-x}
}

@article{kelley1960cutting,
    author = {Kelley, Jr, James E},
    title = {The cutting-plane method for solving convex programs},
    journal = {Journal of the Society for Industrial and Applied Mathematics},
    volume = {8},
    number = {4},
    pages = {703--712},
    year = {1960},
    doi = {10.1137/0108053}
}

@inproceedings{cussens2020gobnilp,
    author = {Cussens, James},
    editor = {Jaeger, Manfred and Nielsen, Thomas Dyhre},
    title = {{GOBNILP}: Learning {B}ayesian network structure with integer programming},
    booktitle = {Proceedings of the 10th International Conference on Probabilistic Graphical Models},
    series = {Proceedings of Machine Learning Research},
    volume = {138},
    pages = {605--608},
    publisher = {PMLR},
    year = {2020}
}

@article{andersson1997characterization,
    author = {Andersson, Steen A and Madigan, David and Perlman, Michael D},
    title = {A characterization of {Markov} equivalence classes for acyclic digraphs},
    journal = {The Annals of Statistics},
    volume = {25},
    number = {2},
    pages = {505--541},
    year = {1997},
    doi = {10.1214/aos/1031833662}
}

@inproceedings{bhattacharya2021differentiable,
    author = {Bhattacharya, Rohit and Nagarajan, Tushar and Malinsky, Daniel and Shpitser, Ilya},
    editor = {Banerjee, Arindam and Fukumizu, Kenji},
    title = {Differentiable causal discovery under unmeasured confounding},
    booktitle = {Proceedings of The 24th International Conference on Artificial Intelligence and Statistics},
    series = {Proceedings of Machine Learning Research},
    volume = {130},
    pages = {2314--2322},
    publisher = {PMLR},
    year = {2021}
}

@book{glymour1999computation,
    editor = {Glymour, Clark and Cooper, Gregory F.},
    title = {Computation, Causation, and Discovery},
    publisher = {AAAI Press},
    year = {1999},
    doi = {10.7551/mitpress/2006.001.0001}
}

@inproceedings{yu2019dag,
    author = {Yu, Yue and Chen, Jie and Gao, Tian and Yu, Mo},
    editor = {Chaudhuri, Kamalika and Salakhutdinov, Ruslan},
    title = {{DAG-GNN}: {DAG} structure learning with graph neural networks},
    booktitle = {Proceedings of the 36th International Conference on Machine Learning},
    series = {Proceedings of Machine Learning Research},
    volume = {97},
    pages = {7154--7163},
    publisher = {PMLR},
    year = {2019}
}

@article{colombo2014order,
    author = {Colombo, Diego and Maathuis, Marloes H.},
    title = {Order-independent constraint-based causal structure learning},
    journal = {Journal of Machine Learning Research},
    volume = {15},
    number = {116},
    pages = {3921--3962},
    year = {2014}
}

@article{joncour2010column,
    author = {Joncour, C{\'e}dric and Michel, Sophie and Sadykov, Ruslan and Sverdlov, Dmitry and Vanderbeck, Fran{\c{c}}ois},
    title = {Column generation based primal heuristics},
    journal = {Electronic Notes in Discrete Mathematics},
    volume = {36},
    pages = {695--702},
    year = {2010},
    doi = {10.1016/j.endm.2010.05.088}
}

@book{desaulniers2006column,
    editor = {Desaulniers, Guy and Desrosiers, Jacques and Solomon, Marius M.},
    title = {Column Generation},
    publisher = {Springer},
    year = {2006},
    isbn = {9780387254869},
    doi = {10.1007/b135457}
}

@article{lubbecke2005selected,
    author = {L{\"u}bbecke, Marco E and Desrosiers, Jacques},
    title = {Selected topics in column generation},
    journal = {Operations Research},
    volume = {53},
    number = {6},
    pages = {1007--1023},
    year = {2005},
    doi = {10.1287/opre.1050.0234}
}

@incollection{nemhauser1981maximizing,
    author = {Nemhauser, George L and Wolsey, Laurence A},
    editor = {Hansen, P.},
    title = {Maximizing submodular set functions: formulations and analysis of algorithms},
    booktitle = {Studies on Graphs and Discrete Programming},
    series = {North-Holland Mathematics Studies},
    volume = {59},
    pages = {279--301},
    publisher = {North-Holland},
    year = {1981},
    doi = {10.1016/s0304-0208(08)73471-6}
}

@article{kelmans1983multiplicative,
    author = {Kelmans, Alexander K and Kimelfeld, Boris N},
    title = {Multiplicative submodularity of a matrix's principal minor as a function of the set of its rows and some combinatorial applications},
    journal = {Discrete Mathematics},
    volume = {44},
    number = {1},
    pages = {113--116},
    year = {1983},
    doi = {10.1016/0012-365x(83)90011-0}
}

@article{van20130,
    author = {van de Geer, Sara and B{\"u}hlmann, Peter},
    title = {{$\ell_0$}-penalized maximum likelihood for sparse directed acyclic graphs},
    journal = {The Annals of Statistics},
    volume = {41},
    number = {2},
    pages = {536--567},
    year = {2013},
    doi = {10.1214/13-aos1085}
}

@article{zhang2008completeness,
    author = {Zhang, Jiji},
    title = {On the completeness of orientation rules for causal discovery in the presence of latent confounders and selection bias},
    journal = {Artificial Intelligence},
    volume = {172},
    number = {16--17},
    pages = {1873--1896},
    year = {2008},
    doi = {10.1016/j.artint.2008.08.001}
}

@article{ahmed2011maximizing,
    author = {Ahmed, Shabbir and Atamt{\"u}rk, Alper},
    title = {Maximizing a class of submodular utility functions},
    journal = {Mathematical Programming},
    volume = {128},
    number = {1},
    pages = {149--169},
    year = {2011},
    doi = {10.1007/s10107-009-0298-1}
}

@article{lucas2004bayesian,
    author = {Lucas, Peter J. F. and van der Gaag, Linda C. and Abu-Hanna, Ameen},
    title = {{Bayesian} networks in biomedicine and health-care},
    journal = {Artificial Intelligence in Medicine},
    volume = {30},
    number = {3},
    pages = {201--214},
    year = {2004},
    doi = {10.1016/j.artmed.2003.11.001}
}

@book{fenton2018risk,
    author = {Fenton, Norman and Neil, Martin},
    title = {Risk Assessment and Decision Analysis with {Bayesian} Networks},
    edition = {Second},
    publisher = {Chapman and Hall/CRC},
    year = {2018},
    isbn = {9781315269405},
    doi = {10.1201/b21982}
}

@inproceedings{spirtes1995learning,
    author = {Spirtes, Peter and Meek, Christopher},
    title = {Learning {B}ayesian networks with discrete variables from data},
    booktitle = {Proceedings of the First International Conference on Knowledge Discovery and Data Mining},
    pages = {294--299},
    publisher = {AAAI Press},
    year = {1995}
}

@article{irnich2010path,
    author = {Irnich, Stefan and Desaulniers, Guy and Desrosiers, Jacques and Hadjar, Ahmed},
    title = {Path-reduced costs for eliminating arcs in routing and scheduling},
    journal = {INFORMS Journal on Computing},
    volume = {22},
    number = {2},
    pages = {297--313},
    year = {2010},
    doi = {10.1287/ijoc.1090.0341}
}

@article{kalisch2007estimating,
    author = {Kalisch, Markus and B{\"u}hlmann, Peter},
    title = {Estimating High-Dimensional Directed Acyclic Graphs with the {PC}-Algorithm},
    journal = {Journal of Machine Learning Research},
    volume = {8},
    number = {22},
    pages = {613--636},
    year = {2007}
}

@article{kucukyavuz2023consistent,
    author = {K{\"u}{\c{c}}{\"u}kyavuz, Simge and Shojaie, Ali and Manzour, Hasan and Wei, Linchuan and Wu, Hao-Hsiang},
    title = {Consistent second-order conic integer programming for learning {Bayesian} networks},
    journal = {Journal of Machine Learning Research},
    volume = {24},
    number = {322},
    pages = {1--38},
    year = {2023}
}

@article{xu2025integer,
    author = {Xu, Tong and Taeb, Armeen and K{\"u}{\c{c}}{\"u}kyavuz, Simge and Shojaie, Ali},
    title = {Integer programming for learning directed acyclic graphs from nonidentifiable {G}aussian models},
    journal = {Biometrika},
    volume = {112},
    number = {3},
    pages = {asaf032},
    year = {2025},
    doi = {10.1093/biomet/asaf032}
}

@article{de2006scoring,
    author = {de Campos, Luis M.},
    title = {A scoring function for learning {Bayesian} networks based on mutual information and conditional independence tests},
    journal = {Journal of Machine Learning Research},
    volume = {7},
    number = {77},
    pages = {2149--2187},
    year = {2006}
}

@inproceedings{yang2025inexact,
    author = {Yang, Yiran and Chen, Rui},
    editor = {D. Belgrave and C. Zhang and H. Lin and R. Pascanu and P. Koniusz and M. Ghassemi and N. Chen},
    title = {Inexact column generation for {B}ayesian network structure learning via difference-of-submodular optimization},
    booktitle = {Advances in Neural Information Processing Systems (Main Conference)},
    volume = {38},
    pages = {37355--37381},
    publisher = {Curran Associates, Inc.},
    year = {2025},
    doi = {10.52202/085713-1254}
}
